\documentclass[10pt,a4paper]{article} 
\usepackage{ifthen}
\usepackage{amsmath} 
\usepackage{amssymb}
\usepackage{latexsym} 
\usepackage{graphicx} 
\usepackage{pdfsync}
\usepackage{verbatim} 
\usepackage{fancyhdr}   
\usepackage{url}  
\usepackage[english]{babel}
\usepackage[utf8]{inputenc} 

\usepackage{needspace} 

\usepackage{xcolor}  
\usepackage[pdftex,%
a4paper=true,%
bookmarks=true,%
bookmarksnumbered=true,%
colorlinks=true,%
urlcolor=blue,%
pdfstartview=FitH%
]{hyperref} 
 
\usepackage{mathrsfs}
\usepackage{tikz}   

\hypersetup{
	colorlinks=true,     
	citecolor=red,
	linkcolor=blue,     
	}

\usepackage{ntheorem}
\newtheorem{theorem}{Theorem}[section]
\newtheorem{lemma}[theorem]{Lemma} 
\newtheorem{proposition}[theorem]{Proposition}
\newtheorem{corollary}[theorem]{Corollary}
\newtheorem{predefinition}[theorem]{Definition}
\newenvironment{definition}{\begin{predefinition}\upshape}{\end{predefinition}}
\newtheorem{preremark}[theorem]{Remark}
\newenvironment{remark}{\begin{preremark}\upshape}{\end{preremark}}

\usepackage{enumitem}
\newlist{assumptions}{enumerate}{1}
\setlist[assumptions,1]{label=(A\arabic*), ref=(A\arabic*)}
\newlist{properties}{enumerate}{1}
\setlist[properties,1]{label=(A\arabic*), ref=(A\arabic*), start=3}

\numberwithin{equation}{section}
\numberwithin{figure}{section}

\newcommand{\bp}{{\it Proof. }}
\newcommand{\bpt}{{\it Proof of Theorem }}

\newcommand{\bpl}{{\it Proof of Lemma }}
\newcommand{\ep}{\hfill $\square$\\}

\newcommand{\be}{\begin{equation}}
\newcommand{\ee}{\end{equation}}
\newcommand{\bea}{\begin{eqnarray}}
\newcommand{\eea}{\end{eqnarray}}
\newcommand{\bee}{\begin{eqnarray*}}
\newcommand{\eee}{\end{eqnarray*}}

\def\eps{\varepsilon}

\catcode`@=11
\def\supess{\mathop{\operator@font Sup\,ess}}
\catcode`@=12

\def\NN{\mathbb{N}}

\def\RR{\mathbb{R}}

\def\TT{\mathbb{T}}
\def\ds{\displaystyle}

\def\pa{\partial}
\def\na{\nabla}

\def\lim{\mathop{\rm lim}}

\def\sup{\mathop{\rm sup}}
\def\exp{{\rm exp}}

\def\la{\langle}

\def\ra{\rangle}

\newcommand{\ud}{\mathrm{d}}
\newcommand{\ue}{\mathrm{e}}

\providecommand{\Ecal}{\mathcal{E}}

\providecommand{\Hcal}{\mathcal{H}}
\providecommand{\Vcal}{\mathcal{V}}
\begin{document}

\renewcommand{\refname}{References}
\bibliographystyle{alpha}

\pagestyle{fancy}
\fancyhead[L]{ }
\fancyhead[R]{}
\fancyfoot[C]{}
\fancyfoot[L]{ }
\fancyfoot[R]{}
\renewcommand{\headrulewidth}{0pt} 
\renewcommand{\footrulewidth}{0pt}

\newcommand{\montitre}{The generalized Vlasov--Fokker--Planck--Navier--Stokes
system in the whole space}

\newcommand{\auteur}{\textsc{Dahmane Dechicha}}

\newcommand{\affiliation}{
Division of Science, New York University Abu Dhabi\\
Saadiyat Island, P.O. Box 129188, UAE\\
\url{dd3940@nyu.edu}}

\begin{center}
{\bf\LARGE \montitre}\\[1.2cm]
{\large\auteur}\\[0.5cm]
\affiliation
\end{center}

\begin{abstract}
We study the generalized Vlasov--Fokker--Planck--Navier--Stokes system in the whole space for a prescribed velocity equilibrium, including Maxwellian, stretched-exponential and algebraic equilibria. We establish global existence of weak solutions in the natural entropy--energy class in every dimension $d\geqslant2$, without any $L^p$ assumption on the initial kinetic density for $p>1$. The proof relies on a logarithmic moment in both space and velocity and requires no spatial moment of positive order. In dimension two, we prove uniqueness of weak solutions under the same assumptions on the initial data and show that the fluid velocity belongs to $L^2_{\mathrm{loc}}(\RR_+;L^\infty(\RR^2))$.
For perturbations of the spatially homogeneous equilibrium, we establish local well-posedness for initial fluid velocities in $H^s$, $s>d/2-1$, and kinetic perturbations in $L^2_vH^{\max\{0,s-1\}}_x$. These solutions are global for arbitrarily large initial data in dimension two and for sufficiently small initial data in dimensions $d\geqslant3$. The global stability result requires no spectral gap assumption on the equilibrium and applies, in particular, to algebraic equilibria with infinite second velocity moment.
\end{abstract}

\medskip
\noindent{\bf 2020 Mathematics Subject Classification.}
Primary: 35Q30, 35Q84; Secondary: 35Q83, 35D30, 35D35, 35Q35.

\medskip
\noindent{\bf Keywords.}
Vlasov--Fokker--Planck--Navier--Stokes system; general equilibria; whole space; global weak solutions; uniqueness of weak solutions; entropy--energy estimates; strong solutions; global stability; heavy-tailed equilibria.

\tableofcontents

\section{Introduction and main results}

\subsection{The model and the whole-space framework}

Kinetic--fluid systems arise in the description of particles suspended in a fluid, as in the modeling of sprays, aerosols and sedimentation; see, for instance, \cite{BDGR17,Ertzbischoff-2024} and the references therein. The particles are described by a distribution function in phase space, while the surrounding fluid is governed by macroscopic equations. The interaction between the two phases is described by equal and opposite forces in the particle and fluid momentum equations.

In this paper, we are concerned with the generalized Vlasov--Fokker--Planck--Navier--Stokes (VFP--NS) system
\begin{equation}\label{VFPNS}
\left\{
\begin{array}{rcl}
\pa_t f+v\cdot\na_xf+\na_v\cdot\bigl[(u+\na_v\log F)f-\na_vf\bigr]&=&0,\\[2mm]
\pa_tu+(u\cdot\na_x)u-\Delta_xu+\na_xp+\ds\int_{\RR^d}(u+\na_v\log F)f\,\ud v&=&0,\\[2mm]
\na_x\cdot u&=&0,
\end{array}
\right.
\end{equation}
for $(t,x,v)\in\RR_+\times\RR^d\times\RR^d$, with $d\geqslant2$. Here, $f=f(t,x,v)\geqslant0$ denotes the particle distribution function, $u=u(t,x)$ the velocity of the incompressible fluid and $p=p(t,x)$ its pressure. The function $F$ is a prescribed positive equilibrium depending only on the velocity variable and normalized by
$$
\int_{\RR^d}F(v)\,\ud v=1.
$$
For the standard Maxwellian
$$
F(v)=\mu(v):=(2\pi)^{-d/2}\ue^{-\frac{|v|^2}{2}},
$$
we have $\na_v\log F=-v$, and \eqref{VFPNS} reduces to the classical VFP--NS system with the Stokes drag $u-v$ and diffusion in velocity. More generally, the Fokker--Planck operator associated with $F$ can be written as
$$
\Delta_vf-\na_v\cdot\bigl(f\na_v\log F\bigr)=\na_v\cdot\left(F\na_v\left(\frac fF\right)\right).
$$
The choice of the same force $u+\na_v\log F$ in both equations preserves the entropy--energy dissipation structure of the classical system while allowing for a much larger class of equilibria. In particular, $F$ need not be Gaussian, radially symmetric or rapidly decreasing. The class considered here includes exponentially decreasing equilibria as well as equilibria with algebraic tails, possibly with infinite second velocity moment.

The generalized VFP--NS system \eqref{VFPNS} was recently studied on the torus in \cite{DH26}, where global existence of weak solutions, their large-time behavior, local and global well-posedness of strong solutions and a weak uniqueness criterion in dimension two were established. The present work is a continuation of \cite{DH26} and is devoted to the study of the same system in the whole space.

\paragraph{Related works.}
The classical VFP--NS system has been studied both for large initial data and for perturbations of a global Maxwellian. In the whole space, global weak solutions in dimensions two and three, as well as global classical solutions in dimension two, were constructed in \cite{Chae-Kang}. More recently, the existence of suitable weak solutions and their partial regularity in dimension three were studied in \cite{Duan-Shi-Wang-Yu-2026}. In the periodic setting, global classical solutions near a Maxwellian and their convergence to equilibrium were established in \cite{GHMZ}. The uniqueness of weak solutions in a class of bounded kinetic densities and fluid velocities on $\TT^2$ was proved in \cite{FLR21} in connection with the derivation of the system from interacting particles.

For an inhomogeneous incompressible fluid, global well-posedness and large-time behavior of small perturbations of a Maxwellian in $\RR^3$ were studied in \cite{Li-Ni-Shou-Wang-2025}. Global existence and uniqueness of strong solutions allowing for large variations and discontinuities of the initial fluid density were recently established in \cite{Ni-2026}. We also refer to \cite{Me-Va--GWS} for global weak solutions in the compressible case and to \cite{Li-Ni-Wu-2024,Li-Shou-2026} for the study of strong solutions near equilibrium. Another direction of research concerns the hydrodynamic limits of kinetic--fluid systems, in particular the light-particle regime; see \cite{GJV-2d,choi2026quantitative} and the references therein.

A closely related system is the Vlasov--Navier--Stokes (VNS) system, obtained in the Maxwellian case by neglecting diffusion in velocity. Global existence of weak solutions in dimensions two and three was studied in \cite{Yu-2013}. In dimension two, uniqueness of weak solutions under a suitable decay assumption on the initial kinetic density was established both on the torus and in the whole space in \cite{HanKwan-Miot-Moussa-Moyano-2d}, by means of an optimal transport estimate. In dimension three, a uniqueness criterion for weak solutions in the whole space was recently obtained in \cite{HKMMM-3d}. The large-time behavior of solutions for small initial data in $\RR^3$ was investigated in \cite{Han-Kwan-VNS}, where polynomial decay estimates were established. We also refer to \cite{Danchin-VNS-3D} for global well-posedness in the Fujita--Kato framework and optimal decay estimates.

\paragraph{Main contributions and difficulties.}
One of the main differences between the periodic problem and the whole-space problem concerns the choice of the initial kinetic density. On the torus, the spatially homogeneous equilibrium $F$ has finite particle mass, and the relative entropy--energy is a natural quantity in the study of both weak and strong solutions. In the whole space, however,
$$
\int_{\RR^{2d}}F(v)\,\ud v \ud x= \infty.
$$
Consequently, the relative entropy--energy $\Ecal_{\rm rel}$ defined in \eqref{relative-entropy} is infinite for every nonnegative kinetic density of finite particle mass. On the other hand, perturbations of the form
$$
f=F+\sqrt Fg\geqslant0,\qquad g\in L^2(\RR^{2d}),
$$
have finite relative entropy but infinite particle mass. We are therefore led to consider two different classes of initial data in the study of weak and strong solutions.

Our first result concerns the global existence of weak solutions in the natural entropy--energy class in every dimension $d\geqslant2$, together with their uniqueness in dimension two. For kinetic densities of finite particle mass, we consider the free entropy--energy $\mathcal E$ defined in \eqref{free-entropy-energy}, which satisfies, at least formally,
$$
\frac{\ud}{\ud t}\mathcal E(f,u)+\mathcal D(f,u)=0,
$$
where $\mathcal D$ is the dissipation defined in \eqref{eq:dissipation}. Unlike the periodic case, the free entropy--energy is not bounded from below, even for a fixed particle mass. Thus the above identity does not provide, by itself, the estimates needed to construct global weak solutions. Another difficulty is that local compactness in the spatial variable does not prevent loss of particle mass at infinity.
To overcome these two difficulties, we combine the free entropy--energy with a logarithmic moment in both space and velocity. More precisely, the choice of the weight
$$
\Psi(x,v):=\log\bigl(\la x\ra+\la v\ra\bigr)
$$
allows us to obtain a lower bound for the modified entropy--energy and to control the particle mass outside large balls. The dependence of $\Psi$ on both variables is particularly useful in view of the transport term, since $|v\cdot\na_x\Psi|\leqslant1$. In particular, no spatial moment of positive order is required. For algebraic equilibria, no velocity moment of positive order is required either.

Another important point is that the existence of weak solutions is established without any $L^p$ assumption on the initial kinetic density for $p>1$. Indeed, the entropy and dissipation estimates suffice to pass to the limit in the nonlinear terms of both equations, independently of the space dimension. The same compactness argument applies to the periodic problem and allows us to remove the additional integrability assumptions on the initial kinetic density in the weak existence result of \cite{DH26}.

In dimension two, we prove uniqueness of weak solutions under the same assumptions on the initial data as for existence. In the absence of any additional integrability assumption on the kinetic density or its velocity moments, the main difficulty is to control the coupling terms arising in the comparison of two weak solutions. Taking advantage of diffusion in velocity, we establish additional integrability estimates on the spatial density $\rho:=\int_{\RR^d}f\,\ud v$ and the fluid velocity $u$. More precisely, we show that
$$
\rho\in L^2_{\mathrm{loc}}\bigl(\RR_+;L^p(\RR^2)\bigr),\qquad 1<p<\tfrac65,\qquad u\in L^2_{\mathrm{loc}}\bigl(\RR_+;L^\infty(\RR^2)\bigr).
$$
These estimates allow us to carry out the entropy comparison argument introduced in \cite{DH26} without imposing any further condition on the solutions.

Let us emphasize that the above results are of interest even for the classical VFP--NS system. In the Maxwellian case, global existence of weak solutions in arbitrary dimension $d\geqslant2$ and uniqueness in dimension two are obtained without assuming that the initial kinetic density is bounded. Moreover, a logarithmic moment in space and a second moment in velocity suffice for the moment assumptions in both results.

The second part of the paper is devoted to the study of strong solutions around the spatially homogeneous equilibrium $(F,0)$. We establish local well-posedness in every dimension $d\geqslant2$ for an initial fluid velocity with Sobolev regularity $s>d/2-1$, arbitrarily close to the Fujita--Kato critical regularity for the incompressible Navier--Stokes equations. The initial kinetic perturbation is required to have less regularity in the spatial variable, and no velocity derivatives are assumed. In dimension two, these solutions are global in time without any smallness assumption on the initial data.

In dimensions $d\geqslant3$, we establish global stability of the homogeneous equilibrium for sufficiently small initial data, under the same regularity assumptions as in the local theory. The main difficulty in extending the periodic argument to the whole space comes from the absence of the spatial Poincar\'e inequality. In particular, the dissipation in the coupled energy estimates does not control the $L^2_x$ norm of the fluid velocity. We overcome this difficulty by making use of the inequality
$$
\|u\|_{L^\infty_x}\lesssim\|\na_xu\|_{H^s_x},\qquad s>\tfrac d2-1,
$$
which holds in dimensions $d\geqslant3$ and fails in dimension two. Together with the Sobolev product estimates, this inequality allows us to control the nonlinear terms directly by the dissipation. In contrast to the periodic case, no macroscopic coercivity condition on $F$ is required. In particular, the global stability result applies to the whole class of algebraic equilibria considered in this paper.

Finally, we discuss two questions related to the large-time behavior of solutions. For kinetic densities of finite particle mass, we show that the vacuum is the only stationary solution in the entropy--energy class considered here. Conservation of particle mass therefore rules out convergence to equilibrium in $L^1(\RR^{2d})$ for nontrivial initial kinetic densities. For perturbations of the homogeneous equilibrium, we show that the coupled coercivity estimate used in the periodic setting fails in the whole space, even for the standard Maxwellian. Consequently, the global stability estimate obtained here does not, by itself, imply exponential decay.

\paragraph{Assumptions on the equilibrium $F$.}
We impose the following two structural assumptions on the equilibrium.
\begin{assumptions}
\item\label{A1} Positivity and normalization: 
$$
F(v)>0,\qquad \forall v\in\RR^d,
\qquad\hbox{and}\qquad
\int_{\RR^d}F(v)\,\ud v=1.
$$
\item\label{A2} Regularity and bounded logarithmic Laplacian:
$$
\log F\in L^1_{\mathrm{loc}}(\RR^d),
\qquad
\Delta_v\log F\in L^\infty(\RR^d).
$$
\end{assumptions}

The next two properties are consequences of Assumptions~\ref{A1}--\ref{A2}, rather than additional hypotheses.  We record them separately because they are repeatedly used below.
\begin{properties}
\item\label{A3} Growth of the equilibrium force:
$$
|\na_v\log F(v)|\lesssim\la v\ra,
\qquad \forall v\in\RR^d.
$$
\item\label{A4} Compatibility between force and confinement:
$$
|\na_v\log F(v)|^2\lesssim1+|\log F(v)|,
\qquad \forall v\in\RR^d.
$$
\end{properties}
Here and below, $\la v\ra=(1+|v|^2)^{1/2}$.  Properties~\ref{A3}--\ref{A4} are proved in \cite[Lemma~A.2]{DH26}.  In particular, the class contains anisotropic stretched exponentials and algebraic equilibria
\begin{equation}\label{eq:algebraic-class}
Z^{-1}\exp(-a\la Bv\ra^\alpha),\quad0<\alpha\leqslant2, \qquad\hbox{and}\qquad Z^{-1}\la Bv\ra^{-\gamma},\quad\gamma>d.
\end{equation}
Here $a>0$, $B$ is an invertible $d\times d$ real matrix, and $Z$ denotes the normalizing constant.

\begin{remark}{\bf (Local regularity of the equilibrium)}\label{rem:no-hidden-F}
Set $\phi=\log F$. Assumption \ref{A2} is understood in the sense of distributions. Local elliptic regularity gives
$$
\phi\in W^{2,p}_{\mathrm{loc}}(\RR^d) \qquad\text{for every }1<p<\infty.
$$
By Sobolev embedding, $\phi$ has a representative in $C^{1,\alpha}_{\mathrm{loc}}(\RR^d)$ for every $0<\alpha<1$. We use this representative and set $F=\ue^\phi$. In particular, $F$, $F^{-1}$, and $\na_v\log F$ are bounded on compact subsets.

In the weak theory, Property~\ref{A4} and the bound on $|\log F|f$ give all the required force integrability.  No Fisher-information bound on the initial datum and no spectral gap for $F$ are assumed. The velocity integration-by-parts identities used in the perturbative theory are recorded in Subsection~\ref{Section: strong sol}.
\end{remark}

\paragraph{Notation.} Throughout the paper, $C$ denotes a harmless positive constant that may change from line to line, and $A \lesssim B$ means $A \leqslant C B$. For functions $g$ depending on $(x,v)\in\RR^d\times\RR^d$, we use the shorthand notation 
$$ \|g\|_{L^p_vL^q_x} := \|g\|_{L^p_v(\RR^d;L^q_x(\RR^d))} \qquad \mbox{ and } \qquad \|g\|_{L^p_vH^\nu_x} := \|g\|_{L^p_v(\RR^d;H^\nu_x(\RR^d))} .$$
For $s\geqslant0$, we shall use the notation
\begin{equation}\label{eq:solenoidal-spaces}
H^s_\sigma(\RR^d) :=\bigl\{u\in H^s(\RR^d;\RR^d):\mathrm{div}_xu=0\bigr\}, \qquad L^2_\sigma(\RR^d):=H^0_\sigma(\RR^d).
\end{equation}
For quantities defined only almost everywhere in time, suprema and upper limits in time are understood in the essential sense. 

\subsection{Global weak solutions}

We consider nonnegative kinetic densities of finite particle mass. To control the entropy at spatial infinity, we use the logarithmic weight
\begin{equation}\label{def Psi-weight}
\Psi(x,v):=\log\bigl(\la x\ra+\la v\ra\bigr).
\end{equation}
For an integrable density, finiteness of its $\Psi$-moment is equivalent, up to harmless constants, to the separate conditions $\log\la x\ra f\in L^1(\RR^{2d})$ and $\log\la v\ra f\in L^1(\RR^{2d})$.

\noindent We use the free entropy--energy and dissipation
\begin{equation}\label{free-entropy-energy}
\mathcal E(f,u) :=\frac12\|u\|_{L^2_x}^2 +\int_{\RR^{2d}}\left[f\log\left(\frac fF\right)-f\right]\ud v \ud x,
\end{equation}
\begin{equation}\label{eq:dissipation}
\mathcal D(f,u) := \int_{\RR^d}|\na_x u|^2\,\ud x +\int_{\RR^{2d}} \left|u-\na_v\log\left(\frac fF\right)\right|^2f\,\ud v \ud x.
\end{equation}

\begin{remark}
Note that the free entropy--energy \eqref{free-entropy-energy} differs from the \emph{relative} entropy--energy $\mathcal E_{\mathrm{rel}}$ defined by
\begin{equation}\label{relative-entropy}
\mathcal E_{\mathrm{rel}}(f,u) := \frac12\|u\|_{L^2_x}^2 + \int_{\RR^{2d}}\left[f\log\left(\frac fF\right)-f+F\right]\ud v \ud x .
\end{equation}
The latter is nonnegative and convex, but need not be finite for an arbitrary $f$. However, $\mathcal E_{\mathrm{rel}}(f,u)=\infty$ for every nonnegative $f\in L^1(\RR^{2d})$. Indeed, convexity gives 
$$ s\log s-s+1\geqslant \frac12-s\log 2 \qquad \text{for } \ s\geqslant 0 . $$
Taking $s=f/F$ and integrating over $B_R\times\RR^d$, we obtain a lower bound of $\frac12|B_R|-(\log 2)\|f\|_{L^1_{x,v}}$, which tends to $\infty$ as $R\to\infty$.\end{remark}

\begin{definition}{\bf (Weak solution)}\label{def:weak}
A pair $(f,u)$ is a weak solution of \eqref{VFPNS} if $f\geqslant0$,
$$
f\bigl(1+|\log f|+|\log F|+\Psi\bigr) \in L^\infty_{\mathrm{loc}}\bigl(\RR_+;L^1(\RR^{2d})\bigr), \qquad u\in L^\infty_{\mathrm{loc}}\bigl(\RR_+;L^2_\sigma(\RR^d)\bigr) \cap L^2_{\mathrm{loc}}\bigl(\RR_+;\dot H^1_\sigma(\RR^d)\bigr),
$$
and the following identities hold.  
\begin{itemize}
	\item For every $\varphi\in C_c^\infty(\RR_+\times\RR^{d}\times\RR^d)$,
$$
\int_{\RR^{2d}}f_0\varphi(0)\,\ud v \ud x +\int_0^\infty\!\!\int_{\RR^{2d}}f \bigl[\pa_t\varphi+v\cdot\na_x\varphi +(u+\na_v\log F)\cdot\na_v\varphi+\Delta_v\varphi\bigr] \,\ud v \ud x \ud t=0.
$$
	\item For every divergence-free $\phi\in C_c^\infty(\RR_+\times\RR^d;\RR^d)$,
\begin{gather} \label{eq:weak-fluid}
-\int_0^\infty\!\!\int_{\RR^d}u\cdot\pa_t\phi\,\ud x \ud t -\int_0^\infty\!\!\int_{\RR^d}(u\otimes u):\na_x\phi\,\ud x \ud t +\int_0^\infty\!\!\int_{\RR^d}\na_xu:\na_x\phi\,\ud x \ud t \nonumber \\
+\int_0^\infty\!\!\int_{\RR^{2d}}(u+\na_v\log F)f\cdot\phi \,\ud v \ud x \ud t =\int_{\RR^d}u_0\cdot\phi(0)\,\ud x.
\end{gather}
\end{itemize}
Finally, the entropy--energy--dissipation inequality
\begin{equation}\label{eq:weak-energy}
\mathcal E(f(t),u(t))
+\int_0^t\mathcal D(f(\tau),u(\tau))\,\ud\tau
\leqslant\mathcal E(f_0,u_0)
\end{equation}
holds for almost every $t\in\RR_+$.
\end{definition}

\begin{theorem}[Global weak solutions]\label{thm:weak}
Let $d\geqslant2$. Suppose that $F$ satisfies Assumptions~\ref{A1}--\ref{A2}, and 
assume that $f_0\geqslant0$, $u_0\in L^2_\sigma(\RR^d)$ and
\begin{equation}\label{eq:weak-initial-data}
\int_{\RR^{2d}}f_0\bigl(1+|\log f_0|+|\log F|+\Psi\bigr)\,\ud v \ud x<\infty,
\end{equation}
where $\Psi$ is defined in \eqref{def Psi-weight}. Then system~\eqref{VFPNS} admits a global weak solution $(f,u)$ in the sense of Definition~\ref{def:weak}. Moreover, the kinetic mass is conserved:
$$
\int_{\RR^{2d}}f(t,x,v)\,\ud v \ud x=\int_{\RR^{2d}}f_0(x,v)\,\ud v \ud x
$$
for almost every $t>0$.
\end{theorem}

We make a few remarks concerning the assumptions on the initial kinetic density and compare Theorem~\ref{thm:weak} with the corresponding results in the Maxwellian and periodic settings.

\begin{remark}
The two conditions $\Psi f_0\in L^1(\RR^{2d})$ and $|\log F|f_0\in L^1(\RR^{2d})$ play different roles. The first one controls the free entropy--energy from below when combined with the logarithmic moment and prevents loss of particle mass at infinity. The second one, already present in \cite{DH26}, is used to control the term involving $\na_v\log F$ by means of Property~\ref{A4}.

\noindent For the algebraic equilibria in \eqref{eq:algebraic-class}, we have $|\log F(v)|\simeq\log\la v\ra$ for large $|v|$. In this case, the second condition follows from the first one, and no positive-order moment in either $x$ or $v$ is required.
\end{remark}

\begin{remark}{\bf (The Maxwellian case)}
For the standard Maxwellian $F=\mu$, we have $\na_v\log\mu=-v$ and
$$
|\log\mu(v)|=\tfrac d2\log(2\pi)+\tfrac{|v|^2}{2}.
$$
Since $\log\la x\ra\leqslant\Psi(x,v)\leqslant\log2+\log\la x\ra+\log\la v\ra$, condition \eqref{eq:weak-initial-data} reduces to
\begin{equation}\label{eq:Maxwellian-weak-data}
\int_{\RR^{2d}}f_0\bigl(1+|\log f_0|+|v|^2+\log\la x\ra\bigr)\,\ud v \ud x<\infty.
\end{equation}
For this system, global weak solutions in $\RR^2$ and $\RR^3$ were constructed in \cite{Chae-Kang} for initial kinetic densities $f_0\in L^1(\RR^{2d})\cap L^\infty(\RR^{2d})$ with finite absolute entropy and finite second moments in both position and velocity. More recently, the existence of suitable weak solutions in $\RR^3$ was established in \cite[Theorem~1.2]{Duan-Shi-Wang-Yu-2026} for bounded initial kinetic densities with a finite second moment in $x$ and a finite velocity moment of order at least three. The latter work also addresses the partial regularity of suitable weak solutions.

\noindent Theorem~\ref{thm:weak} gives global existence of weak solutions in every dimension $d\geqslant2$, without any $L^p$ assumption on $f_0$ for $p>1$. Moreover, while the second velocity moment is retained, the second spatial moment is replaced by a logarithmic one. In particular, no spatial moment of positive order is required.
\end{remark}

\begin{remark}{\bf (The periodic case)}
The compactness argument of Subsection~\ref{Subsec: proof of global weak sol} also applies on $\TT^d$. Consequently, the additional integrability assumptions
$$
f_0\in L^{2p-1}(\TT^d\times\RR^d),\qquad \la v\ra^rf_0^p\in L^1(\TT^d\times\RR^d)
$$
in \cite[Theorem~1.5]{DH26} can be removed for the existence of global weak solutions. The propagation of these bounds, whenever they hold initially, follows from Lemma~\ref{lem:weak-L^p moments}.
\end{remark}

\paragraph{Idea of the proof.}
The first difficulty comes from the fact that the free entropy--energy is not bounded from below, even for a fixed particle mass. We overcome this difficulty by introducing a probability density on $\RR^{2d}$ and combining the free entropy--energy with the logarithmic moments of $f$. The resulting nonnegative functional allows us to control both the entropy of $f$ and the mass outside large balls in $\RR^{2d}$.

\noindent The construction of approximate solutions follows the main steps of \cite[Section~2]{DH26}. We first solve the Vlasov--Fokker--Planck equation with a prescribed bounded velocity field and then the Navier--Stokes equations by a Galerkin approximation. A suitable truncation of the velocity field in both equations allows us to apply Banach's fixed-point theorem while preserving the entropy--energy dissipation. The resulting estimates allow us to remove the truncation. Uniqueness of the approximate solutions ensures their compatibility on different time intervals.

\noindent The main point in passing to the limit is to identify the limits of the nonlinear terms $u_nf_n$ and $\rho_nu_n$ without any uniform $L^p$ bound on $f_n$ or $\rho_n$ for $p>1$. For this purpose, we combine the uniform integrability of $f_n$ with the estimate
$$
\int_0^T\!\!\int_{\RR^{2d}}|u_n|^2f_n\,\ud v \ud x \ud t\leqslant C_T
$$
to obtain the uniform integrability of $u_nf_n$. Together with the almost everywhere convergence of $u_n$, this allows us to identify both nonlinear terms in every dimension $d\geqslant2$. Finally, the evolution equation for the logarithmic moment yields its strong convergence, which is needed to pass to the limit in the free entropy--energy inequality. \medskip

In dimension two, we also have the following uniqueness result.

\begin{theorem}[Weak uniqueness and additional regularity in dimension two]\label{thm:weak-uniqueness}
Let $d=2$ and assume that the initial data $(f_0,u_0)$ satisfy the assumptions of Theorem~\ref{thm:weak}. Then, the global weak solution $(f,u)$ of \eqref{VFPNS} is unique. Moreover, for every $1<p<6/5$,
$$
\rho\in L^2_{\mathrm{loc}}\bigl(\RR_+;L^p(\RR^2)\bigr),\qquad u\in L^2_{\mathrm{loc}}\bigl(\RR_+;L^\infty(\RR^2)\bigr).
$$
\end{theorem}

We briefly discuss the consequences of Theorem~\ref{thm:weak-uniqueness} in the Maxwellian case and explain how the argument also applies to the periodic problem.

\begin{remark}
For the standard Maxwellian, Theorem~\ref{thm:weak-uniqueness} gives uniqueness of weak solutions under condition \eqref{eq:Maxwellian-weak-data} with $d=2$. In particular, no velocity moment of order strictly greater than two is required. We recall that the two-dimensional uniqueness result in \cite{Chae-Kang} concerns classical solutions with additional regularity assumptions on the initial data.

\noindent The argument also applies to the periodic problem. More precisely, under the assumptions of \cite[Theorem~1.5]{DH26}, the additional logarithmic integrability condition on
$$
q_f(t,x):=\int_{\RR^2}|\na_v\log F(v)|^2f(t,x,v)\,\ud v
$$
in \cite[Theorem~1.19]{DH26} can be removed; see Remark~\ref{rem:periodic-weak-uniqueness} below. In the Maxwellian case, this quantity is simply the local kinetic energy density.
\end{remark}

\paragraph{Idea of the proof.}
As in \cite[Subsection~5.2]{DH26}, we combine an entropy estimate for the two kinetic densities with an energy estimate for the difference of the fluid velocities. The main difficulty here is that the entropy--energy estimates alone do not provide a uniform $L^p_x$ bound on the spatial density $\rho$ for any $p>1$.
We first use the regularizing effect of the Kolmogorov equation to show that, for every $T>0$,
$$
\rho\in L^2\bigl(0,T;L^p(\RR^2)\bigr),\qquad 1<p<\tfrac 65.
$$
We then establish the uniform integrability of the spatial entropy by propagating a suitable truncation of the relative entropy with respect to the probability density introduced in the proof of Theorem~\ref{thm:weak}. Combining this property with a dyadic decomposition of the fluid equation, we control the contribution of $\rho u$ at high frequencies and obtain
$$
u\in L^2\bigl(0,T;L^\infty(\RR^2)\bigr).
$$
The first estimate, together with a logarithmic estimate derived from the Trudinger--Moser inequality on $\RR^2$, allows us to control the coupling term involving $\na_v\log F$. The second estimate allows us to absorb part of the remaining coupling term by the fluid dissipation. We conclude by Osgood's lemma.

\subsection{Strong solutions around the homogeneous equilibrium}\label{Section: strong sol}

We now turn to the study of strong solutions around the spatially homogeneous equilibrium $(F,0)$. In this setting, the kinetic density has infinite particle mass. We write
\begin{equation}\label{eq:perturbation}
f=F+\sqrt Fg, \qquad K(g):=\sqrt F\,\na_v\left(\frac g{\sqrt F}\right), \qquad \Lambda^s :=(-\Delta_x)^{s/2}.
\end{equation}
\begin{theorem}[Strong solutions] \label{thm:strong}
Let $d\geqslant2$, $s>d/2-1$, and $s':=\max\{0,s-1\}$.  Suppose that $F$ satisfies Assumptions~\ref{A1}--\ref{A2}.  If
$$
(g_0,u_0)\in L^2_vH^{s'}_x\times H^s_\sigma(\RR^d), \qquad F+\sqrt Fg_0\geqslant0,
$$
then there exists a time $T=T\bigl(\|g_0\|_{L^2_vH^{s'}_x},\|u_0\|_{H^s_x}\bigr)>0$ and a unique strong solution $(f,u)$ of \eqref{VFPNS}, with $f=F+\sqrt Fg\geqslant0$, satisfying
\begin{align}\label{eq:strong-reg}
g\in C\bigl([0,T];L^2_vH^{s'}_x\bigr),\qquad K(g)\in L^2\bigl(0,T;L^2_vH^{s'}_x\bigr),\qquad u\in C\bigl([0,T];H^s_\sigma\bigr) \cap L^2\bigl(0,T;H^{s+1}_\sigma\bigr).
\end{align}
If $T_{\max}<\infty$ is the maximal existence time, then
\begin{equation}\label{eq:whole-blow-up-alternative}
\limsup_{t\to T_{\max}} \left(\|g(t)\|_{L^2_vH^{s'}_x}+\|u(t)\|_{H^s}\right)= \infty.
\end{equation}
If $d=2$, then $T_{\max}=\infty$ for every $s>0$ and for arbitrary initial data in the above class. In particular, \eqref{eq:strong-reg} holds for every $T>0$. 
\end{theorem}

Before turning to the global stability result in higher dimensions, we make two remarks concerning the relation between weak and strong solutions and the case of large initial data in dimension two.
\begin{remark}
In contrast to the periodic case discussed in \cite[Remark~1.15]{DH26}, the initial data of Theorems~\ref{thm:strong} and~\ref{thm:GWP} do not satisfy the hypotheses of Theorem~\ref{thm:weak}. Indeed, $f_0=F+\sqrt F\,g_0\geqslant0$ with $g_0\in L^2_{x,v}$ has infinite particle mass on $\RR^d_x$, whereas Theorem~\ref{thm:weak} requires $f_0\in L^1(\RR^{2d})$. Thus the weak and strong theories developed here concern two different classes of initial data.
\end{remark}

\begin{remark}{\bf (The two-dimensional Maxwellian case)}
Global classical solutions for large initial data in $\RR^2$ were constructed in \cite[Theorem~2]{Chae-Kang}. Besides the integrability and moment assumptions on $f_0$, the initial regularity required there includes
$$
\na_xu_0\in L^q(\RR^2),\qquad \la v\ra^kf_0,\ \la v\ra^k\na_xf_0\in L^q(\RR^2\times\RR^2),
$$
for some $q>2$ and $k>3-2/q$. As pointed out in the preceding remark, the two results concern different classes of initial data. For perturbations of the homogeneous Maxwellian, Theorem~\ref{thm:strong} gives global well-posedness for arbitrarily large data with $u_0\in H^s_\sigma(\RR^2)$ for every $s>0$. In particular, for $0<s\leqslant1$, no spatial or velocity derivatives of $g_0$ are required.
\end{remark}

\paragraph{Idea of the proof.}
The proof of local well-posedness follows that of \cite[Subsection~4.1]{DH26}. For a prescribed velocity field, we first solve the linear kinetic equation and establish estimates for $g$ and $K(g)$ at the level of $s'$ spatial derivatives. We then use the regularity of the Navier--Stokes equations to obtain the desired estimates for $u$ in $H^s_x$. A stability estimate for the kinetic equation with respect to the prescribed velocity field allows us to conclude by a fixed-point argument for sufficiently small time.

\noindent In dimension two, the relative entropy--energy inequality gives
$$
\sup_{0\leqslant t<T_{\max}}\|u(t)\|_{L^2_x}^2+\int_0^{T_{\max}}\|\na_xu(t)\|_{L^2_x}^2\,\ud t\leqslant C(f_0,u_0),
$$
where $T_{\max}$ denotes the maximal time of existence. This estimate is particularly useful in the whole space, where the Poincar\'e inequality is no longer available. For $0<s<2$, we combine the energy estimates for the coupled system with the Brezis--Gallou\"et inequality to obtain a Gr\"onwall inequality for the logarithm of the Sobolev energy. The preceding estimate then prevents blow-up in finite time. The case $s\geqslant2$ follows by successively propagating higher Sobolev regularity. \medskip

\begin{theorem}[Global stability] \label{thm:GWP}
Let $d\geqslant3$, $s>d/2-1$, and $s'=\max\{0,s-1\}$.  Suppose that $F$ satisfies Assumptions~\ref{A1}--\ref{A2}.  There exists $\eps_s>0$ such that, if
$$
(g_0,u_0)\in L^2_vH^{s'}_x\times H^s_\sigma(\RR^d), \qquad F+\sqrt Fg_0\geqslant0, \qquad \|g_0\|_{L^2_vH^{s'}_x}+\|u_0\|_{H^s_x}\leqslant\eps_s,
$$
then system \eqref{VFPNS} has a unique global strong solution with
$$
g\in C\bigl(\RR_+;L^2_vH^{s'}_x\bigr),\qquad K(g)\in L^2_{\rm loc}\bigl(\RR_+;L^2_vH^{s'}_x\bigr), \qquad u\in C\bigl(\RR_+;H^s_\sigma\bigr)\cap L^2_{\rm loc}\bigl(\RR_+;H^{s+1}_\sigma\bigr).
$$
Moreover, for a constant $C_{d,s}$,
\begin{equation}\label{eq:small-global-bound}
\sup_{t\geqslant0}\left(\|g(t)\|_{L^2_vH^{s'}_x}^2+\|u(t)\|_{H^s_x}^2\right) +\int_0^\infty \|\na_x u(t)\|_{H^s_x}^2\,\ud t \leqslant C_{d,s} \left(\|g_0\|_{L^2_vH^{s'}_x}^2+\|u_0\|_{H^s_x}^2\right).
\end{equation}
\end{theorem}

Theorem~\ref{thm:strong} gives global well-posedness for arbitrarily large initial data in dimension two, whereas Theorem~\ref{thm:GWP} establishes global stability for small initial data in dimensions $d\geqslant3$. In both cases, global existence is obtained under the same regularity assumptions as in the local theory. \medskip

We conclude the presentation of our main results by comparing Theorem~\ref{thm:GWP} with recent results for the Maxwellian in dimension three and with the periodic stability result of \cite{DH26}.

\begin{remark}{\bf (The Maxwellian case in dimension three)}
For the incompressible inhomogeneous Navier--Stokes--Vlasov--Fokker--Planck system in $\RR^3$, global existence and uniqueness of strong solutions around a Maxwellian were recently established in \cite[Theorem~1.1]{Ni-2026} for small initial velocities in $H^1_x$ and small kinetic perturbations in $L^2_vH^2_x$. The fluid density is allowed to be discontinuous, provided that it is bounded and bounded away from zero.

\noindent When the fluid density is constant and equal to one, Theorem~\ref{thm:GWP} applies, for $s=1$, to small initial data
$$
u_0\in H^1_\sigma(\RR^3),\qquad g_0\in L^2(\RR^3\times\RR^3).
$$
In fact, the same regularity on $g_0$ is sufficient for every $1/2<s\leqslant1$. In this range, no spatial or velocity derivatives of the initial kinetic perturbation are required.
\end{remark}

\begin{remark}{\bf (Comparison with the periodic stability result)}
The global stability result in \cite[Theorem~1.14]{DH26} relies on a macroscopic coercivity condition on the equilibrium $F$, together with constraints on the initial relative mass and total momentum. Neither the macroscopic coercivity condition nor these constraints are required in Theorem~\ref{thm:GWP}. This distinction is particularly relevant for algebraic equilibria
$$
F(v)=C_\gamma\la v\ra^{-\gamma},\qquad \gamma>d.
$$
Indeed, the macroscopic coercivity condition used in the periodic setting is verified for $\gamma>d+4$; see \cite[Remark~4.9]{DH26}. In contrast, Theorem~\ref{thm:GWP} applies to the full range $\gamma>d$, including equilibria with infinite second velocity moment.

\noindent No spectral gap assumption on $F$ is required. However, as shown in Proposition~\ref{prop:no-coercivity} below, the coupled coercivity estimate used in the periodic setting fails in the whole space, even for the standard Maxwellian. Consequently, the global stability estimate \eqref{eq:small-global-bound} alone does not imply exponential decay.
\end{remark}

\paragraph{Idea of the proof.}
The periodic small-data argument uses a coupled coercivity estimate to recover control of the fluid mean. Such an estimate is unavailable in the whole space, even under the constraints of zero relative mass and zero total momentum. The main observation is that, in dimensions $d\geqslant3$, we have
$$
\|u\|_{L^\infty_x}\lesssim\|\na_xu\|_{H^s_x},\qquad s>\tfrac d2-1.
$$
Together with the Sobolev product estimates, this inequality allows us to control the nonlinear terms directly by the dissipation, provided that the Sobolev norms of the solution remain sufficiently small.

\noindent To obtain a global result with the same regularity as in the local theory, we combine the energy identities for the coupled system at the levels $0$ and $s'$ with an energy estimate for the fluid equation at the level $s$. In particular, we do not need to differentiate the kinetic equation up to order $s$. We obtain an inequality of the form
$$
\frac{\ud}{\ud t}\mathbf E_s(t)+\mathbf D_s(t)\leqslant C_s\mathbf E_s(t)^{1/2}\mathbf D_s(t),
$$
where $\mathbf E_s$ is equivalent to $\|g\|_{\Hcal^{s'}}^2+\|u\|_{H^s_x}^2$ and $\mathbf D_s$ denotes the corresponding dissipation. A continuity argument then shows that sufficiently small initial data remain small throughout the interval of existence. Global existence follows from the continuation criterion.

\paragraph{Organization of the paper.}
Section~\ref{sec:finite-mass-proof} is devoted to the study of weak solutions. We first establish the \emph{a priori} estimates and construct global weak solutions in every dimension $d\geqslant2$. We then prove uniqueness in dimension two. In Section~\ref{Sec:strong sol}, we study strong solutions around the spatially homogeneous equilibrium $(F,0)$. After establishing local well-posedness, we prove global existence for arbitrary initial data in dimension two and global stability for small initial data in dimensions $d\geqslant3$. Finally, Section~\ref{sec:obstruction} discusses some differences between the periodic and whole-space problems. We characterize stationary solutions with finite particle mass and show that the coupled coercivity estimate used in the periodic setting fails in the whole space.

\section{Global weak solutions}\label{sec:finite-mass-proof}
In this section we first prove Theorem~\ref{thm:weak}, which establishes global existence of weak solutions to the generalized VFP--NS system on $\RR^d$ for $d\geqslant2$, and then Theorem~\ref{thm:weak-uniqueness}, which establishes their uniqueness in dimension two. For the existence proof, we follow the construction in \cite[Section~2]{DH26} and explain the changes needed in the whole space. We begin in Subsection~\ref{Subsec: weak a priori estimates} by combining the free energy with the logarithmic moments to obtain a finite, nonnegative functional from which we derive the a priori estimates for the coupled system. In Subsection~\ref{Subsec: approximation of VFP-NS}, we study the VFP equation with a prescribed bounded velocity field, approximate the Navier--Stokes equation by the Galerkin method, and use Banach's fixed-point theorem to construct a unique global solution of the coupled approximate system. In Subsection~\ref{Subsec: proof of global weak sol}, we pass to the limit to prove Theorem~\ref{thm:weak}. Finally, Subsection~\ref{Subsec:weak-uniqueness} is devoted to the proof of Theorem~\ref{thm:weak-uniqueness} on weak uniqueness in dimension two. \medskip

Throughout this section, we assume that the equilibrium $F$ satisfies Assumptions~\ref{A1}--\ref{A2}. In particular, Properties~\ref{A3}--\ref{A4} hold.

\subsection{Modified free energy and a priori estimates}\label{Subsec: weak a priori estimates}

Unlike the periodic entropy--energy in \cite{DH26}, the free entropy--energy in \eqref{free-entropy-energy} does not contain the additive term $F(v)$, since its integral over $\RR^{2d}$ is infinite. Even at fixed particle mass, the free entropy--energy is not bounded from below. Indeed, let $\eta$ be a smooth, compactly supported probability density on $\RR^d$ and set $f_R(x,v):=R^{-d}\eta(x/R)F(v)$. Then $f_R$ has unit mass for every $R>0$, whereas
$$
\mathcal E(f_R,0)=\int_{\RR^d}\eta(x)\log\eta(x)\,\ud x-d\log R-1\longrightarrow-\infty\qquad\text{ as } \ R\to\infty.
$$
This loss of a lower bound as the particles spread in $x$ motivates the introduction of the spatial logarithmic moment in the modified free entropy--energy.

\paragraph{Conservation of mass and entropy--energy dissipation.} Formally, integrating the kinetic equation in $(x,v)$ gives conservation of particle mass:
\begin{equation}\label{conservation mass}
\frac{\ud}{\ud t}\int_{\RR^{2d}}f\,\ud v \ud x=0.
\end{equation}
Testing the kinetic equation with $\log(f/F)$ and the fluid equation with $u$, and adding the resulting identities, gives the entropy--energy--dissipation identity
\begin{equation}\label{free energy-entropy-dissipation}
\frac{\ud}{\ud t}\mathcal E(f,u)+\mathcal D(f,u)=0.
\end{equation}
For sufficiently regular solutions with adequate decay at infinity, these calculations are justified as in \cite[Section~2]{DH26}, with an additional cutoff in $x$ to justify integration by parts on $\RR^d$. For the weak solutions constructed below, particle mass is conserved and the entropy--energy--dissipation relation holds as an inequality.

Before deriving the a priori estimates, we introduce the following notation. Since $f\geqslant0$, conservation of mass gives
$$
M_f:=\int_{\RR^{2d}}f_0\,\ud v \ud x=\int_{\RR^{2d}}f(t)\,\ud v \ud x=\|f(t)\|_{L^1(\RR^{2d})}.
$$
With $\Psi$ defined in \eqref{def Psi-weight}, set
\begin{equation}\label{def P and W}
P(t):=\int_{\RR^{2d}}\Psi(x,v)f(t,x,v)\,\ud v \ud x,\qquad W(t):=\int_{\RR^{2d}}|\log F(v)|f(t,x,v)\,\ud v \ud x.
\end{equation}
Finally, fix $a>d$ and define
\begin{equation}\label{eq:phase-reference}
Z_a:=\int_{\RR^{2d}}F(v)\,\ue^{-a\Psi(x,v)}\,\ud v \ud x,\qquad \mathsf F\!_a(x,v):=Z_a^{-1}F(v)\,\ue^{-a\Psi(x,v)}.
\end{equation}
Since $\ue^{-a\Psi(x,v)}\leqslant\la x\ra^{-a}$ and $F$ is a probability density, we have $0<Z_a<\infty$. Thus $\mathsf F\!_a$ is a probability density on $\RR^{2d}$.

\begin{lemma}[Whole-space entropy and moment estimate]\label{lem:modified-energy}
Let $(f,u)$ be a smooth solution to \eqref{VFPNS} with $f\geqslant0$, $u_0\in L^2_\sigma(\RR^d)$ and $f_0(1+|\log f_0|+|\log F|+\Psi)\in L^1(\RR^{2d})$. Then there exists a constant $C_{a,M_f}$ such that the functional
\begin{equation}\label{eq:modified-functional}
\mathcal Y_a(t):=\mathcal E(f(t),u(t))+2aP(t)+W(t)+C_{a,M_f}
\end{equation}
is nonnegative and satisfies
\begin{equation}\label{entropy-dissipation-modified}
\frac{\ud}{\ud t}\mathcal Y_a(t)+\frac12\mathcal D(f(t),u(t))\leqslant C_{a,F,M_f}\bigl(1+\mathcal Y_a(t)\bigr).
\end{equation}
In particular, for every $T>0$,
\begin{equation}\label{ineq:weak entropy-energy-dissipation-modified}
\sup_{0\leqslant t\leqslant T}\bigl(\mathcal Y_a(t)+aP(t)+W(t)\bigr)+\int_0^T\mathcal D(f(t),u(t))\,\ud t\leqslant C_T.
\end{equation}
The constant $C_T$ depends only on $T$, the equilibrium $F$ and the initial data $(f_0,u_0)$.
\end{lemma}

\noindent \bp For a smooth solution define the kinetic flux
\begin{equation}\label{eq:flux}
G:=(u+\na_v\log F)f-\na_vf =\left(u-\na_v\log\left(\frac fF\right)\right)f.
\end{equation}
Since the kinetic equation reads $\pa_tf+v\cdot\na_xf+\na_v\cdot G=0$, observe that
\begin{equation}\label{eq:Psi-derivatives}
|v\cdot\na_x\Psi|\leqslant1, \qquad |\na_v\Psi|\leqslant1.
\end{equation}
Consequently, for every $\delta>0$,
\begin{align}\label{eq:Pprime}
\frac{\ud}{\ud t}P(t) &=\int_{\RR^{2d}} v\cdot\na_x\Psi f \, \ud v \ud x +\int_{\RR^{2d}} \na_v\Psi\cdot G \, \ud v \ud x  \leqslant C_\delta M_f +\delta\int_{\RR^{2d}} \frac{|G|^2}{f}\, \ud v \ud x.
\end{align}
Approximating $z\mapsto |z|$ by smooth convex functions and using $|\na_v|\log F||\leqslant|\na_v\log F|$, \eqref{eq:flux}, and Property~\ref{A4}, we obtain
\begin{align}\label{eq:Wprime}
\frac{\ud}{\ud t}W(t) =\int_{\RR^{2d}} \na_v|\log F|\cdot G \, \ud v \ud x  &\leqslant\delta\int_{\RR^{2d}} \frac{|G|^2}{f} \, \ud v \ud x +C_\delta\int_{\RR^{2d}} |\na_v\log F|^2f \, \ud v \ud x \nonumber \\
&\leqslant\delta\int_{\RR^{2d}} \frac{|G|^2}{f} \, \ud v \ud x +C_{\delta,F}\bigl(M_f+W(t)\bigr). 
\end{align}
It remains to prove a lower bound for the modified free entropy--energy. If $M_f=0$, then $f=0$ by nonnegativity and conservation of mass, and the conclusion follows from the fluid energy identity with $C_{a,0}=0$. Assume henceforth that $M_f>0$. Since $f$ and $M_f\,\mathsf F\!_a$ have the same mass, we have
\begin{equation}\label{eq:relative-lower}
\int_{\RR^{2d}}f\log\left(\frac{f}{M_f\,\mathsf F\!_a}\right)\,\ud v \ud x=\int_{\RR^{2d}}\left[f\log\left(\frac{f}{M_f\,\mathsf F\!_a}\right)-f+M_f\,\mathsf F\!_a\right]\,\ud v \ud x\geqslant0,
\end{equation}
where the inequality follows from $s\log s-s+1\geqslant0$ for $s\geqslant0$. Since $\log(\mathsf F\!_a/F)=-a\Psi-\log Z_a$, choosing
$$
C_{a,M_f} :=M_f-M_f\log M_f+M_f\log Z_a
$$
gives the exact identity
\begin{align}\label{eq:lower-Y}
\mathcal E(f,u)+aP+C_{a,M_f} =\frac12\|u\|_{L^2_x}^2 +\int_{\RR^{2d}} f\log\left(\frac{f}{M_f\,\mathsf F\!_a}\right) \ud v \ud x.
\end{align}
It follows from \eqref{eq:modified-functional} that 
\begin{equation}\label{eq:Y-controls}
\mathcal Y_a =\frac12\|u\|_{L^2_x}^2 +\int_{\RR^{2d}} f\log\left(\frac{f}{M_f\,\mathsf F\!_a}\right) \ud v \ud x +aP+W\geqslant0.
\end{equation}
Multiplying \eqref{eq:Pprime} by $2a$ and adding the resulting inequality and \eqref{eq:Wprime} to \eqref{free energy-entropy-dissipation}, we obtain
$$
\frac{\ud}{\ud t}\mathcal Y_a +\|\na u\|_{L^2_x}^2 +\bigl(1-(2a+1)\delta\bigr) \int_{\RR^{2d}}\frac{|G|^2}{f}\,\ud v \ud x \leqslant 2aC_\delta M_f+C_{\delta,F}(M_f+W).
$$
Choose $\delta>0$ so that $(2a+1)\delta\leqslant1/2$. Since \eqref{eq:Y-controls} implies $0\leqslant W\leqslant\mathcal Y_a$, we obtain
$$
\frac{\ud}{\ud t}\mathcal Y_a +\frac12\mathcal D(f,u) \leqslant C_{a,F,M_f}\bigl(1+\mathcal Y_a\bigr),
$$ 
which is \eqref{entropy-dissipation-modified}. Gr\"onwall's lemma gives a bound for $\mathcal Y_a$ on $[0,T]$. Since 
$$ aP(t)+W(t)\leqslant\mathcal Y_a(t) $$ 
by \eqref{eq:Y-controls}, this also bounds both moments. Integrating \eqref{entropy-dissipation-modified} over $(0,T)$ yields the stated bound for $\int_0^T\mathcal D(f(t),u(t))\,\ud t$.
\ep

We now establish the modified entropy--energy inequality for weak solutions. Its integrated form also gives the estimate at $t=0$ used in the proof of uniqueness.

\begin{proposition}[Modified entropy--energy inequality]\label{prop:weak-modified-energy}
Let $(f,u)$ be a weak solution to \eqref{VFPNS} in the sense of Definition~\ref{def:weak}, and let $a>d$. Then the functional $\mathcal Y_a$ defined in \eqref{eq:modified-functional} satisfies, for almost every $t>0$,
\begin{equation}\label{eq:weak-modified-energy}
\mathcal Y_a(t)+\frac12\int_0^t\mathcal D(f(\tau),u(\tau))\,\ud\tau \leqslant \mathcal Y_a(0)+C_{a,F,M_f}\int_0^t\bigl(1+\mathcal Y_a(\tau)\bigr)\,\ud\tau .
\end{equation}
In particular,
$$
\limsup_{t\to0^+}\mathcal Y_a(t)\leqslant\mathcal Y_a(0).
$$
\end{proposition}

\noindent\bp By Definition~\ref{def:weak}, the integrals of $f|\log f|$ and $f|\log F|$ are bounded on $(0,T)$. Hence the free entropy--energy is bounded from below on this interval, and \eqref{eq:weak-energy} gives
$$
\int_0^T\!\!\int_{\RR^{2d}}\frac{|G|^2}{f}\,\ud v \ud x \ud t<\infty,
$$
where $G$ is the kinetic flux defined in \eqref{eq:flux}. Cauchy--Schwarz inequality in $(t,x,v)$ gives for every $T>0$,
\begin{equation}\label{ineq:G L^1}
\int_0^T\!\!\int_{\RR^{2d}}|G|\,\ud v \ud x \ud t\leqslant\left(\int_0^T\!\!\int_{\RR^{2d}}f\,\ud v \ud x \ud t\right)^{1/2}\left(\int_0^T\!\!\int_{\RR^{2d}}\frac{|G|^2}{f}\,\ud v \ud x \ud t\right)^{1/2}<\infty.	
\end{equation}
Choose $\chi\in C_c^\infty([0,\infty))$ with $0\leqslant\chi\leqslant1$, equal to one on $[0,1]$ and zero on $[2,\infty)$. 

\noindent $\bullet$ To prove conservation of mass, set $\chi_R:=\chi(\cdot/R)$ and test the kinetic equation with $\chi_R(x)\chi_R(v)$. Since $|v|\leqslant2R$ on the support of $\chi_R(v)$ and $\na_x\chi_\eps(x)$ vanishes on $B_{R}$, the spatial transport term satisfies
$$
\left|\int_0^t\!\!\int_{\RR^{2d}} f\,\chi_R(v)\,v\cdot\na_x\chi_R(x)\,\ud v \ud x \ud\tau\right|\leqslant C\int_0^t\!\!\int_{\{|x|\geqslant R\}\times\RR^d}f\,\ud v \ud x \ud\tau\longrightarrow 0 \qquad \text{as } \ R \to \infty .
$$
The velocity flux term is bounded by 
$$ \frac{C}{R} \int_0^t\!\!\int_{\RR^{2d}}|G|\,\ud v \ud x \ud\tau ,$$ 
which also tends to zero. Letting $R\to \infty$ and using dominated convergence at the two endpoints, we obtain, for almost every $t>0$,
$$
\int_{\RR^{2d}}f(t)\,\ud v \ud x=\int_{\RR^{2d}}f_0\,\ud v \ud x=M_f.
$$
\noindent $\bullet$ For $P$, test the kinetic equation with $\Psi(x,v)\chi_R(x)\chi_R(v)$. Since $|v|\leqslant2R$ on the support of $\chi_R(v)$, the term in which the spatial derivative falls on $\chi_R(x)$ satisfies 
$$
\left|\int_0^t\!\!\int_{\RR^{2d}}\Psi f\,\chi_R(v)\,v\cdot\na_x\chi_R(x)\,\ud v \ud x \ud\tau\right|\leqslant C\int_0^t\!\!\int_{\{|x|\geqslant R\}\times\RR^d}\Psi f\,\ud v \ud x \ud\tau\longrightarrow 0 \qquad \text{as } \ R\to\infty, 
$$
since $\Psi f\in L^\infty_{\mathrm{loc}}(\RR_+;L^1(\RR^{2d}))$ by Definition~\ref{def:weak}. For the term in which the velocity derivative falls on $\chi_R(v)$, both $|x|$ and $|v|$ are at most $2R$ on the support of the integrand. Hence $\Psi(x,v)\leqslant \log(2+4R)$ there, and
$$
\left|\int_0^t\!\!\int_{\RR^{2d}}\Psi\chi_R(x)\,\na_v\chi_R(v)\cdot G\,\ud v \ud x \ud\tau\right|\leqslant \frac{\log(2+4R)}{R}\int_0^t\!\!\int_{\RR^{2d}}|G|\,\ud v \ud x \ud\tau\longrightarrow 0.
$$
Using \eqref{eq:Psi-derivatives} and dominated convergence in the remaining terms and at the two endpoints, we obtain, for almost every $t>0$,
\begin{equation}\label{eq:P-weak-detailed}
P(t)-P(0)=\int_0^t\!\!\int_{\RR^{2d}}\bigl[(v\cdot\na_x\Psi)f+\na_v\Psi\cdot G\bigr]\,\ud v \ud x \ud\tau .
\end{equation}
By \eqref{ineq:G L^1} and Young's inequality, it follows that, for every $\delta>0$,
\begin{equation}\label{eq:P-weak-limit}
P(t)-P(0)\leqslant C_\delta M_f t+\delta\int_0^t\!\!\int_{\RR^{2d}}\frac{|G|^2}{f}\,\ud v \ud x \ud\tau .
\end{equation}
\noindent \noindent $\bullet$ For $W$, we use the same truncation as in \cite[Subsection~2.2.2]{DH26}. For $R\geqslant1$, set
$$
\beta_R(s):=\frac{Rs}{R+s},\qquad s\geqslant0.
$$
Then $0\leqslant\beta_R(s)\leqslant\min\{s,R\}$, $\beta_R(s)\to s$ monotonically as $R\to\infty$, and $0\leqslant\beta_R'(s)=R^2/(R+s)^2\leqslant1$. We test the kinetic equation with $\beta_R(|\log F|)\chi_R(x)\chi_R(v)$. Since $|v|\leqslant2R$ on the support of $\chi_R(v)$ and $\beta_R(|\log F|)\leqslant|\log F|$, the term containing $\na_x\chi_R(x)$ satisfies
$$
\left|\int_0^t\!\!\int_{\RR^{2d}}\beta_R(|\log F|) f\,\chi_R(v)\,v\cdot\na_x\chi_R(x)\,\ud v \ud x \ud\tau\right|\leqslant C\int_0^t\!\!\int_{\{|x|\geqslant R\}\times\RR^d}|\log F|f\,\ud v \ud x \ud\tau \longrightarrow 0 
$$
as $R \to \infty$, since $|\log F|f \in L^\infty_{\mathrm{loc}}(\RR_+;L^1(\RR^{2d}))$ by Definition~\ref{def:weak}. For the term containing $\na_v\chi_R(v)$, we use the bounds $\beta_R(|\log F|)\leqslant2R$ and $|\na_v\chi_R(v)|\leqslant C/R$. Its absolute value is therefore bounded by
$$
C\int_0^t\!\!\int_{\RR^d\times\{|v|\geqslant R\}}|G|\,\ud v \ud x \ud\tau\longrightarrow0 \qquad \text{as } \ R \to \infty .
$$
For the remaining term, $|\na_v\beta_R(|\log F|)|\leqslant|\na_v\log F|$ almost everywhere. Young's inequality and Property~\ref{A4} thus give, for every $\delta>0$,
$$
\int_{\RR^{2d}}\bigl|\na_v\beta_R(|\log F|)\cdot G\bigr|\,\ud v \ud x\leqslant\delta\int_{\RR^{2d}}\frac{|G|^2}{f}\,\ud v \ud x+C_{\delta,F}\bigl(M_f+W(t)\bigr).
$$
Integrating in time and letting $R\to\infty$, we obtain by dominated convergence at the two endpoints, for almost every $t>0$,
\begin{equation}\label{eq:W-weak-detailed}
W(t)-W(0)\leqslant\delta\int_0^t\!\!\int_{\RR^{2d}}\frac{|G|^2}{f}\,\ud v \ud x \ud\tau+C_{\delta,F}\int_0^t\bigl(M_f+W(\tau)\bigr)\,\ud\tau .
\end{equation}
Finally, add $2a$ times \eqref{eq:P-weak-limit} and \eqref{eq:W-weak-detailed} to the entropy--energy inequality \eqref{eq:weak-energy}. Choosing $\delta>0$ such that $(2a+1)\delta\leqslant1/2$ and using $W\leqslant\mathcal Y_a$ from \eqref{eq:Y-controls} gives \eqref{eq:weak-modified-energy}. Since $\mathcal Y_a\in L^\infty(0,T)$ by Definition~\ref{def:weak}, the integral on the right tends to zero as $t\to 0$, which proves the last assertion.
\ep

Proposition~\ref{prop:weak-modified-energy} yields the following estimates for every weak solution in the sense of Definition~\ref{def:weak}.

\begin{corollary}[Entropy, drift and Fisher information]\label{cor:absolute-entropy}
Let $(f,u)$ be a weak solution to \eqref{VFPNS} in the sense of Definition~\ref{def:weak}, with initial data $(f_0,u_0)$ such that $f_0(1+\Psi+|\log F|+|\log f_0|)\in L^1(\RR^{2d})$ and $u_0\in L^2_\sigma(\RR^d)$. Then, for every $T>0$,
\begin{equation}\label{eq:both-entropies}
\sup_{0<t<T}\left(\int_{\RR^{2d}}f(t)\,\bigl|\log f(t)\bigr|\,\ud v \ud x+\int_{\RR^d}\rho(t)\,\bigl|\log\rho(t)\bigr|\,\ud x\right)\leqslant C_T .
\end{equation}
Moreover, the fluid velocity, the logarithmic moments and the dissipation satisfy
\begin{equation}\label{eq:weak-bounds}
\sup_{0<t<T}\left(\|u(t)\|_{L^2_x}^2+P(t)+W(t)\right)+\int_0^T\mathcal D(f(t),u(t))\,\ud t\leqslant C_T .
\end{equation}
The following estimates also hold:
\begin{equation}\label{additional bounds on f,u}
\int_0^T\!\!\int_{\RR^{2d}}\left(|u+\na_v\log F|^2+|\na_v\log f|^2+|\na_v\log F|^2+|u|^2+\left|\na_v\log\bigl(\tfrac fF\bigr)\right|^2\right)f\,\ud v \ud x \ud t\leqslant C_T .
\end{equation}
The constant $C_T$ depends only on $T$, the equilibrium $F$ and the initial data $(f_0,u_0)$.
\end{corollary}

\noindent \bp $\bullet$ For $M_f=0$ both assertions are immediate. Suppose $M_f>0$ and put $r=f/(M_f\,\mathsf F\!_a)$. On $\{r\leqslant1\}$, $-r\log r\leqslant\ue^{-1}$, and therefore
$$
\int_{\RR^{2d}} f|\log r|\,\ud v \ud x=\int_{\RR^{2d}} f\log r\,\ud v \ud x+2\int_{\{r<1\}} f(-\log r)\,\ud v \ud x\leqslant\int_{\RR^{2d}} f\log r\,\ud v \ud x+2\ue^{-1}M_f.
$$
By \eqref{eq:phase-reference}, the following identity holds on $\{f>0\}$:
$$\log f=\log r+\log(M_f/Z_a)+\log F-a\Psi . $$
Combining the preceding estimate with \eqref{eq:Y-controls}, we obtain
$$
\int_{\RR^{2d}} f(t)\,|\log f(t)|\,\ud v \ud x\leqslant\mathcal Y_a(t)+M_f\left(2\ue^{-1}+\left|\log\left(\frac{M_f}{Z_a}\right)\right|\right).
$$
The first assertion now follows from Proposition~\ref{prop:weak-modified-energy}. \smallskip

\noindent $\bullet$ For the spatial density, Jensen's inequality with respect to $F(v)\,\ud v$ gives, for almost every $x$,
$$
\rho\log\rho\leqslant\int_{\RR^d}f\log(f/F)\,\ud v .
$$
The right-hand side is integrable in $x$ by the first estimate and the bound on $W$. Its integral is at most $\mathcal E(f_0,u_0)+M_f$ by \eqref{eq:weak-energy}. As in \cite{DH26}, we use the identity
$$
s|\log s|=s\log s-2s\log s\,\mathbf 1_{\{0<s\leqslant1\}}, \qquad s\geqslant0,\qquad 0\log0:=0 .
$$
On the torus the constant bound $-s\log s\leqslant\ue^{-1}$ suffices on $0<s\leqslant1$. Here fix $b>d$ and split at $\la x\ra^{-b}$. On $\la x\ra^{-b}<\rho\leqslant1$, we have $-\rho\log\rho\leqslant b\rho\log\la x\ra$. On $0<\rho\leqslant\la x\ra^{-b}$, put $z=\rho\la x\ra^b$. Then
$$
-\rho\log\rho=b\rho\log\la x\ra-\la x\ra^{-b}z\log z\leqslant b\rho\log\la x\ra+\ue^{-1}\la x\ra^{-b}.
$$
Since $\log\la x\ra\leqslant\Psi(x,v)$ and $b>d$, the identity yields
$$
\int_{\RR^d}\rho|\log\rho|\,\ud x\leqslant\mathcal E(f_0,u_0)+M_f+2bP(t)+2\ue^{-1}\int_{\RR^d}\la x\ra^{-b}\,\ud x .
$$
This proves \eqref{eq:both-entropies} by \eqref{eq:Y-controls} and Proposition~\ref{prop:weak-modified-energy}, without any $L^p_x$ estimate for $\rho$. \smallskip

\noindent $\bullet$ Estimate \eqref{eq:weak-bounds} follows from \eqref{eq:Y-controls} and Proposition~\ref{prop:weak-modified-energy}. To prove \eqref{additional bounds on f,u}, first observe that Property~\ref{A4} gives
$$
\int_{\RR^{2d}}|\na_v\log F|^2f(t)\,\ud v \ud x\leqslant C_F\bigl(M_f+W(t)\bigr).
$$
We now expand the kinetic dissipation as in \cite{DH26}. For almost every $(t,x)$, the functions $\sqrt f$, $\sqrt f\,\na_v\log F$ and $G/\sqrt f$ belong to $L^2_v$. Since $u(t,x)$ is independent of $v$, the flux identity \eqref{eq:flux} gives
$$
2\na_v\sqrt f=(u+\na_v\log F)\sqrt f-\frac{G}{\sqrt f}\qquad\text{in }L^2_v .
$$
At each such $(t,x)$, we expand the square and integrate the cross term by parts in $v$. This is justified by inserting $\chi_R(v)$ and letting $R\to\infty$, since $(u+\na_v\log F)f\in L^1_v$ and $\Delta_v\log F\in L^\infty_v$. Integrating the resulting identity in $(t,x)$ gives
$$
\int_0^T\!\!\int_{\RR^{2d}}\left(|u+\na_v\log F|^2f+4|\na_v\sqrt f|^2\right) \ud v \ud x \ud t=\int_0^T\!\!\int_{\RR^{2d}}\left(\frac{|G|^2}{f}-2(\Delta_v\log F)f\right) \ud v \ud x \ud t .
$$
The right-hand side is bounded above by 
$$\int_0^T\mathcal D(f(t),u(t))\,\ud t+2TM_f\|\Delta_v\log F\|_{L^\infty_v}. $$
This proves the bounds for the drift and the Fisher information. The remaining two bounds follow from 
$$ |u|^2\leqslant2|u+\na_v\log F|^2+2|\na_v\log F|^2 \qquad \text{and} \qquad |\na_v\log(f/F)|^2\leqslant2|\na_v\log f|^2+2|\na_v\log F|^2 . $$ 
This completes the proof of Corollary \ref{cor:absolute-entropy}.
\ep

\begin{remark}
The argument in the first two items uses the weight $\Psi$ at small densities. On the torus $s|\log s|^k$ is bounded on $[0,1]$ and the spatial volume is finite; on $\RR^d$ a uniform $L^1_x\cap L^p_x$ bound, $p>1$, controls only the large-density part $\{\rho\geqslant1\}$, for $k=1,2$. The logarithmic moment $P$ controls the contribution from $\{0<\rho<1\}$ for $k=1$; the argument above gives no such estimate for $k=2$.
\end{remark}

\begin{remark}{\bf (The logarithmic confinement condition)} \label{rem:minimal-moment}
Tightness by itself only requires the integral of some coercive function of $(x,v)$.  The entropy lower bound is more restrictive: an integrable spatial reference density with polynomial tail has a logarithmic confinement cost. Thus $\log\la x\ra$ is the natural borderline scale for this method.  The coupled choice $\Psi$ also matches free transport, since \eqref{eq:Psi-derivatives} holds.  A spatial logarithmic moment without the corresponding velocity control cannot in general be propagated: particles with a heavy velocity tail instantaneously transport that tail to large spatial distances.  Any assumption $\la x\ra^\kappa f_0,\la v\ra^\kappa f_0\in L^1$, $\kappa>0$, is sufficient for this confinement step but strictly stronger than the $\Psi$-condition in Theorem~\ref{thm:weak}.
\end{remark}

\begin{lemma}[Uniform integrability of the spatial entropy]\label{lem:uniform-spatial-entropy}
Let $(f,u)$ be a weak solution of \eqref{VFPNS} in the sense of Definition~\ref{def:weak}. Then, for every $T>0$,
\begin{equation}\label{eq:uniform-spatial-entropy}
\lim_{K\to\infty}\sup_{0<t<T}\int_{\{\rho(t)>K\}}\rho(t)\log\rho(t)\,\ud x=0.
\end{equation}
\end{lemma}

\noindent \bp Fix $a>d$ and recall the probability density $\mathsf F\!_a$ defined in \eqref{eq:phase-reference}. For $K>1$, consider the nonnegative convex function
$$
\beta_K(s):=\begin{cases}
0,&0\leqslant s\leqslant K,\\
s\log(s/K)-s+K,&s>K.
\end{cases}
$$
Notice that
$$
\beta_K'(s)=\log(s/K)\mathbf1_{\{s>K\}},\qquad \beta_K''(s)=\frac1s\mathbf1_{\{s>K\}},\qquad s\beta_K'(s)-\beta_K(s)=(s-K)_+:=\max\{s-K,0\},
$$
where the second identity holds almost everywhere. Set
$$
h:=\frac{f}{\mathsf F\!_a},\qquad h_0:=\frac{f_0}{\mathsf F\!_a}.
$$
Since the kinetic equation reads $\pa_tf+v\cdot\na_xf+\na_v\cdot G=0$, testing it by $\beta_K'(h)$ and using $\na_x\log\mathsf F\!_a=-a\na_x\Psi$, we obtain
\begin{equation}\label{eq:truncated-relative-entropy}
\frac{\ud}{\ud t}\int_{\RR^{2d}}\mathsf F\!_a\beta_K(h)\,\ud v \ud x=a\int_{\RR^{2d}}(v\cdot\na_x\Psi)\mathsf F\!_a(h-K)_+\,\ud v \ud x+\int_{\{h>K\}}G\cdot\na_v\log h\,\ud v \ud x.
\end{equation}
The above calculation can be justified by regularization and truncation, as in the proof of \cite[Proposition~2.13]{DH26}, with the additional spatial cutoff $\chi_R(x)$. The passage to the limit is justified by conservation of mass and the estimates below. Indeed, by \eqref{eq:phase-reference},
$$
\na_v\log h=\na_v\log\left(\frac fF\right)+a\na_v\Psi.
$$
Consequently, \eqref{eq:Psi-derivatives} and Corollary~\ref{cor:absolute-entropy} give
\begin{equation}\label{eq:relative-log-gradient}
\int_0^T\!\!\int_{\RR^{2d}}f|\na_v\log h|^2\,\ud v \ud x \ud t\leqslant2\int_0^T\!\!\int_{\RR^{2d}}f\left|\na_v\log\left(\frac fF\right)\right|^2\,\ud v \ud x \ud t+2a^2TM_f\leqslant C_T.
\end{equation}
By the Cauchy--Schwarz inequality,
$$
\int_0^T\!\!\int_{\RR^{2d}}|G||\na_v\log h|\,\ud v \ud x \ud t\leqslant\left(\int_0^T\!\!\int_{\RR^{2d}}\frac{|G|^2}{f}\,\ud v \ud x \ud t\right)^{1/2}\left(\int_0^T\!\!\int_{\RR^{2d}}f|\na_v\log h|^2\,\ud v \ud x \ud t\right)^{1/2}\leqslant C_T.
$$
Integrating \eqref{eq:truncated-relative-entropy} in time and using $|v\cdot\na_x\Psi|\leqslant1$, we obtain
$$
\sup_{0<t<T}\int_{\RR^{2d}}\mathsf F\!_a\beta_K(h(t))\,\ud v \ud x \leqslant\int_{\RR^{2d}}\mathsf F\!_a\beta_K(h_0)\,\ud v \ud x +\int_0^T\!\!\int_{\{h>K\}}\bigl(af+|G||\na_v\log h|\bigr)\,\ud v \ud x \ud t.
$$
Moreover,
$$
0\leqslant\mathsf F\!_a\beta_K(h_0)\leqslant f_0|\log h_0|\leqslant f_0\bigl(|\log f_0|+|\log F|+a\Psi+|\log Z_a|\bigr)\in L^1(\RR^{2d}).
$$
Letting $K\to\infty$ and using dominated convergence, we deduce that
\begin{equation}\label{eq:uniform-kinetic-relative-entropy}
\lim_{K\to\infty}\sup_{0<t<T}\int_{\RR^{2d}}\mathsf F\!_a\beta_K(h(t))\,\ud v \ud x=0.
\end{equation}
It remains to transfer this estimate to the spatial density. Set
$$
\overline{\mathsf F}\!_a(x):=\int_{\RR^d}\mathsf F\!_a(x,v)\,\ud v.
$$
By \eqref{eq:phase-reference} and the normalization of $F$,
$$
0<\overline{\mathsf F}\!_a(x)\leqslant Z_a^{-1}\la x\ra^{-a}\leqslant Z_a^{-1}.
$$
Applying Jensen's inequality with respect to the probability measure $\mathsf F\!_a(x,v)\,\ud v/\overline{\mathsf F}\!_a(x)$, we obtain
$$
\overline{\mathsf F}\!_a(x)\beta_K\left(\frac{\rho(t,x)}{\overline{\mathsf F}\!_a(x)}\right)\leqslant\int_{\RR^d}\mathsf F\!_a(x,v)\beta_K(h(t,x,v))\,\ud v.
$$
On the other hand, for $K$ sufficiently large and $\rho>K^2$, we have
$$
\frac{\rho}{\overline{\mathsf F}\!_a}\geqslant Z_a\rho > Z_a K^2 \geqslant K,\qquad \log K \leqslant \frac12 \log\rho.
$$
Consequently, by the definition of $\beta_K$,
\begin{align*}
\overline{\mathsf F}\!_a\beta_K\left(\frac{\rho}{\overline{\mathsf F}\!_a}\right)
&=\rho\log\left(\frac{\rho}{K\overline{\mathsf F}\!_a}\right)-\rho + K\overline{\mathsf F}\!_a\\
& \geqslant\rho\bigl(\log\rho-\log K+\log Z_a-1\bigr)\\
&\geqslant\rho\left(\frac12\log\rho+\log Z_a-1\right)\geqslant\frac14 \rho\log\rho,
\end{align*}
where the last inequality follows from $\frac14\log\rho\geqslant\frac12\log K\geqslant1-\log Z_a$ for $K$ sufficiently large.
Consequently,
$$
\sup_{0<t<T}\int_{\{\rho(t)>K^2\}}\rho(t)\log\rho(t)\,\ud x\leqslant4\sup_{0<t<T}\int_{\RR^{2d}}\mathsf F\!_a\beta_K(h(t))\,\ud v \ud x.
$$
The conclusion follows from \eqref{eq:uniform-kinetic-relative-entropy}.
\ep

We conclude this subsection with the propagation of $L^p$ bounds and velocity moments in the whole space.

\begin{lemma}[Propagation of $L^p$ bounds and velocity moments]\label{lem:weak-L^p moments}
Let $(f,u)$ be a weak solution to \eqref{VFPNS} in the sense of Definition \ref{def:weak}. Let $r\in(0,1)$ and $p \in \bigl(1,1+\frac rd\bigr)$. Assume that $f_0\geqslant0$, $u_0\in L^2_\sigma(\RR^d)$, and
\begin{equation}\label{eq:weak-data}
\int_{\RR^{2d}}f_0 \bigl(1+|\log f_0|+|\log F|+\Psi\bigr)\,\ud v \ud x <\infty,\qquad f_0\in L^{2p-1}(\RR^{2d}), \qquad \la v\ra^rf_0^p\in L^1(\RR^{2d}), 
\end{equation}
where $\Psi$ is defined in \eqref{def Psi-weight}. Then, for every $q\in[1,2p-1]$,
\begin{equation}\label{eq:Lp-bounds}
f\in L^\infty_{\mathrm{loc}}\bigl(\RR_+;L^q(\RR^{2d})\bigr), \qquad \na_v f^{\frac q2}\in L^2_{\mathrm{loc}}\bigl(\RR_+;L^2(\RR^{2d})\bigr) .
\end{equation}
In addition,
\begin{equation}\label{weighted Lp-bounds lem}
\la v\ra^r f^p\in L^\infty_{\mathrm{loc}}\bigl(\RR_+;L^1(\RR^{2d})\bigr), \qquad \la v\ra^{\frac r2}\na_vf^{\frac p2}\in L^2_{\mathrm{loc}}\bigl(\RR_+;L^2(\RR^{2d})\bigr).
\end{equation}
Finally, the spatial density satisfies
\begin{equation}\label{eq:rho-bound}
\rho\in L^\infty_{\mathrm{loc}}\bigl(\RR_+;L^p(\RR^d)\bigr).
\end{equation}
\end{lemma}

\noindent \bp The calculations in the proofs of \cite[Lemmas~2.7--2.8]{DH26}, carried out there for regular solutions, remain valid in $\RR^d_x$ and can be justified for weak solutions in the sense of Definition~\ref{def:weak}, independently of their construction. The only modification is to insert a spatial cutoff $\chi_R(x)$. For $1<q\leqslant 2p-1$, these calculations give \eqref{eq:Lp-bounds} and \eqref{weighted Lp-bounds lem}. The drift estimate needed for the latter follows from \eqref{additional bounds on f,u}:
$$
\int_0^T\!\!\int_{\RR^{2d}}|u+\na_v\log F|^2f\,\ud v \ud x \ud t\leqslant C_T .
$$
At $q=1$, the $L^1$ bound follows from conservation of mass, and the gradient estimate follows from the Fisher information bound in \eqref{additional bounds on f,u}, since $4|\na_v\sqrt f|^2=f|\na_v\log f|^2$. Finally, H\"older's inequality in $v$ gives, with $p'=p/(p-1)$,
$$
\|\rho(t)\|_{L^p_x}\leqslant\left(\int_{\RR^d}\la v\ra^{-r/(p-1)}\,\ud v\right)^{1/p'}\left(\int_{\RR^{2d}}\la v\ra^r f(t)^p\,\ud v \ud x\right)^{1/p}.
$$
Since $r>d(p-1)$, the first integral is finite, and \eqref{eq:rho-bound} follows from \eqref{weighted Lp-bounds lem}.
\ep

\subsection{Approximation of the coupled system}\label{Subsec: approximation of VFP-NS}

We follow the strategy of \cite[Subsections~2.2--2.3]{DH26}. We first solve the regularized kinetic equation for a prescribed bounded field and establish the estimates needed to control the force in the fluid equation. We then solve the projected Navier--Stokes equation and construct the coupled approximation by Banach's fixed-point theorem. Two changes are needed in the whole space. In the kinetic equation, integrations by parts in $x$ must be justified by a spatial cutoff, and the entropy is controlled by the modified functional of the preceding subsection. In the fluid equation, the periodic Friedrichs approximation no longer gives a finite-dimensional system: on $\TT^d$, a bounded set of frequencies contains only finitely many Fourier modes, whereas on $\RR^d$ the Fourier projection onto a ball has infinite-dimensional range. We therefore use a Galerkin approximation for the fluid velocity.

\paragraph{The kinetic equation with a bounded prescribed field.}
Let $\tilde u\in L^\infty_{\mathrm{loc}}(\RR_+;L^\infty(\RR^d))$, and let $f_0\geqslant0$ satisfy the assumptions of Theorem~\ref{thm:weak}. Throughout the study of the linear kinetic equation, we assume in addition that $f_0\in L^p(\RR^{2d})$ for some $p>1$. This additional assumption is only needed at the approximation level for the coupled system. Indeed, the approximate initial data constructed below are bounded and compactly supported, and no uniform $L^p$ estimate will be required to pass to the limit in the coupled system.

\noindent For $0<\eps\leqslant1$, write $\chi_\eps(y)=\chi(\eps y)$, with the cutoff $\chi$ fixed above. We use the same parameter to truncate the initial datum and the transport velocity and to introduce diffusion in $x$. Following \cite[Subsection~2.2.1]{DH26}, we consider
\begin{equation}\label{VFP lin reg}
\left\{
\begin{array}{l}
\displaystyle \pa_t f_\eps+(v\chi_\eps(v))\cdot\na_x f_\eps+\na_v\cdot\left[\tilde u f_\eps-F\na_v\left(\frac{f_\eps}{F}\right)\right]-\eps\Delta_x f_\eps=0,\\[2mm]
f_\eps(0,x,v)=f_{\eps,0}(x,v),
\end{array}
\right.
\end{equation}
where, in contrast with the periodic case, the initial datum is truncated in both $x$ and $v$:
\begin{equation}\label{f_0-approx-VFP}
z_0:=\frac{f_0}{F},\qquad z_{\eps,0}:=\chi_\eps(x)\chi_\eps(v)\min\{z_0,\eps^{-1}\},\qquad f_{\eps,0}:=Fz_{\eps,0}.
\end{equation}
For each fixed $\eps$, we have $f_{\eps,0}\in L^2_{F^{-1}}(\RR^{2d})$. Indeed, $0\leqslant f_{\eps,0}\leqslant f_0$ and $z_{\eps,0}\leqslant\eps^{-1}$, so
$$
\int_{\RR^{2d}}\frac{f_{\eps,0}^2}{F}\,\ud v \ud x\leqslant\eps^{-1}\int_{\RR^{2d}}f_0\,\ud v \ud x .
$$
Moreover, $f_{\eps,0}\to f_0$ almost everywhere. Since $f_0\in L^1(\RR^{2d})\cap L^p(\RR^{2d})$ and $0\leqslant f_{\eps,0}\leqslant f_0$, dominated convergence gives
$$
f_{\eps,0}\longrightarrow f_0\qquad\text{in }L^1(\RR^{2d})\cap L^p(\RR^{2d}).
$$
To check convergence of the entropy, observe that $0\leqslant f_{\eps,0}/f_0\leqslant1$ on $\{f_0>0\}$. Since $-s\log s\leqslant\ue^{-1}$ on $[0,1]$, we obtain
$$
f_{\eps,0}|\log f_{\eps,0}|\leqslant f_0|\log f_0|+\ue^{-1}f_0,
$$
Hence, again by dominated convergence,
$$
\begin{gathered}
\bigl(|\log F|+|\log f_{\eps,0}|+\Psi\bigr)f_{\eps,0}\longrightarrow\bigl(|\log F|+|\log f_0|+\Psi\bigr)f_0\qquad\text{in }L^1(\RR^{2d}) .\end{gathered}
$$
In particular, if $u_{\eps,0}\to u_0$ in $L^2_x$, the modified functional evaluated at $(f_{\eps,0},u_{\eps,0})$, with its own particle mass $M_{f_\eps}:=\int_{\RR^{2d}}f_{\eps,0}\,\ud v \ud x$, satisfies
$$
\mathcal Y_{a,\eps}(0)\longrightarrow\mathcal Y_a(0) \qquad \text{as } \ \eps \to 0 .
$$
Indeed, the signed entropy converges by the same domination, and $C_{a,M_{f_\eps}}\to C_{a,M_f}$ since $M_{f_\eps}\to M_f$. \medskip

We first record the whole-space version of \cite[Lemma~2.11]{DH26}. We allow a source term, since the weighted estimate will also be used to compare solutions corresponding to two prescribed fields.

\begin{lemma}[$L^1$ estimates and mass balance]\label{lem:L1-linear-VFP-whole}
Let $T>0$, $\eps\in[0,1]$, $\tilde u\in L^\infty((0,T)\times\RR^d)$ and $g_\eps\in L^1((0,T)\times\RR^{2d})$. Let $f_\eps$ solve
\begin{equation}\label{eq:linear-VFP-source} 
\pa_t f_\eps+(v\chi_\eps(v))\cdot\na_x f_\eps+\na_v\cdot\left[\tilde u f_\eps-F\na_v\left(\frac{f_\eps}{F}\right)\right]-\eps\Delta_x f_\eps=g_\eps
\end{equation}
with initial datum $f_{\eps,0}\in L^1(\RR^{2d})$, where $\chi_0\equiv1$. Assume that $$
\frac{|f_\eps|^2}{F}\in L^\infty\bigl(0,T;L^1(\RR^{2d})\bigr) \qquad \text{and} \qquad \na_v f_\eps\in L^1\bigl(0,T;L^1_{\mathrm{loc}}(\RR^{2d})\bigr).
$$
Then $f_\eps\in L^\infty\bigl(0,T;L^1(\RR^{2d})\bigr)$ and, for every $t\in(0,T)$,
\begin{equation}\label{eq:L1-linear-whole}
\|f_\eps(t)\|_{L^1(\RR^{2d})}\leqslant\|f_{\eps,0}\|_{L^1(\RR^{2d})}+\int_0^t\|g_\eps(\tau)\|_{L^1(\RR^{2d})}\,\ud\tau
\end{equation}
and
\begin{equation}\label{eq:mass-linear-whole}
\int_{\RR^{2d}}f_\eps(t)\,\ud v \ud x=\int_{\RR^{2d}}f_{\eps,0}\,\ud v \ud x+\int_0^t\!\!\int_{\RR^{2d}}g_\eps\,\ud v \ud x \ud\tau .
\end{equation}
In particular, nonnegative initial data and nonnegative sources give nonnegative solutions.

\noindent If, in addition, $\la v\ra f_{\eps,0}\in L^1(\RR^{2d})$ and $\la v\ra g_\eps\in L^1((0,T)\times\RR^{2d})$, then, for every $t\in(0,T)$,
\begin{equation}\label{eq:weighted-L1-linear-whole}
\int_{\RR^{2d}}\la v\ra|f_\eps(t)|\,\ud v \ud x\leqslant\ue^{Ct}\int_{\RR^{2d}}\la v\ra|f_{\eps,0}|\,\ud v \ud x+\int_0^t\ue^{C(t-\tau)}\int_{\RR^{2d}}\la v\ra|g_\eps(\tau)|\,\ud v \ud x \ud\tau .
\end{equation}
The constant $C$ depends only on $d$, $F$ and $\|\tilde u\|_{L^\infty((0,T)\times\RR^d)}$, and is independent of $\eps$.
\end{lemma}

\noindent \bp For $0<\delta\leqslant1$ and $m>d$, set
$$
\varphi_\delta(x,v):= \bigl[1+\delta(\la x\ra+\la v\ra)\bigr]^{-m}.
$$
Since $\int_{\RR^d}F(v)\,\ud v=1$, the Cauchy--Schwarz inequality gives, for almost every $t\in(0,T)$,
$$
\int_{\RR^{2d}}\varphi_\delta|f_\eps(t)|\,\ud v \ud x\leqslant\left(\int_{\RR^{2d}}\varphi_\delta^2 F\,\ud v \ud x\right)^{1/2}\left(\int_{\RR^{2d}}\frac{|f_\eps(t)|^2}{F}\,\ud v \ud x\right)^{1/2}<\infty .
$$
Moreover, direct differentiation gives
$$
\la v\ra\bigl(|\na_x\varphi_\delta|+|\na_v\varphi_\delta|\bigr)+|\Delta_x\varphi_\delta|+|\Delta_v\varphi_\delta|\leqslant C_{d,m}\varphi_\delta .
$$
We may therefore use $\varphi_\delta$ in the proof of \cite[Lemma~2.11]{DH26}, first with compactly supported cutoffs in $x$ and $v$, which we remove at fixed $\delta$. Since $|v\chi_\eps(v)|\leqslant|v|$, Property~\ref{A3} and the preceding estimates yield
$$
\frac{\ud}{\ud t}\int_{\RR^{2d}}\varphi_\delta|f_\eps|\,\ud v \ud x\leqslant C\int_{\RR^{2d}}\varphi_\delta|f_\eps|\,\ud v \ud x+\int_{\RR^{2d}}\varphi_\delta|g_\eps|\,\ud v \ud x,
$$
where $C$ is independent of $\eps$ and $\delta$. Gr\"onwall's inequality gives
$$
\int_{\RR^{2d}}\varphi_\delta|f_\eps(t)|\,\ud v \ud x\leqslant\ue^{Ct}\left(\|f_{\eps,0}\|_{L^1(\RR^{2d})}+\int_0^t\|g_\eps(\tau)\|_{L^1(\RR^{2d})}\,\ud\tau\right).
$$
Letting $\delta\to0$, monotone convergence gives $f_\eps\in L^\infty(0,T;L^1(\RR^{2d}))$. We now return to the $L^1$ estimate before applying Gr\"onwall's inequality. Since
$$
(v\chi_\eps(v))\cdot\na_x\varphi_\delta+(\tilde u+\na_v\log F)\cdot\na_v\varphi_\delta+\Delta_v\varphi_\delta+\eps\Delta_x\varphi_\delta\longrightarrow0
$$
pointwise as $\delta\to0$, and the left-hand side is uniformly bounded, dominated convergence gives \eqref{eq:L1-linear-whole}. Testing \eqref{eq:linear-VFP-source} itself with $\varphi_\delta$ and passing to the limit in the same way gives \eqref{eq:mass-linear-whole}. If $f_{\eps,0}\geqslant0$ and $g_\eps\geqslant0$, the right-hand sides of \eqref{eq:L1-linear-whole} and \eqref{eq:mass-linear-whole} coincide. Hence
$$
\|f_\eps(t)\|_{L^1(\RR^{2d})}\leqslant\int_{\RR^{2d}}f_\eps(t)\,\ud v \ud x,
$$
which gives $f_\eps\geqslant0$. Finally, to prove \eqref{eq:weighted-L1-linear-whole}, we repeat the preceding argument with $\la v\ra\varphi_\delta$ in place of $\varphi_\delta$. Since
$$
\na_v\la v\ra=\frac{v}{\la v\ra},\qquad \Delta_v\la v\ra=\frac{d}{\la v\ra}-\frac{|v|^2}{\la v\ra^3},
$$
Property~\ref{A3} and the preceding bounds on the derivatives of $\varphi_\delta$ give
$$
\bigl|(v\chi_\eps(v))\cdot\na_x(\la v\ra\varphi_\delta)\bigr|+\bigl|(\tilde u+\na_v\log F)\cdot\na_v(\la v\ra\varphi_\delta)\bigr| +|\Delta_v(\la v\ra\varphi_\delta)|+\eps|\Delta_x(\la v\ra\varphi_\delta)|\leqslant C\la v\ra\varphi_\delta,
$$
where $C$ is independent of $\eps$ and $\delta$. Moreover, $\la v\ra\varphi_\delta$ is bounded for fixed $\delta>0$. Consequently,
$$
\frac{\ud}{\ud t}\int_{\RR^{2d}}\la v\ra\varphi_\delta|f_\eps|\,\ud v \ud x\leqslant C\int_{\RR^{2d}}\la v\ra\varphi_\delta|f_\eps|\,\ud v \ud x+\int_{\RR^{2d}}\la v\ra\varphi_\delta|g_\eps|\,\ud v \ud x .
$$
Gr\"onwall's inequality yields
$$
\begin{aligned}
\int_{\RR^{2d}}\la v\ra\varphi_\delta|f_\eps(t)|\,\ud v \ud x \leqslant\ue^{Ct}\int_{\RR^{2d}}\la v\ra|f_{\eps,0}|\,\ud v \ud x +\int_0^t\ue^{C(t-\tau)}\int_{\RR^{2d}}\la v\ra|g_\eps(\tau)|\,\ud v \ud x \ud\tau .
\end{aligned}
$$
Letting $\delta\to0$, monotone convergence gives \eqref{eq:weighted-L1-linear-whole}.
\ep

We now state the variational result for \eqref{VFP lin reg}. As in \cite[Subsection~2.2.1]{DH26}, set
$$
H_F:=L^2\bigl(\RR^d\times\RR^d;F\,\ud v \ud x\bigr),\qquad V_{F,\eps}:=\bigl\{h\in H_F:\na_vh\in H_F,\ \na_xh\in H_F \bigr\},
$$
with
$$
\|h\|_{V_{F,\eps}}^2:=\|h\|_{H_F}^2+\|\na_vh\|_{H_F}^2+\eps\|\na_xh\|_{H_F}^2.
$$

\begin{theorem}[The regularized kinetic equation]\label{thm:VFP lin reg}
For each $0<\eps\leqslant1$, equation \eqref{VFP lin reg} with initial datum \eqref{f_0-approx-VFP} admits a unique solution $f_\eps=Fh_\eps$ such that
$$
h_\eps\in C\bigl(\RR_+;H_F\bigr)\cap L^2_{\mathrm{loc}}\bigl(\RR_+;V_{F,\eps}\bigr),\qquad \pa_t h_\eps\in L^2_{\mathrm{loc}}\bigl(\RR_+;V_{F,\eps}'\bigr).
$$
The solution is nonnegative, conserves its initial mass $M_{f_\eps}$, and satisfies, for almost every $t>0$,
$$
\frac12\frac{\ud}{\ud t}\|h_\eps\|_{H_F}^2+\|\na_vh_\eps\|_{H_F}^2+\eps\|\na_xh_\eps\|_{H_F}^2=\int_{\RR^{2d}}F\,\tilde u \,h_\eps\cdot\na_vh_\eps\,\ud v \ud x .
$$
\end{theorem}

\noindent \bp The proof of \cite[Theorem~2.12]{DH26} applies to $h_\eps=f_\eps/F$. The transport velocity $v\chi_\eps(v)$ is bounded and independent of $x$, so the transport term is skew-symmetric, first on compactly supported functions and then by density on $V_{F,\eps}$. The prescribed field is bounded on every finite time interval. Young's inequality therefore gives the same coercivity estimate as in \cite{DH26}, and Lions' theorem yields existence and uniqueness. Testing by $h_\eps$ gives the stated identity. Since $h_\eps=f_\eps/F\in C([0,T];H_F)$, we have $|f_\eps|^2/F\in L^\infty(0,T;L^1(\RR^{2d}))$. Moreover, the variational estimate and the identity 
$$ \na_vf_\eps=F\na_vh_\eps+(\na_v\log F)f_\eps $$ 
give $\na_vf_\eps\in L^1(0,T;L^1_{\mathrm{loc}}(\RR^{2d}))$. Lemma~\ref{lem:L1-linear-VFP-whole} therefore applies with $g_\eps=0$. Since $f_{\eps,0}\geqslant0$, it follows that $f_\eps\geqslant0$ and, for almost every $t>0$,
$$
\|f_\eps(t)\|_{L^1(\RR^{2d})}=\int_{\RR^{2d}}f_\eps(t)\,\ud v \ud x=\int_{\RR^{2d}}f_{\eps,0}\,\ud v \ud x=M_{f_\eps} .
$$
In particular, $f_\eps\in L^\infty(\RR_+;L^1(\RR^{2d}))$.
\ep

\begin{proposition}[Uniform estimates for the prescribed field]\label{prop:linear-uniform-whole}
Let $f_\eps$ be the solution of \eqref{VFP lin reg} given by Theorem~\ref{thm:VFP lin reg}. For every $T>0$,
$$
\begin{aligned}
&\sup_{0<t<T}\left(\|f_\eps(t)\|_{L^p(\RR^{2d})}+\int_{\RR^{2d}}\bigl(1+|\log f_\eps(t)|+|\log F|+\Psi\bigr)f_\eps(t)\,\ud v \ud x\right)\\
&\quad+\int_0^T\!\!\int_{\RR^{2d}}\left(f_\eps\left|\na_v\log\left(\frac{f_\eps}{F}\right)\right|^2+|\na_v\sqrt{f_\eps}|^2+\eps|\na_x\sqrt{f_\eps}|^2\right) \ud v \ud x \ud t\leqslant C_T .
\end{aligned}
$$
The constant $C_T$ depends only on $T$, $F$, $f_0$ and $\|\tilde u\|_{L^\infty((0,T)\times\RR^d)}$, but not on $\eps$.
\end{proposition}

\noindent \bp We use the power and entropy tests of \cite[Proposition~2.13]{DH26}. To justify integration by parts in $x$, we insert $\chi_R(x)$ and let $R\to\infty$ with the other truncations fixed. For the $L^p$ estimate, we use the truncated power test of \cite[Proposition~2.13]{DH26}, with the additional spatial cutoff $\chi_R(x)$. Letting $R\to\infty$ at fixed truncation, the spatial transport term vanishes since $v\chi_\eps(v)$ is bounded and independent of $x$. The spatial diffusion contributes a nonnegative term on the left. Removing the truncation and applying Gr\"onwall's inequality, we obtain, for almost every $0<t<T$,
$$
\|f_\eps(t)\|_{L^p(\RR^{2d})}^p\leqslant\|f_{\eps,0}\|_{L^p(\RR^{2d})}^p\,\ue^{(p-1)\|\Delta_v\log F\|_{L^\infty_v}t}\leqslant\|f_0\|_{L^p(\RR^{2d})}^p\,\ue^{(p-1)\|\Delta_v\log F\|_{L^\infty_v}t}.
$$
The entropy test gives
\begin{equation}\label{eq:linear-entropy-work}
\begin{aligned}
&\mathcal E(f_\eps(t),0)+\int_0^t\!\!\int_{\RR^{2d}}\left(f_\eps\left|\na_v\log\left(\frac{f_\eps}{F}\right)\right|^2+\eps\frac{|\na_x f_\eps|^2}{f_\eps}\right)\,\ud v \ud x \ud\tau\\
&\qquad\leqslant\mathcal E(f_{\eps,0},0)-\int_0^t\!\!\int_{\RR^{2d}}\tilde u\cdot(\na_v\log F)f_\eps\,\ud v \ud x \ud\tau .
\end{aligned}
\end{equation}
Here we use the free entropy--energy \eqref{free-entropy-energy}, with no additive integrand $F$. By Property~\ref{A4}, we have, for almost every $\tau\in(0,T)$,
$$
\int_{\RR^{2d}}|\na_v\log F|^2f_\eps(\tau)\,\ud v \ud x\leqslant C_F\bigl(M_{f_\eps}+W_\eps(\tau)\bigr).
$$
Hence the last term on the right-hand side of \eqref{eq:linear-entropy-work} satisfies
$$
\begin{aligned}
\left|\int_0^t\!\!\int_{\RR^{2d}}\tilde u\cdot(\na_v\log F)f_\eps\,\ud v \ud x \ud\tau\right|
&\leqslant\frac{t}{2}\|\tilde u\|_{L^\infty((0,T)\times\RR^d)}^2M_{f_\eps}+\frac12\int_0^t\!\!\int_{\RR^{2d}}|\na_v\log F|^2f_\eps\,\ud v \ud x \ud\tau\\
&\leqslant C_T\int_0^t\bigl(M_{f_\eps}+W_\eps(\tau)\bigr)\,\ud\tau .
\end{aligned}
$$
For $P_\eps$, we use the truncated test for $\Psi$ from Proposition~\ref{prop:weak-modified-energy}. Since
$$
\bigl|(v\chi_\eps(v))\cdot\na_x\Psi\bigr|\leqslant1,\qquad |\na_v\Psi|\leqslant1,\qquad |\Delta_x\Psi|\leqslant C_d,
$$
we obtain
$$
\begin{aligned}
P_\eps(t)-P_\eps(0) \leqslant\left(1+\|\tilde u\|_{L^\infty((0,T)\times\RR^d)}+C_d\eps\right)M_{f_\eps}t +\int_0^t\!\!\int_{\RR^{2d}}\left|\na_v\log\left(\frac{f_\eps}{F}\right)\right|f_\eps\,\ud v \ud x \ud\tau .
\end{aligned}
$$
Thus, for every $\delta>0$, Young's inequality and $0<\eps\leqslant1$ give
$$
P_\eps(t)-P_\eps(0)\leqslant C_{\delta,T}M_{f_\eps}t+\delta\int_0^t\!\!\int_{\RR^{2d}}f_\eps\left|\na_v\log\left(\frac{f_\eps}{F}\right)\right|^2\,\ud v \ud x \ud\tau .
$$
For $W_\eps$, we use the truncated test for $|\log F|$ from the same proposition. Since $|\log F|$ is independent of $x$, the spatial transport and diffusion terms vanish. Using $|\na_v|\log F||\leqslant|\na_v\log F|$, Young's inequality and Property~\ref{A4}, we obtain
$$
\begin{aligned}
W_\eps(t)-W_\eps(0)
&\leqslant\int_0^t\!\!\int_{\RR^{2d}}|\na_v\log F|\left(|\tilde u|+\left|\na_v\log\left(\frac{f_\eps}{F}\right)\right|\right)f_\eps\,\ud v \ud x \ud\tau\\
&\leqslant\delta\int_0^t\!\!\int_{\RR^{2d}}f_\eps\left|\na_v\log\left(\frac{f_\eps}{F}\right)\right|^2\,\ud v \ud x \ud\tau+C_{\delta,T}\int_0^t\bigl(M_{f_\eps}+W_\eps(\tau)\bigr)\,\ud\tau .
\end{aligned}
$$
Fix $a>d$. For the prescribed field, the functional in \eqref{eq:modified-functional} is evaluated at $(f_\eps,0)$ and reads
$$
\mathcal Y_{a,\eps}(t)=\mathcal E(f_\eps(t),0)+2aP_\eps(t)+W_\eps(t)+C_{a,M_{f_\eps}} .
$$
We multiply the inequality for $P_\eps$ by $2a$ and add it, together with the inequality for $W_\eps$, to \eqref{eq:linear-entropy-work}. Choosing $\delta>0$ so that $(2a+1)\delta\leqslant1/2$, we find
$$
\begin{aligned}
\mathcal Y_{a,\eps}(t)&+\int_0^t\!\!\int_{\RR^{2d}}\left(\frac12f_\eps\left|\na_v\log\left(\frac{f_\eps}{F}\right)\right|^2+4\eps|\na_x\sqrt{f_\eps}|^2\right) \ud v \ud x \ud\tau\\
&\leqslant\mathcal Y_{a,\eps}(0)+C_{a,T}\int_0^t\bigl(M_{f_\eps}+W_\eps(\tau)\bigr)\,\ud\tau .
\end{aligned}
$$
By \eqref{eq:Y-controls}, $aP_\eps+W_\eps\leqslant\mathcal Y_{a,\eps}$. Moreover, $M_{f_\eps}\leqslant M_f$, and the convergence of the initial data gives a bound on $\mathcal Y_{a,\eps}(0)$ independent of $\eps$. Gr\"onwall's inequality therefore yields
$$
\sup_{0<t<T}\mathcal Y_{a,\eps}(t)+\int_0^T\!\!\int_{\RR^{2d}}\left(f_\eps\left|\na_v\log\left(\frac{f_\eps}{F}\right)\right|^2+\eps|\na_x\sqrt{f_\eps}|^2\right) \ud v \ud x \ud t\leqslant C_T .
$$
Applying the entropy estimate from the proof of Corollary~\ref{cor:absolute-entropy} to $f_\eps$, we obtain
$$
\sup_{0<t<T}\int_{\RR^{2d}}f_\eps(t)|\log f_\eps(t)|\,\ud v \ud x\leqslant C_T .
$$
Finally, on $\{f_\eps>0\}$ we have $\na_v\log f_\eps=\na_v\log(f_\eps/F)+\na_v\log F$. Hence, by Property~\ref{A4},
$$
\begin{aligned}
4\int_0^T\!\!\int_{\RR^{2d}}|\na_v\sqrt{f_\eps}|^2\,\ud v \ud x \ud t \leqslant 2\int_0^T\!\!\int_{\RR^{2d}}f_\eps\left|\na_v\log\left(\frac{f_\eps}{F}\right)\right|^2 \ud v \ud x \ud t+2C_F\int_0^T\bigl(M_{f_\eps}+W_\eps(t)\bigr)\,\ud t \leqslant C_T .
\end{aligned}
$$
This completes the proof.
\ep

We now let $\eps\to0$ in \eqref{VFP lin reg} to obtain a solution of the Vlasov--Fokker--Planck equation with prescribed field $\tilde u$:
\begin{equation}\label{VFP linear}
\left\{
\begin{array}{l}
\displaystyle \pa_t f+v\cdot\na_x f+\na_v\cdot\left[(\tilde u+\na_v\log F)f-\na_v f\right]=0,\\[1mm]
f(0,x,v)=f_0(x,v).
\end{array}
\right.
\end{equation}

\begin{theorem}[The Vlasov--Fokker--Planck equation with a prescribed field] \label{thm:VFP-linear-whole}
\leavevmode\newline
Let $\tilde u\in L^\infty_{\mathrm{loc}}(\RR_+;L^\infty(\RR^d))$ and let $f_0\geqslant0$ satisfy, for some $p>1$,
$$
 f_0\bigl(1+|\log f_0|+|\log F|+\Psi\bigr)\in L^1(\RR^{2d}) , \qquad f_0\in L^p(\RR^{2d}).
$$
Equation \eqref{VFP linear} admits a unique global weak solution $f\geqslant0$ in the class given by the following estimates: for every $T>0$,
$$
\begin{aligned}
&\sup_{0<t<T}\left(\|f(t)\|_{L^p(\RR^{2d})}+\int_{\RR^{2d}}\bigl(1+|\log f(t)|+|\log F|+\Psi\bigr)f(t)\,\ud v \ud x\right)\\
&\qquad+\int_0^T\!\!\int_{\RR^{2d}}\left(\left|\na_v\log\left(\frac fF\right)\right|^2+\bigl|\na_v \log f\bigr|^2\right) f\,\ud v \ud x \ud t\leqslant C_T .
\end{aligned}
$$
Moreover, for every $t>0$,
$$
\int_{\RR^{2d}}f(t)\,\ud v \ud x=\int_{\RR^{2d}}f_0\,\ud v \ud x .
$$
\end{theorem}

\noindent \bp Let $\varphi\in C_c^\infty([0,\infty)\times\RR^{2d})$, and choose $T,R>0$ such that
$$
\operatorname{supp}\varphi\subset[0,T)\times B_R\times B_R .
$$
By Proposition~\ref{prop:linear-uniform-whole} and a diagonal extraction on the intervals $(0,N)$, $N\geqslant1$, there exists a nonnegative function $f$ on $\RR_+\times\RR^{2d}$ such that, along the same subsequence,
$$
f_\eps\rightharpoonup^* f\qquad\text{in }L^\infty(0,T;L^p(\RR^{2d})) \qquad  \text{for every } \ T>0.
$$
For $\eps R\leqslant1$, we have $v\chi_\eps(v)=v$ on the support of $\varphi$. Moreover,
$$
\left|\eps\int_0^T\!\!\int_{\RR^{2d}}f_\eps\Delta_x\varphi\,\ud v \ud x \ud t\right|\leqslant\eps  M_f \|\Delta_x\varphi\|_{L^1_tL^\infty_{x,v}}\longrightarrow 0 \qquad \text{as } \ \eps \to 0 .
$$
Since $\tilde u$ is bounded on $(0,T)\times\RR^d$ and $\na_v\log F$ is locally bounded, the remaining terms pass to the limit by weak convergence. The convergence of $f_{\eps,0}$ in $L^1(\RR^{2d})$ gives the initial datum $f_0$. Thus $f$ solves \eqref{VFP linear} on $\RR_+\times\RR^{2d}$.

\noindent To pass to the limit in the mass, we use the bound on $P_\eps$. For every $L>0$,
$$
\sup_{0<t<T}\int_{\{\Psi>L\}}f_\eps(t)\,\ud v \ud x\leqslant\frac{1}{L}\sup_{0<t<T}P_\eps(t)\leqslant\frac{C_T}{L}.
$$
Since $\{\Psi\leqslant L\}$ is compact, we may pass to the limit in the mass on this set by weak convergence against a smooth function of time. Letting $L\to\infty$ and using $M_{f_\eps}\to M_f$, we obtain $\int_{\RR^{2d}}f(t)\,\ud v \ud x=M_f$ for almost every $t\in(0,T)$. To see that the identity holds for every $t$, take the representative given by the weak equation, for which $t\mapsto\int_{\RR^{2d}}f(t)\psi\,\ud v \ud x$ is continuous for every $\psi\in C_c^\infty(\RR^{2d})$. Approximating the constant $1$ by spatial and velocity cutoffs, the preceding tail bound gives uniform convergence of these integrals to the mass on $[0,T]$. Hence the mass is continuous and equals $M_f$ for every $t\in[0,T]$.

\noindent The bounds for $P$ and $W$ follow by truncating the weights and using monotone convergence. The two Fisher information estimates follow by lower semicontinuity, as in the proof of \cite[Theorem~2.15]{DH26}. For the absolute entropy, the integral over $\{f>1\}$ is bounded by the $L^p$ estimate. On $\{0<f\leqslant1\}$, comparison with $\mathsf F\!_a$ gives
$$
-f\log f\leqslant\ue^{-1}\mathsf F\!_a+f|\log\mathsf F\!_a|\leqslant\ue^{-1}\mathsf F\!_a+f\bigl(|\log Z_a|+|\log F|+a\Psi\bigr).
$$
This proves the stated bounds.

\noindent Finally, let $f_1,f_2$ be two solutions with the same prescribed field. Their velocity gradients are integrable on $(0,T)\times\RR^{2d}$ by the mass and Fisher information bounds. Since $f_1-f_2$ solves the linear equation with zero source, Lemma~\ref{lem:L1-linear-VFP-whole} with $\eps=0$ gives
$$
\|f_1(t)-f_2(t)\|_{L^1(\RR^{2d})}\leqslant\|f_1(0)-f_2(0)\|_{L^1(\RR^{2d})}.
$$
Taking the same initial datum gives uniqueness.
\ep

\paragraph{Velocity moments and stability with respect to the prescribed field.}
We now establish the velocity moment estimates for the solution of \eqref{VFP linear}. In the fixed-point argument for the coupled system, we shall use the case $p=2$ to control the forcing in the fluid equation in $L^\infty(0,T;L^2_x)$ and to estimate its dependence on the prescribed field. At that stage the initial datum is $f_{n,0}$, and the higher moment bounds need not be uniform in $n$.

\begin{lemma}[Velocity moments for a bounded prescribed field]\label{lem:linear-moments-whole}
Let $f$ be the solution of \eqref{VFP linear} given by Theorem~\ref{thm:VFP-linear-whole}. Let $p>1$ and $r_0\geqslant0$, and assume that $\la v\ra^{r_0}f_0^p\in L^1(\RR^{2d})$. Then, for every $T>0$,
\begin{equation}\label{eq:linear-weighted-whole}
\sup_{0<t<T}\int_{\RR^{2d}}\la v\ra^{r_0}f(t)^p\,\ud v \ud x+\int_0^T\!\!\int_{\RR^{2d}}\la v\ra^{r_0} \bigl|\na_v f^{p/2}\bigr|^2\,\ud v \ud x \ud t\leqslant C_T .
\end{equation}
If $r_0>d(p-1)$, then, for every $0\leqslant k<(r_0-d(p-1))/p$,
\begin{equation}\label{eq:weak-mk}
m_k(t,x):=\int_{\RR^d}\la v\ra^k f(t,x,v)\,\ud v\in L^\infty\bigl(0,T;L^p(\RR^d)\bigr).
\end{equation}
\end{lemma}

\begin{remark}
If $\|\tilde u\|_{L^\infty((0,T)\times\RR^d)}\leqslant\lambda$, the constant $C_T$ in \eqref{eq:linear-weighted-whole} depends only on $T$, $d$, $p$, $r_0$, $F$, $\lambda$ and the initial moment $\int_{\RR^{2d}}\la v\ra^{r_0}f_0^p\,\ud v \ud x$. In particular, it is independent of the choice of $\tilde u$ under this bound.
\end{remark}

\noindent \bpl {\it \ref{lem:linear-moments-whole}.} The weighted estimate follows from the proof of \cite[Lemma~2.18]{DH26}, with the additional spatial cutoff $\chi_R(x)$. Keeping the velocity cutoff fixed while letting $R\to\infty$ justifies the integration by parts in $x$. For the moments, H\"older's inequality in $v$, with $p'=p/(p-1)$, gives
$$
\|m_k(t)\|_{L^p_x}\leqslant\left(\int_{\RR^d}\la v\ra^{(k-r_0/p)p'}\,\ud v\right)^{1/p'}\left(\int_{\RR^{2d}}\la v\ra^{r_0}f(t)^p\,\ud v \ud x\right)^{1/p}.
$$
The first integral is finite precisely when $pk+d(p-1)<r_0$. Thus \eqref{eq:linear-weighted-whole} gives \eqref{eq:weak-mk}.
\ep

For $p=2$ and $r_0>d+2$, Lemma~\ref{lem:linear-moments-whole} gives $m_0,m_1\in L^\infty(0,T;L^2_x)$. By Property~\ref{A3},
$$
\left|\int_{\RR^d}(\na_v\log F)f\,\ud v\right|\lesssim \, m_1 .
$$
These are the two moment bounds needed for the fluid equation. The corresponding estimate for $\na_v f$ gives the following stability result.

\begin{proposition}[Stability with respect to the prescribed field]\label{prop:linear-stability-whole}
Let $f_1,f_2$ solve \eqref{VFP linear} with the same initial datum $f_0$ and prescribed fields $\tilde u_1,\tilde u_2$, respectively. Assume that $\la v\ra^{r_0}f_0^2\in L^1(\RR^{2d})$ for some $r_0>d+2$. Fix $T>0$ and suppose that both fields are bounded by $\lambda$ on $(0,T)\times\RR^d$ and that $\tilde u_1-\tilde u_2\in L^2(0,T;L^2_x)$. Then, for almost every $0<t<T$,
$$
\int_{\RR^{2d}}\la v\ra|f_1(t)-f_2(t)|\,\ud v \ud x\leqslant C\int_0^t\ue^{C(t-\tau)}\|\tilde u_1(\tau)-\tilde u_2(\tau)\|_{L^2_x}\left(\int_{\RR^{2d}}\la v\ra^{r_0}|\na_v f_1(\tau)|^2\,\ud v \ud x\right)^{1/2}\ud\tau ,
$$
where $C$ depends only on $d$, $F$, $r_0$ and $\lambda$.
\end{proposition}

\noindent \bp Subtracting the two kinetic equations, we find that $f_1-f_2$ satisfies the linear equation \eqref{eq:linear-VFP-source} with $\eps=0$, prescribed field $\tilde u_2$, zero initial datum and source
$$
g:=-(\tilde u_1-\tilde u_2)\cdot\na_v f_1 .
$$
Since $r_0>d+2$, Cauchy--Schwarz first in $v$ and then in $x$ gives
$$
\int_{\RR^{2d}}\la v\ra|g|\,\ud v \ud x\leqslant\left(\int_{\RR^d}\la v\ra^{2-r_0}\,\ud v\right)^{1/2}\|\tilde u_1-\tilde u_2\|_{L^2_x}\left(\int_{\RR^{2d}}\la v\ra^{r_0}|\na_v f_1|^2\,\ud v \ud x\right)^{1/2}.
$$
The right-hand side belongs to $L^1(0,T)$ by \eqref{eq:linear-weighted-whole} with $p=2$ and the assumption $\tilde u_1-\tilde u_2\in L^2(0,T;L^2_x)$. Applying \eqref{eq:weighted-L1-linear-whole} of Lemma~\ref{lem:L1-linear-VFP-whole} to $f_1-f_2$ with $\eps=0$, we obtain, for almost every $0<t<T$,
$$
\int_{\RR^{2d}}\la v\ra \bigl|f_1(t)-f_2(t)\bigr|\,\ud v \ud x\leqslant\int_0^t\ue^{C(t-\tau)}\int_{\RR^{2d}}\la v\ra|g(\tau)|\,\ud v \ud x \ud\tau .
$$
Combining the last two inequalities proves the result.
\ep

\paragraph{The projected fluid equation.}
Let $m>d/2+1$ be an integer and choose divergence-free fields $w_j\in C_c^\infty(\RR^d;\RR^d)$ whose span is dense in $H^m_\sigma(\RR^d)$. By Gram--Schmidt, we may take them to be orthonormal in $L^2_x$. Set
$$
X_n:=\operatorname{span}\{w_1,\ldots,w_n\},\qquad J_n h:=\sum_{j=1}^n\langle h,w_j\rangle w_j,\qquad u_{n,0}:=J_nu_0 .
$$
Then, $u_{n,0}\to u_0$ in $L^2(\RR^d)$, and finite dimensionality gives
$$
\|w\|_{W^{1,\infty}_x}\leqslant C_n\|w\|_{L^2_x},\qquad w\in X_n .
$$
For the kinetic initial datum, we take $f_{n,0}:=f_{1/n,0}$, as defined in \eqref{f_0-approx-VFP}. Notice that the construction of $f_{n,0}$ only requires the assumptions of Theorem~\ref{thm:weak}. In particular, even though $f_0$ need not belong to any $L^p(\RR^{2d})$ with $p>1$, we have $f_{n,0}\in L^1(\RR^{2d})\cap L^\infty(\RR^{2d})$ for every fixed $n$. Given $\tilde u\in C(\RR_+;L^2_\sigma(\RR^d))$ and $\lambda_n>0$, define the bounded field
$$
\tilde u_n:=\mathcal R_{\lambda_n}(\tilde u) \quad \text{with} \quad \mathcal R_{\lambda_n}(z):=\alpha_{\lambda_n}(z)z,\quad \alpha_{\lambda_n}(z):=\begin{cases}1,&|z|\leqslant\lambda_n,\\ \lambda_n/|z|,&|z|>\lambda_n,\end{cases} \qquad \text{for } \ z \in \RR^d.
$$
By Theorem~\ref{thm:VFP-linear-whole}, there exists a unique global solution $f_n$ of \eqref{VFP linear} with prescribed field $\tilde u_n$ and initial datum $f_{n,0}$. Thus
$$
\pa_t f_n+v\cdot\na_x f_n+\na_v\cdot\left[(\tilde u_n+\na_v\log F)f_n-\na_v f_n\right]=0,\qquad f_n(0)=f_{n,0}.
$$
Define
$$
\rho_n:=\int_{\RR^d}f_n\,\ud v,\qquad j_{F,n}:=-\int_{\RR^d}(\na_v\log F)f_n\,\ud v,\qquad \mathcal S_n:=\alpha_{\lambda_n}(\tilde u)(j_{F,n}-\rho_n\tilde u_n).
$$
We now fix an arbitrary $T>0$ and work on $[0,T]$. Fix $r_0>d+2$. Since $f_{n,0}$ is bounded and compactly supported, we have
$$
\int_{\RR^{2d}}\la v\ra^{r_0}f_{n,0}^2\,\ud v \ud x<\infty .
$$
Applying Lemma~\ref{lem:linear-moments-whole} with $p=2$, we may take both $k=0$ and $k=1$ in \eqref{eq:weak-mk}. Since $|\na_v\log F|\leqslant C_F\la v\ra$ by Property~\ref{A3}, it follows that
$$
\|\rho_n\|_{L^\infty(0,T;L^2_x)}+\|j_{F,n}\|_{L^\infty(0,T;L^2_x)}\leqslant C_{n,T,\lambda_n}.
$$
For fixed $n$, $T$ and $\lambda_n$, this bound is independent of the choice of $\tilde u$: the kinetic initial datum is fixed, and $|\tilde u_n|\leqslant\lambda_n$ by construction. Hence
$$
\|\mathcal S_n\|_{L^\infty(0,T;L^2_x)}\leqslant\|j_{F,n}\|_{L^\infty(0,T;L^2_x)}+\lambda_n\|\rho_n\|_{L^\infty(0,T;L^2_x)}\leqslant C_{n,T,\lambda_n}.
$$
We now solve the projected fluid equation in $X_n$:
\begin{equation}\label{eq:approx-fluid}
\pa_tu_n+J_n[(u_n\cdot\na_x)u_n]-J_n\Delta_xu_n=J_n\mathcal S_n,\qquad u_n(0)=u_{n,0}.
\end{equation}
Since $X_n$ is finite-dimensional, the map
$$
u\longmapsto J_n\Delta_xu-J_n[(u\cdot\na_x)u]
$$
is locally Lipschitz on $X_n$. Moreover, $J_n\mathcal S_n\in L^\infty_{\mathrm{loc}}(\RR_+;X_n)$. Hence \eqref{eq:approx-fluid} admits a unique maximal solution
$$
u_n\in W^{1,\infty}_{\mathrm{loc}}\bigl([0,T_{n,\star});X_n\bigr).
$$
In particular, $u_n$ is smooth in the spatial variable. Since $J_n$ is an orthogonal projection, $J_nu_n=u_n$ and $\na_x\cdot u_n=0$, taking the $L^2_x$ scalar product of \eqref{eq:approx-fluid} with $u_n$ gives, for almost every $t\in(0,T_{n,\star})$,
\begin{equation}\label{eq:fluid-energy-galerkin}
\frac12\frac{\ud}{\ud t}\|u_n\|_{L^2_x}^2+\|\na_xu_n\|_{L^2_x}^2=\int_{\RR^d}\mathcal S_n\cdot u_n\,\ud x .
\end{equation}
Consequently, for every $T>0$ and $0\leqslant t<\min\{T,T_{n,\star}\}$,
$$
\|u_n(t)\|_{L^2_x}\leqslant\|u_{n,0}\|_{L^2_x}+\int_0^t\|\mathcal S_n(\tau)\|_{L^2_x}\,\ud\tau\leqslant C_{n,T,\lambda_n}.
$$
This excludes blow-up in finite time and yields $T_{n,\star}=\infty$. Integrating \eqref{eq:fluid-energy-galerkin} in time, we also obtain
\begin{equation}\label{eq:fluid-bound-galerkin}
\sup_{0\leqslant t\leqslant T}\|u_n(t)\|_{L^2_x}^2+\int_0^T\|\na_xu_n(t)\|_{L^2_x}^2\,\ud t\leqslant C_{n,T,\lambda_n},
\end{equation}
where $C_{n,T,\lambda_n}$ is independent of the choice of $\tilde u$. In particular,
$$
u_n\in L^\infty_{\mathrm{loc}}\bigl(\RR_+;L^2_\sigma(\RR^d)\bigr)\cap L^2_{\mathrm{loc}}\bigl(\RR_+;H^1_\sigma(\RR^d)\bigr).
$$

\paragraph{The fixed point.}
Fix an arbitrary $T>0$ and set
$$
X_T:=C\bigl([0,T];L^2_\sigma(\RR^d)\bigr).
$$
By uniqueness for the prescribed-field kinetic equation and the projected fluid equation, the restrictions of $f_n$ and $u_n$ to $[0,T]$ depend only on the restriction of $\tilde u$ to this interval. Since every element of $X_T$ admits a continuous extension to $\RR_+$, the following map is well defined:
$$
\mathcal T_n:X_T\longrightarrow X_T,\qquad \mathcal T_n(\tilde u):=u_n,
$$
where, for simplicity, we use the same notation for the fields and their restrictions to $[0,T]$. We shall prove that $\mathcal T_n$ admits a unique fixed point on $X_T$. For fixed $n$ and $\lambda_n$, uniqueness ensures that the solutions constructed on different finite time intervals agree on their intersections.

\noindent We follow the proof of \cite[Proposition~2.22]{DH26}. For $\alpha>0$, equip $X_T$ with the equivalent norm
$$
\|z\|_{\alpha,T}:=\sup_{0\leqslant t\leqslant T}\ue^{-\alpha t}\|z(t)\|_{L^2_x}.
$$
Let $\tilde u_1,\tilde u_2\in X_T$ and denote the corresponding kinetic and fluid solutions by $f_{n,i},u_{n,i}$, $i=1,2$, where
$$
u_{n,i}:=\mathcal T_n(\tilde u_i),\qquad i=1,2.
$$
In the following estimates, $C$ may depend on $n,T,\lambda_n,F,r_0$ and the initial data, but not on $\tilde u_1,\tilde u_2$ or $\alpha$. The two kinetic solutions have the same initial datum $f_{n,0}$, and their prescribed fields are $\mathcal R_{\lambda_n}(\tilde u_1)$ and $\mathcal R_{\lambda_n}(\tilde u_2)$. Since $\mathcal R_{\lambda_n}$ is $1$-Lipschitz, Proposition~\ref{prop:linear-stability-whole}, \eqref{eq:linear-weighted-whole} with $p=2$, and Cauchy--Schwarz in time give, for $\alpha>C$,
\begin{equation}\label{eq:kinetic-difference-fixed-point}
\sup_{0<t<T}\ue^{-\alpha t}\int_{\RR^{2d}}\la v\ra|f_{n,1}(t)-f_{n,2}(t)|\,\ud v \ud x\leqslant\frac{C}{\sqrt{\alpha-C}}\|\tilde u_1-\tilde u_2\|_{\alpha,T}.
\end{equation}
By Property~\ref{A3}, the Lipschitz bounds for $\mathcal R_{\lambda_n}$ and $\alpha_{\lambda_n}$, and the $L^2_x$ bounds on $\rho_{n,i}$ and $j_{F,n,i}$, we have
\begin{equation}\label{eq:force-difference-fixed-point}
\|\mathcal S_{n,1}-\mathcal S_{n,2}\|_{L^1_x}\leqslant C\left(\int_{\RR^{2d}}\la v\ra|f_{n,1}-f_{n,2}|\,\ud v \ud x+\|\tilde u_1-\tilde u_2\|_{L^2_x}\right).
\end{equation}
We now estimate the difference of the fluid velocities. Set $w:=u_{n,1}-u_{n,2}$. Subtracting the two equations in \eqref{eq:approx-fluid}, we obtain
$$
\pa_tw+J_n[(w\cdot\na_x)u_{n,1}]+J_n[(u_{n,2}\cdot\na_x)w]-J_n\Delta_xw=J_n(\mathcal S_{n,1}-\mathcal S_{n,2}),\qquad w(0)=0.
$$
Taking the $L^2_x$ scalar product with $w$ and using $\na_x\cdot u_{n,2}=0$, we find
$$
\frac12\frac{\ud}{\ud t}\|w\|_{L^2_x}^2+\|\na_xw\|_{L^2_x}^2=-\int_{\RR^d}(w\cdot\na_x)u_{n,1}\cdot w\,\ud x+\int_{\RR^d}(\mathcal S_{n,1}-\mathcal S_{n,2})\cdot w\,\ud x .
$$
Since $u_{n,1},w\in X_n$, the equivalence of norms on $X_n$ and \eqref{eq:fluid-bound-galerkin} give
$$
\|\na_xu_{n,1}\|_{L^\infty_x}\leqslant C_n\|u_{n,1}\|_{L^2_x}\leqslant C,\qquad \|w\|_{L^\infty_x}\leqslant C_n\|w\|_{L^2_x}.
$$
Consequently,
$$
\frac12\frac{\ud}{\ud t}\|w\|_{L^2_x}^2+\|\na_xw\|_{L^2_x}^2\leqslant C\|w\|_{L^2_x}^2+C_n\|\mathcal S_{n,1}-\mathcal S_{n,2}\|_{L^1_x}\|w\|_{L^2_x}.
$$
Since $w(0)=0$, Gr\"onwall's inequality yields
\begin{equation}\label{eq:fluid-difference-fixed-point}
\|w(t)\|_{L^2_x}\leqslant C\int_0^t\ue^{C(t-\tau)}\|\mathcal S_{n,1}(\tau)-\mathcal S_{n,2}(\tau)\|_{L^1_x}\,\ud\tau .
\end{equation}
Multiplying \eqref{eq:fluid-difference-fixed-point} by $\ue^{-\alpha t}$ and using \eqref{eq:kinetic-difference-fixed-point} and \eqref{eq:force-difference-fixed-point}, we obtain, for $\alpha>C$,
$$
\begin{aligned}
\ue^{-\alpha t}\|w(t)\|_{L^2_x}
&\leqslant C\left(1+\frac{C}{\sqrt{\alpha-C}}\right)\|\tilde u_1-\tilde u_2\|_{\alpha,T}\int_0^t\ue^{-(\alpha-C)(t-\tau)}\,\ud\tau\\
&\leqslant\frac{C}{\alpha-C}\left(1+\frac{C}{\sqrt{\alpha-C}}\right)\|\tilde u_1-\tilde u_2\|_{\alpha,T}.
\end{aligned}
$$
Taking the supremum over $t\in[0,T]$ gives
$$
\|\mathcal T_n(\tilde u_1)-\mathcal T_n(\tilde u_2)\|_{\alpha,T}\leqslant\frac{C}{\alpha-C}\left(1+\frac{C}{\sqrt{\alpha-C}}\right)\|\tilde u_1-\tilde u_2\|_{\alpha,T}.
$$
Choosing $\alpha$ sufficiently large, we obtain a strict contraction on $X_T$. Banach's fixed-point theorem and the uniqueness of the kinetic solution therefore give a unique solution to the truncated coupled system on $[0,T]$.

\paragraph{The approximate coupled system.}
We now show that the truncation of the fluid velocity can be removed. Unlike the periodic case, the free entropy--energy is not bounded from below. We therefore use the modified functional \eqref{eq:modified-functional} to control the fluid velocity on every finite time interval.

\begin{proposition}[Global existence and uniqueness for the approximate system]\label{prop:solutions-VFPNS-approx}
Let $(f_0,u_0)$ satisfy the assumptions of Theorem~\ref{thm:weak}. For every $n\geqslant1$, the approximate system
\begin{subequations}\label{VFPNS-approx}
\begin{align}
\pa_t f_n+v\cdot\na_x f_n+\na_v\cdot G_n&=0, \label{VFPNS-approx-VFP}\\
\pa_tu_n+J_n[(u_n\cdot\na_x)u_n]-J_n\Delta_xu_n&=J_n(j_{F,n}-\rho_nu_n), \label{VFPNS-approx-NS}\\
\na_x\cdot u_n&=0,
\end{align}
\end{subequations}
where
\begin{equation}\label{eq:approx-flux}
G_n:=(u_n+\na_v\log F)f_n-\na_v f_n ,
\end{equation}
with initial data
$$
f_n(0)=f_{n,0},\qquad u_n(0)=u_{n,0}=J_nu_0,
$$
admits a unique global solution $(f_n,u_n)$ with $f_n\geqslant0$ in the class of Theorem~\ref{thm:VFP-linear-whole} and
$$
u_n\in W^{1,\infty}_{\mathrm{loc}}\bigl(\RR_+;X_n\bigr).
$$
Moreover, the particle mass is conserved and, for every $t>0$, the following free entropy--energy inequality holds:
\begin{equation}\label{eq:approx-energy}
\mathcal E(f_n(t),u_n(t))+\int_0^t\left(\bigl\|\na_xu_n(\tau)\bigr\|_{L^2_x}^2+\int_{\RR^{2d}}\frac{|G_n(\tau)|^2}{f_n(\tau)}\,\ud v \ud x\right)\ud\tau\leqslant\mathcal E(f_{n,0},u_{n,0}) .
\end{equation}
\end{proposition}

\noindent \bp Fix an arbitrary $T>0$ and let $(f_n,u_n)$ be the unique solution of the truncated coupled system obtained by the preceding fixed-point argument. At the fixed point, $\tilde u_n=\mathcal R_{\lambda_n}(u_n)$. Since $\alpha_{\lambda_n}(u_n)u_n=\tilde u_n$, the fluid energy identity \eqref{eq:fluid-energy-galerkin} becomes
$$
\frac12\frac{\ud}{\ud t}\|u_n\|_{L^2_x}^2+\|\na_xu_n\|_{L^2_x}^2=\int_{\RR^d}\bigl(\tilde u_n\cdot j_{F,n}-\rho_n|\tilde u_n|^2\bigr)\,\ud x .
$$
For the kinetic equation, the entropy test of \cite[Proposition~2.23]{DH26}, with the spatial cutoff removed as in Proposition~\ref{prop:linear-uniform-whole}, gives
$$
\mathcal E(f_n(t),0)+\int_0^t\!\!\int_{\RR^{2d}}f_n\left|\na_v\log\left(\frac{f_n}{F}\right)\right|^2\,\ud v \ud x \ud\tau\leqslant\mathcal E(f_{n,0},0)+\int_0^t\!\!\int_{\RR^d}\tilde u_n\cdot j_{F,n}\,\ud x \ud\tau .
$$
Since $\tilde u_n$ is independent of $v$ and $\na_v f_n$ is integrable, integration in $v$ gives
$$
\int_{\RR^{2d}}\tilde u_n\cdot\na_v\log\left(\frac{f_n}{F}\right)f_n\,\ud v \ud x=\int_{\RR^d}\tilde u_n\cdot j_{F,n}\,\ud x .
$$
Adding the fluid identity to the kinetic entropy inequality and completing the square, we obtain, for almost every $0<t<T$,
\begin{equation}\label{eq:approx-energy-truncated}
\mathcal E(f_n(t),u_n(t))+\int_0^t\left(\|\na_xu_n\|_{L^2_x}^2+\int_{\RR^{2d}}\frac{|(\tilde u_n+\na_v\log F)f_n-\na_v f_n|^2}{f_n}\,\ud v \ud x\right)\ud\tau\leqslant\mathcal E(f_{n,0},u_{n,0}).
\end{equation}
Let $P_n$, $W_n$ and $\mathcal Y_{a,n}$ denote $P$, $W$ and $\mathcal Y_a$ evaluated at the approximate solution. The same kinetic flux occurs in \eqref{eq:approx-energy-truncated} and in the tests for $P_n$ and $W_n$. The proof of Lemma~\ref{lem:modified-energy} therefore gives
$$
\mathcal Y_{a,n}(t)+\frac12\int_0^t\!\!\left(\|\na_xu_n\|_{L^2_x}^2+\int_{\RR^{2d}}\frac{|(\tilde u_n+\na_v\log F)f_n-\na_v f_n|^2}{f_n}\,\ud v \ud x\right)\ud\tau\leqslant\mathcal Y_{a,n}(0)+C\!\!\int_0^t\bigl(1+\mathcal Y_{a,n}(\tau)\bigr)\,\ud\tau .
$$
Here $C$ is independent of $n$ and $\lambda_n$, since the terms containing the kinetic flux are estimated directly by the dissipation in \eqref{eq:approx-energy-truncated}. By the convergence of $f_{n,0}$ established after \eqref{f_0-approx-VFP} and the convergence of $J_nu_0$ in $L^2_x$, we have $\mathcal Y_{a,n}(0)\to\mathcal Y_a(0)$. Hence \eqref{eq:Y-controls} and Gr\"onwall's inequality give
$$
\sup_{0\leqslant t\leqslant T}\|u_n(t)\|_{L^2_x}\leqslant C_T,
$$
where $C_T$ is independent of both $n$ and $\lambda_n$. Choose $\lambda_n>C_nC_T$. Since $u_n(t)\in X_n$, we have
$$
\sup_{0\leqslant t\leqslant T}\|u_n(t)\|_{L^\infty_x}\leqslant C_n \sup_{0\leqslant t\leqslant T}\|u_n(t)\|_{L^2_x}\leqslant C_nC_T<\lambda_n .
$$
Thus 
$$ 
\tilde u_n = \mathcal R_{\lambda_n}(u_n) =u_n \qquad \text{and} \qquad \mathcal S_n=j_{F,n}-\rho_nu_n \qquad \text{on } \ [0,T]. 
$$
The choice of $\lambda_n$ may depend on $T$. To see that the resulting solutions agree on their common interval, let $0<T_1<T_2$ and restrict the solution on $[0,T_2]$ to $[0,T_1]$. Choose a common truncation level larger than the $L^\infty((0,T_1)\times\RR^d)$ norms of both velocities. The two pairs then solve the same truncated system on $[0,T_1]$ with the same initial data. Uniqueness of the fixed point and of the kinetic solution shows that they coincide there. Since $T>0$ was arbitrary, this gives a unique global approximate solution for each $n$.
\ep

\subsection{Compactness and proof of Theorem~\ref{thm:weak}}\label{Subsec: proof of global weak sol}

Having established global existence and uniqueness for the approximate system \eqref{VFPNS-approx}, we now turn to the passage to the limit as $n\to\infty$. We first derive estimates uniform in $n$ on every finite time interval. We then establish local strong compactness of the fluid velocities and identify the limits of the nonlinear terms in both equations. Finally, we prove the convergence of the logarithmic moment $P_n$, which allows us to pass to the limit in the free entropy--energy inequality \eqref{eq:approx-energy}.

\noindent The uniqueness of the approximate solutions allows us to work with a single sequence $(f_n,u_n)$ defined on $\RR_+$. Since uniqueness of weak solutions to \eqref{VFPNS} is not known in general, we cannot construct solutions independently on successive finite time intervals and identify them on their intersections. Instead, we extract subsequences successively on $[0,k]$, $k\in\NN$, and use a diagonal argument to obtain a single subsequence converging on every finite time interval. Its limit defines a global weak solution.

\medskip

\noindent \emph{Proof of Theorem~\ref{thm:weak}.} Let $(f_0,u_0)$ satisfy the assumptions of Theorem~\ref{thm:weak}. For every $n\geqslant1$, let $(f_n,u_n)$ be the unique global solution of \eqref{VFPNS-approx} given by Proposition~\ref{prop:solutions-VFPNS-approx}, with initial data
$$
f_n(0)=f_{n,0},\qquad u_n(0)=u_{n,0}=J_nu_0.
$$
Fix an arbitrary $T>0$. Throughout the proof, $C_T$ denotes a positive constant which may change from one line to another but is independent of $n$.

\paragraph{Uniform a priori estimates.}
By Proposition~\ref{prop:solutions-VFPNS-approx}, the approximate solutions satisfy the free entropy--energy inequality \eqref{eq:approx-energy}. Moreover, by the construction of the initial data,
$$
M_{f_n}\leqslant M_f,\qquad \mathcal Y_{a,n}(0)\longrightarrow\mathcal Y_a(0).
$$
Applying the modified energy estimate established in the proof of Proposition~\ref{prop:solutions-VFPNS-approx}, together with the entropy estimate in the proof of Corollary~\ref{cor:absolute-entropy}, we obtain
\begin{align}\label{eq:uniform-main}
&\sup_{0<t<T}\left(\|u_n(t)\|_{L^2_x}^2+\int_{\RR^{2d}}f_n(t)\bigl(1+|\log f_n(t)|+|\log F|+\Psi\bigr)\,\ud v \ud x\right)\nonumber\\
&\qquad+\int_0^T\left(\|\na_xu_n\|_{L^2_x}^2+\int_{\RR^{2d}}\frac{|G_n|^2}{f_n}\,\ud v \ud x\right)\ud t\leqslant C_T .
\end{align}
Moreover, arguing as in the proof of Corollary~\ref{cor:absolute-entropy}, we obtain
\begin{equation}\label{eq:uniform-fisher}
\int_0^T\!\!\int_{\RR^{2d}}\left(|u_n+\na_v\log F|^2+|u_n|^2+|\na_v\log F|^2+|\na_v\log f_n|^2\right)f_n\,\ud v \ud x \ud t\leqslant C_T .
\end{equation}

\paragraph{Weak convergence and conservation of mass.}
By \eqref{eq:uniform-main}, the sequence $(f_n)$ is uniformly integrable on $(0,T)\times\RR^{2d}$. Moreover, the bound on $P_n$ gives, for $R\geqslant2$,
\begin{equation}\label{eq:tightness}
\sup_{n\geqslant1}\sup_{0<t<T}\int_{\{|x|+|v|>R\}}f_n(t)\,\ud v \ud x\leqslant\frac{C_T}{\log(1+R)} .
\end{equation}
Indeed, $\Psi(x,v)=\log(\la x\ra+\la v\ra)\geqslant\log R$ on $\{|x|+|v|>R\}$. Thus the entropy bound controls the large values of $f_n$, while \eqref{eq:tightness} controls its mass outside bounded sets. By the Dunford--Pettis theorem and the fluid estimates in \eqref{eq:uniform-main}, there exist $f\geqslant0$ and $u$ such that, after extraction,
\begin{equation}\label{eq:weak-convergences}
\begin{aligned}
f_n&\rightharpoonup f &&\text{in } L^1\bigl((0,T)\times\RR^{2d}\bigr),\\
u_n&\rightharpoonup^*u &&\text{in } L^\infty\bigl(0,T;L^2(\RR^d)\bigr),\\
\na_xu_n&\rightharpoonup\na_xu &&\text{in } L^2\bigl(0,T;L^2(\RR^d)\bigr).
\end{aligned}
\end{equation}
Since the first convergence is global in $(x,v)$, we may test it against any bounded function of time. For every $\zeta\in C_c^\infty(0,T)$, conservation of mass in Proposition~\ref{prop:solutions-VFPNS-approx} gives
$$
\int_0^T\zeta(t)\int_{\RR^{2d}}f(t)\,\ud v \ud x \ud t=\lim_{n\to\infty}M_{f_n}\int_0^T\zeta(t)\,\ud t=M_f\int_0^T\zeta(t)\,\ud t .
$$
Hence $f$ has mass $M_f$ for almost every $t>0$.

\noindent Testing the first convergence in \eqref{eq:weak-convergences} against bounded functions of $(t,x)$ independent of $v$, we also obtain
$$
\rho_n\rightharpoonup\rho:=\int_{\RR^d}f\,\ud v\qquad\text{in }L^1 \bigl((0,T)\times\RR^d\bigr).
$$
Similarly,
$$
j_{F,n}\longrightarrow j_F:=-\int_{\RR^d}(\na_v\log F)f\,\ud v\qquad\text{ in } \ \mathcal D'\bigl((0,T)\times\RR^d\bigr) .
$$
To see this, first restrict the velocity integral to $\{|\na_v\log F|\leqslant K\}$, where the coefficient is bounded. On the complement, \textcolor{blue}{\eqref{eq:uniform-fisher}} gives
$$
\int_0^T\!\!\int_{\{|\na_v\log F|>K\}}|\na_v\log F|f_n\,\ud v \ud x \ud t\leqslant\frac1K\int_0^T\!\!\int_{\RR^{2d}}|\na_v\log F|^2f_n\,\ud v \ud x \ud t\leqslant\frac{C_T}{K}.
$$
The same bound holds for $f$ by truncation of $|\na_v\log F|^2$ and monotone convergence. Letting $K\to\infty$ gives the assertion.

\paragraph{Local compactness of the fluid velocities.}
Recall that the forcing in the fluid equation of \eqref{VFPNS-approx} is given by
$$
\mathcal S_n=j_{F,n}-\rho_nu_n=-\int_{\RR^d}(u_n+\na_v\log F)f_n\,\ud v.
$$
By the Cauchy--Schwarz inequality and conservation of mass,
$$
\|\mathcal S_n(t)\|_{L^1_x}^2\leqslant M_{f_n}\int_{\RR^{2d}}|u_n+\na_v\log F|^2f_n\,\ud v \ud x.
$$
Consequently, \eqref{eq:uniform-fisher} yields
\begin{equation}\label{eq:uniform-force}
\|\mathcal S_n\|_{L^2(0,T;L^1_x)}\leqslant C_T.
\end{equation}
Since $J_n$ is the $L^2_x$-orthogonal projection onto $X_n$, we have $J_nw_j=w_j$ for every $n\geqslant j$. Testing \eqref{VFPNS-approx-NS} by $w_j$, we obtain
$$
\left|\frac{\ud}{\ud t}\langle u_n,w_j\rangle_{L^2_x}\right|\leqslant\|u_n\|_{L^2_x}^2\|\na_xw_j\|_{L^\infty_x}+\|\na_xu_n\|_{L^2_x}\|\na_xw_j\|_{L^2_x}+\|\mathcal S_n\|_{L^1_x}\|w_j\|_{L^\infty_x}.
$$
By \eqref{eq:uniform-main} and \eqref{eq:uniform-force}, for every fixed $j\geqslant1$,
$$
\sup_{n\geqslant j}\|\langle u_n,w_j\rangle_{L^2_x}\|_{H^1(0,T)}\leqslant C_{T,j}.
$$
By compactness of the embedding $H^1(0,T)\hookrightarrow C([0,T])$ and a diagonal extraction, we obtain
$$
\langle u_n,w_j\rangle_{L^2_x}\longrightarrow\langle u,w_j\rangle_{L^2_x}\qquad\text{in }C([0,T]),\qquad\forall\,j\geqslant1.
$$
By density and the uniform $L^\infty(0,T;L^2_x)$ bound, the same convergence holds with $w_j$ replaced by any $\varphi\in L^2_\sigma(\RR^d)$. In particular,
$$
u_n(t)\rightharpoonup u(t)\qquad\text{in }L^2_\sigma(\RR^d),\qquad\forall\,t\in[0,T].
$$
For every $R>0$, the compact embedding $L^2(B_R)\hookrightarrow H^{-1}(B_R)$ therefore gives
$$
u_n(t)\longrightarrow u(t)\qquad\text{in } H^{-1}(B_R).
$$
By dominated convergence,
$$
u_n\longrightarrow u\qquad\text{in } L^2\bigl(0,T;H^{-1}(B_R)\bigr).
$$
Combining this convergence with the uniform $L^2(0,T;H^1(B_R))$ bound, we obtain
\begin{equation}\label{eq:strong-u-local}
u_n\longrightarrow u\qquad\text{in } L^2\bigl(0,T;L^2(B_R)\bigr),\qquad \forall\,R>0.
\end{equation}
After a further extraction, $u_n\to u$ almost everywhere on $\RR_+\times\RR^d$.

\paragraph{Passage to the limit in the nonlinear terms.}
We first show that the sequence $(u_nf_n)$ is relatively weakly compact in $L^1((0,T)\times\RR^{2d})$. Indeed, for every measurable subset $A$ of $(0,T)\times\RR^d\times\RR^d$, the Cauchy--Schwarz inequality and \eqref{eq:uniform-fisher} give
$$
\int_A|u_n|f_n\,\ud v \ud x \ud t\leqslant\left(\int_A|u_n|^2f_n\,\ud v \ud x \ud t\right)^{1/2}\left(\int_Af_n\,\ud v \ud x \ud t\right)^{1/2}\leqslant C_T\left(\int_Af_n\,\ud v \ud x \ud t\right)^{1/2}.
$$
Consequently, the uniform integrability of $(f_n)$ and \eqref{eq:tightness} imply the corresponding properties for $(u_nf_n)$. By the Dunford--Pettis theorem, after extraction, there exists $m\in L^1\bigl((0,T)\times\RR^{2d}\bigr)$ such that
$$
u_nf_n\rightharpoonup m\qquad\text{in } L^1 \bigl((0,T)\times\RR^{2d}\bigr).
$$
It remains to identify $m$. To this end, we write
$$
\frac{1}{1+|u_n|}(u_nf_n)=\frac{u_n}{1+|u_n|}f_n.
$$
By \eqref{eq:strong-u-local}, the two sequences of coefficients are uniformly bounded and converge almost everywhere to $(1+|u|)^{-1}$ and $u/(1+|u|)$, respectively. To justify the passage to the limit, let $a_n$ denote either of these coefficients and $a$ its pointwise limit. For every compact subset $K$ of $(0,T)\times\RR^{2d}$ and every $\delta>0$, we have
$$
\int_K|a_n-a|f_n\,\ud v \ud x \ud t\leqslant\delta T M_f+2\int_{K\cap\{|a_n-a|>\delta\}}f_n\,\ud v \ud x \ud t.
$$
Since the measure of $K\cap\{|a_n-a|>\delta\}$ tends to zero as $n\to\infty$ for every fixed $\delta>0$, the last integral converges to zero by the uniform integrability of $(f_n)$. Letting $\delta\to0$ gives the desired convergence. The same argument applies to $(u_nf_n)$ by its uniform integrability. We obtain
$$
\frac{m}{1+|u|}=\frac{u}{1+|u|}f.
$$
and hence $m=uf$ almost everywhere. Integrating in $v$, we also obtain
\begin{equation}\label{eq:rho-u-limit}
u_nf_n\rightharpoonup uf\quad\text{in } L^1 \bigl((0,T)\times\RR^{2d}\bigr),\qquad \rho_nu_n\rightharpoonup\rho u\quad\text{in } L^1 \bigl((0,T)\times\RR^d\bigr).
\end{equation}
Notice that this argument requires neither an $L^p$ bound on the kinetic density nor an $L^p_x$ bound on the spatial density for any $p>1$.

\noindent By \eqref{eq:strong-u-local},
$$
u_n\otimes u_n\longrightarrow u\otimes u\qquad\text{in }L^1\bigl((0,T)\times B_R\bigr),\qquad\forall\,R>0.
$$
Together with \eqref{eq:weak-convergences}, \eqref{eq:rho-u-limit} and the convergence of $j_{F,n}$ to $j_F$, this allows us to pass to the limit in the weak formulation of \eqref{VFPNS-approx-NS} against $\zeta(t)w_j(x)$, with $\zeta\in C_c^\infty([0,T))$. By density of the span of the $w_j$ in $H^m_\sigma(\RR^d)$ and the embedding $H^m(\RR^d)\hookrightarrow W^{1,\infty}(\RR^d)$, we recover \eqref{eq:weak-fluid} with initial datum $u_0$.

\paragraph{The kinetic flux and the dissipation.}
Similarly, by \eqref{eq:uniform-main}, \eqref{eq:uniform-fisher} and the Cauchy--Schwarz inequality, for every measurable subset $A$ of $(0,T)\times\RR^{2d}$, we have
$$
\int_A\bigl(|G_n|+|\na_vf_n|\bigr)\,\ud v \ud x \ud t\leqslant C_T\left(\int_Af_n\,\ud v \ud x \ud t\right)^{1/2}.
$$
The Dunford--Pettis theorem therefore gives, after extraction,
$$
G_n\rightharpoonup G,\qquad \na_vf_n\rightharpoonup\na_vf\qquad\text{in } L^1 \bigl((0,T)\times\RR^{2d}\bigr).
$$
By \eqref{eq:rho-u-limit}, the local boundedness of $\na_v\log F$, and the weak convergence of $f_n$, we may pass to the limit in \eqref{eq:approx-flux} in distributions. Equation \eqref{VFPNS-approx-VFP} then gives
\begin{equation}\label{eq:identify-flux}
G=(u+\na_v\log F)f-\na_v f,\qquad \pa_t f+v\cdot\na_x f+\na_v\cdot G=0.
\end{equation}
Indeed, for a compactly supported test function, the transport velocity is bounded on its velocity support. Taking tests whose support meets $t=0$ and using $f_{n,0}\to f_0$ in $L^1(\RR^{2d})$ gives the initial datum $f_0$.

\noindent By convex lower semicontinuity of $(z,\xi)\mapsto|\xi|^2/z$, applied to $(f_n,G_n)$, $(f_n,\na_v f_n)$ and $(f_n,u_nf_n)$, we obtain
$$
\int_0^T\!\!\int_{\RR^{2d}}\left(\frac{|G|^2}{f}+\frac{\bigl|\na_v f\bigr|^2}{f}+|u|^2f\right)\,\ud v \ud x \ud t\leqslant C_T .
$$
Together with the bound on $|\na_v\log F|^2f$, this gives \eqref{additional bounds on f,u}.

\paragraph{The logarithmic moment and the free entropy--energy inequality.}
To pass to the limit in \eqref{eq:approx-energy}, we need convergence of $P_n$, since this moment is subtracted when the free entropy--energy is written in the form \eqref{eq:lower-Y}. The uniform bound on $P_n$ alone is therefore insufficient. Testing the kinetic equation \eqref{VFPNS-approx-VFP} by the truncated weights used in Proposition~\ref{prop:weak-modified-energy}, we obtain
\begin{equation}\label{eq:Pn-balance}
P_n(t)-P_n(0)=\int_0^t\!\!\int_{\RR^{2d}}\bigl[(v\cdot\na_x\Psi)f_n+\na_v\Psi\cdot G_n\bigr]\,\ud v \ud x \ud\tau .
\end{equation}
By \eqref{eq:Psi-derivatives} and Cauchy--Schwarz,
$$
\left|\frac{\ud}{\ud t}P_n(t)\right|\leqslant M_{f_n}+M_{f_n}^{1/2}\left(\int_{\RR^{2d}}\frac{|G_n(t)|^2}{f_n(t)}\,\ud v \ud x\right)^{1/2}.
$$
Consequently, \eqref{eq:uniform-main} gives
$$
\sup_{n\geqslant1}\|P_n\|_{H^1(0,T)}\leqslant C_T .
$$
By the compact embedding of $H^1(0,T)$ into $C([0,T])$, the sequence $(P_n)$ is relatively compact in $C([0,T])$. It remains to identify its limit. Since $v\cdot\na_x\Psi$ and $\na_v\Psi$ are bounded, the weak convergences of $f_n$ and $G_n$ in $L^1((0,T)\times\RR^{2d})$ allow us to pass directly to the limit in both terms on the right-hand side of \eqref{eq:Pn-balance}. Thus, using $P_n(0)\to P(0)$, we obtain
$$
\lim_{n\to\infty}P_n(t)=P(0)+\int_0^t\!\!\int_{\RR^{2d}}\bigl[(v\cdot\na_x\Psi)f+\na_v\Psi\cdot G\bigr]\,\ud v \ud x \ud\tau .
$$
The same test in \eqref{eq:identify-flux} identifies the right-hand side with $P(t)$. Since every convergent subsequence has the same limit, we conclude that
\begin{equation}\label{eq:P-strong-convergence}
P_n\longrightarrow P\qquad\text{in }C([0,T]).
\end{equation}
Finally, let $\zeta\in C_c^\infty(0,T)$ be nonnegative. Multiply \eqref{eq:approx-energy} by $\zeta(t)$ and integrate in $t$. By \eqref{eq:lower-Y}, with $a>d$ fixed, the free entropy--energy can be written as
$$
\mathcal E(f_n,u_n)=\frac12\|u_n\|_{L^2_x}^2+\int_{\RR^{2d}}f_n\log\left(\frac{f_n}{\mathsf F\!_a}\right) \ud v \ud x-aP_n-M_{f_n}(1+\log Z_a).
$$
The first two terms are weakly lower semicontinuous after integration against $\zeta$, since $\mathsf F\!_a$ is a fixed probability density. The remaining terms converge by \eqref{eq:P-strong-convergence} and $M_{f_n}\to M_f$. We therefore have
$$
\int_0^T\zeta(t)\,\mathcal E(f(t),u(t))\,\ud t\leqslant\liminf_{n\to\infty}\int_0^T\zeta(t)\,\mathcal E(f_n(t),u_n(t))\,\ud t .
$$
For the dissipation, the weak convergence of $\na_xu_n$ and the convexity of $(z,\xi)\mapsto|\xi|^2/z$ give, for every $t\in(0,T)$,
$$
\int_0^t\mathcal D(f(\tau),u(\tau))\,\ud\tau\leqslant\liminf_{n\to\infty}\int_0^t\mathcal D(f_n(\tau),u_n(\tau))\,\ud\tau .
$$
Since both $\zeta$ and the dissipation are nonnegative, Fatou's lemma yields
$$
\int_0^T\zeta(t)\int_0^t\mathcal D(f(\tau),u(\tau))\,\ud\tau \ud t\leqslant\liminf_{n\to\infty}\int_0^T\zeta(t)\int_0^t\mathcal D(f_n(\tau),u_n(\tau))\,\ud\tau \ud t .
$$
Combining the preceding inequalities and recalling that
$$
\mathcal E(f_{n,0},u_{n,0})\longrightarrow \mathcal E(f_0,u_0),
$$
we may pass to the limit in \eqref{eq:approx-energy} to obtain
$$
\int_0^T\zeta(t)\left[\mathcal E(f(t),u(t))+\int_0^t\mathcal D(f(\tau),u(\tau))\,\ud\tau\right]\ud t \leqslant \mathcal E(f_0,u_0)\int_0^T\zeta(t)\,\ud t .
$$
Since $\zeta$ is arbitrary and nonnegative, this proves \eqref{eq:weak-energy} for almost every $t\in(0,T)$. The bounds on $P$ and $W$ follow by truncation of their weights and monotone convergence. Thus $(f,u)$ is a global weak solution of \eqref{VFPNS} in the sense of Definition~\ref{def:weak}. This completes the proof of Theorem~\ref{thm:weak}.
\ep

\subsection{Weak uniqueness in dimension two}\label{Subsec:weak-uniqueness}

The aim of this subsection is to prove Theorem~\ref{thm:weak-uniqueness} under the same assumptions on the initial data as for global weak existence. We follow the entropy comparison argument developed in \cite[Subsection~5.2]{DH26}. Two additional estimates are needed in the present setting. First, the regularizing effect of the Kolmogorov equation provides an $L^2(0,T;L^p_x)$ bound on the spatial density $\rho$ for some $p>1$, without any $L^p$ assumption on the initial kinetic density. Second, combining the uniform integrability of the spatial entropy established in Lemma~\ref{lem:uniform-spatial-entropy} with a dyadic decomposition of the fluid equation, we obtain $u\in L^2(0,T;L^\infty_x)$. These two estimates, together with the following logarithmic inequality, allow us to conclude by Osgood's lemma.

\begin{lemma}[Logarithmic estimates in dimension two]\label{lem:logarithmic-R2}
Let $\varrho\in L^1(\RR^2)$ be a nonnegative function. Then, for every $z\in H^1(\RR^2)$,
\begin{equation}\label{eq:entropy-weighted-R2}
\int_{\RR^2}\varrho|z|^2\,\ud x\leqslant C\left(1+\int_{\{\varrho>1\}}\varrho\log\varrho\,\ud x\right)\|z\|_{H^1_x}^2.
\end{equation}
If, in addition, $\varrho\in L^p(\RR^2)$ for some $p>1$, then
\begin{equation}\label{eq:logarithmic-R2}
\int_{\RR^2}\varrho|z|^2\,\ud x\leqslant C_p\|\varrho\|_{L^1_x}\left(1+\log\left(1+\frac{\|\varrho\|_{L^p_x}}{\|\varrho\|_{L^1_x}}\right)\right)\|z\|_{H^1_x}^2,
\end{equation}
where the right-hand side is understood to be zero if $\varrho=0$.
\end{lemma}

\noindent \bp We may assume that $\varrho\ne0$ and $z\ne0$. Set
$$
y(x):=\frac{4\pi|z(x)|^2}{\|z\|_{H^1_x}^2}.
$$
By the Trudinger--Moser inequality on $\RR^2$, see \cite[Theorem~1.1]{Ruf}, we have
$$
\int_{\RR^2}(\ue^{y(x)}-1)\,\ud x\leqslant C.
$$
To prove \eqref{eq:entropy-weighted-R2}, we distinguish two cases. On $\{\varrho\leqslant\ue^{y/2}\}$, we have
$$
\varrho y\leqslant y\ue^{y/2}\leqslant C(\ue^y-1).
$$
On $\{\varrho>\ue^{y/2}\}$, we have $\varrho>1$ and
$$
\varrho y\leqslant2\varrho\log\varrho.
$$
Integrating these two inequalities, we obtain
$$
\int_{\RR^2}\varrho y\,\ud x\leqslant C\int_{\RR^2}(\ue^y-1)\,\ud x+2\int_{\{\varrho>1\}}\varrho\log\varrho\,\ud x,
$$
which gives \eqref{eq:entropy-weighted-R2}.
We now prove \eqref{eq:logarithmic-R2}. Let $p':=p/(p-1)$. Since $p'>1$, we have
$$
\bigl(\ue^{y/p'}-1\bigr)^{p'}\leqslant\ue^y-1,
$$
and therefore
$$
\bigl\|\ue^{y/p'}-1 \bigr\|_{L^{p'}_x}\leqslant C_p.
$$
Applying Jensen's inequality with respect to the probability measure $\varrho/\|\varrho\|_{L^1_x}\,\ud x$ and then H\"older's inequality, we obtain
\begin{align*}
\exp\left(\frac{1}{p'\|\varrho\|_{L^1_x}}\int_{\RR^2}\varrho \, y\,\ud x\right)
&\leqslant \frac{1}{\|\varrho\|_{L^1_x}}\int_{\RR^2}\varrho \, \ue^{y/p'}\,\ud x = 1+\frac{1}{\|\varrho\|_{L^1_x}}\int_{\RR^2}\varrho \, (\ue^{y/p'}-1)\,\ud x\\
&\leqslant 1+\frac{\|\varrho\|_{L^p_x}}{\|\varrho\|_{L^1_x}} \bigl\|\ue^{y/p'}-1\bigr\|_{L^{p'}_x} \leqslant 1+C_p\frac{\|\varrho\|_{L^p_x}}{\|\varrho\|_{L^1_x}}.
\end{align*}
Taking the logarithm of both sides and recalling the definition of $y$, we obtain
$$
\int_{\RR^2}\varrho|z|^2\,\ud x\leqslant\frac{p'}{4\pi}\|\varrho\|_{L^1_x}\log\left(1+C_p\frac{\|\varrho\|_{L^p_x}}{\|\varrho\|_{L^1_x}}\right)\|z\|_{H^1_x}^2,
$$
which proves \eqref{eq:logarithmic-R2}.
\ep

We next establish an additional integrability property of the spatial density by exploiting the regularizing effect of the Kolmogorov equation. For related estimates in the context of the Vlasov--Poisson--Fokker--Planck system, we refer to \cite{Bouchut1995,Castella1998}.

\begin{lemma}[Additional integrability of the spatial density]\label{lem:kolmogorov-rho}
Let $d=2$ and let $(f,u)$ be a weak solution of \eqref{VFPNS} in the sense of Definition~\ref{def:weak}, with initial data satisfying the assumptions of Theorem~\ref{thm:weak}. Then, for every $T>0$ and every $1<p<6/5$,
\begin{equation}\label{eq:kolmogorov-rho}
\|\rho\|_{L^2(0,T;L^p_x)}\leqslant C_{T,p},
\end{equation}
where $C_{T,p}$ depends only on $T$, $p$, $F$ and the initial data $(f_0,u_0)$.
\end{lemma}

\noindent \bp We write the kinetic equation as
\begin{equation}\label{eq:kolmogorov-source}
\pa_tf+v\cdot\na_xf-\Delta_vf=-\na_v\cdot B,\qquad B:=(u+\na_v\log F)f.
\end{equation}
By conservation of mass, the Cauchy--Schwarz inequality and Corollary~\ref{cor:absolute-entropy}, we have
$$
\int_0^T\|B(t)\|_{L^1_{x,v}}^2\,\ud t\leqslant M_f\int_0^T\!\!\int_{\RR^2\times\RR^2}|u+\na_v\log F|^2f\,\ud v \ud x \ud t\leqslant C_T.
$$
Let $S(t)$ denote the semigroup associated with the Kolmogorov equation
$$
\pa_tf+v\cdot\na_xf-\Delta_vf=0.
$$
By Duhamel's formula,
$$
f(t)=S(t)f_0-\int_0^t S(t-\tau)\na_v\cdot B(\tau)\,\ud\tau.
$$
Recall that, for every $\varphi\in L^1(\RR^2\times\RR^2)$,
\begin{equation}\label{eq:kolmogorov-marginal}
\int_{\RR^2}S(t)\varphi(x,v)\,\ud v=\int_{\RR^2\times\RR^2}\Gamma_t(x-y-tw)\varphi(y,w)\,\ud w \ud y,
\end{equation}
where
$$
\Gamma_t(x):=\frac{3}{4\pi t^3}\ue^{-\frac{3|x|^2}{4t^3}}.
$$
Indeed, taking the Fourier transform in $(x,v)$, we have
$$
\widehat{S(t)\varphi}(\xi,\eta)=\widehat \varphi(\xi,\eta+t\xi) \, \exp\left(-\int_0^t|\eta+\tau\xi|^2\,\ud\tau\right).
$$
Evaluating at $\eta=0$, we obtain
$$
\widehat{S(t)\varphi}(\xi,0)=\widehat\varphi(\xi,t\xi) \, \ue^{-\frac{t^3}{3}|\xi|^2},
$$
which gives \eqref{eq:kolmogorov-marginal} by Fourier inversion.

\noindent Integrating Duhamel's formula in $v$ and integrating by parts in $w$ in the second term, we obtain
\begin{align}\label{eq:rho-duhamel}
\rho(t,x)&=\int_{\RR^2\times\RR^2}\Gamma_t(x-y-tw)f_0(y,w)\,\ud w \ud y\nonumber\\
&\quad-\int_0^t\!\!\int_{\RR^2\times\RR^2}(t-\tau)\na_x\Gamma_{t-\tau}\bigl(x-y-(t-\tau)w\bigr)\cdot B(\tau,y,w)\,\ud w \ud y \ud\tau.
\end{align}
The above identities hold in the sense of distributions and can be justified by approximation, since $f_0\in L^1(\RR^2\times\RR^2)$ and $B\in L^2(0,T;L^1(\RR^2\times\RR^2))$.
Since
$$
\Gamma_t(x)=t^{-3}\Gamma_1(t^{-3/2}x),\qquad \na_x\Gamma_t(x)=t^{-9/2}(\na_x\Gamma_1)(t^{-3/2}x),
$$
a change of variables gives, for every $p\geqslant1$,
$$
\|\Gamma_t\|_{L^p_x}\leqslant C_p t^{-3(1-\frac1p)},\qquad t\|\na_x\Gamma_t\|_{L^p_x}\leqslant C_p t^{-\frac12-3(1-\frac1p)}.
$$
Consequently, applying Minkowski's inequality to \eqref{eq:rho-duhamel}, we obtain
$$
\|\rho(t)\|_{L^p_x}\leqslant C_p M_f t^{-3(1-\frac1p)}+C_p\int_0^t(t-\tau)^{-\frac12-3(1-\frac1p)}\|B(\tau)\|_{L^1_{x,v}}\,\ud\tau.
$$
Since $1<p<6/5$, we have
$$
3\left(1-\frac1p\right)<\frac12,
$$
and hence
$$
t^{-3(1-\frac1p)}\in L^2(0,T),\qquad t^{-\frac12-3(1-\frac1p)}\in L^1(0,T).
$$
Young's inequality for convolutions in time therefore gives
$$
\|\rho\|_{L^2(0,T;L^p_x)}\leqslant C_{T,p}\left(M_f+\|B\|_{L^2(0,T;L^1_{x,v})}\right)\leqslant C_{T,p}.
$$
This proves \eqref{eq:kolmogorov-rho}.
\ep

We now establish an additional regularity property of the fluid velocity. For the two-dimensional Vlasov--Navier--Stokes system without velocity diffusion, an $L^2_{\mathrm{loc}}(\RR_+;L^\infty_x)$ estimate on the fluid velocity was established in \cite[Lemma~3]{HanKwan-Miot-Moussa-Moyano-2d}. In our setting, the main difficulty comes from the term $\rho u$ in the fluid equation. Indeed, the integrability of $\rho$ given by Lemma~\ref{lem:kolmogorov-rho} does not suffice to obtain the desired estimate by a direct application of the classical estimates for the heat semigroup. Instead, we use a dyadic decomposition of the fluid equation and exploit the uniform integrability of the spatial entropy established in Lemma~\ref{lem:uniform-spatial-entropy}.

\begin{proposition}[Additional regularity of the fluid velocity]\label{prop:fluid-L2-Linfty}
Let $d=2$ and let $(f,u)$ be a weak solution of \eqref{VFPNS} in the sense of Definition~\ref{def:weak}, with initial data satisfying the assumptions of Theorem~\ref{thm:weak}. Then
\begin{equation}\label{eq:fluid-L2-Linfty}
u\in L^2_{\mathrm{loc}}\bigl(\RR_+;L^\infty(\RR^2)\bigr).
\end{equation}
\end{proposition}

\noindent \bp Fix $T>0$. Recall that the fluid equation reads
$$
\pa_tu-\Delta_xu+\na_xp=-u\cdot\na_xu+j_F-\rho u,\qquad j_F:=-\int_{\RR^2}(\na_v\log F)f\,\ud v.
$$
We denote by $\mathbb P$ the Leray projector onto divergence-free vector fields.
We briefly recall the notation and the classical estimates associated with the homogeneous Littlewood--Paley decomposition; see \cite[Chapter~2]{BCD}. Let $\chi$ be a smooth radial function, equal to one on $B_1$ and supported in $B_2$, and set
$$
\psi(\xi):=\chi(\xi/2)-\chi(\xi).
$$
For every $j\in\mathbb Z$, define
$$
\dot\Delta_j z:=\mathcal F^{-1}\left(\psi(2^{-j}\xi)\widehat z(\xi)\right),\qquad \dot S_j z:=\mathcal F^{-1}\left(\chi(2^{-j}\xi)\widehat z(\xi)\right),
$$
where $\mathcal F$ denotes the Fourier transform in the spatial variable. In particular, for every $z\in L^2(\RR^2)$ and $N\in\mathbb Z$, we have
$$
z=\sum_{j\in\mathbb Z}\dot\Delta_jz=\dot S_Nz+\sum_{j\geqslant N}\dot\Delta_jz\qquad\text{in }L^2(\RR^2),\qquad \sum_{j\in\mathbb Z}\|\dot\Delta_jz\|_{L^2_x}^2\simeq\|z\|_{L^2_x}^2.
$$
Recall also that, by Bernstein's inequalities, for every $1\leqslant p\leqslant q\leqslant\infty$,
$$
\|\dot\Delta_jz\|_{L^q_x}\lesssim2^{2j(\frac1p-\frac1q)}\|\dot\Delta_jz\|_{L^p_x},\qquad \|\dot S_jz\|_{L^q_x}\lesssim2^{2j(\frac1p-\frac1q)}\|z\|_{L^p_x}.
$$
Finally, there exist two constants $c,C>0$ such that, for every $t>0$ and $j\in\mathbb Z$,
\begin{equation}\label{eq:dyadic-heat-estimates}
\|\ue^{t\Delta_x}\dot\Delta_jz\|_{L^p_x}\leqslant C\ue^{-ct2^{2j}}\|\dot\Delta_jz\|_{L^p_x},\qquad 1\leqslant p\leqslant\infty.
\end{equation}
Since the symbol of the Leray projector is smooth away from the origin and homogeneous of degree zero, the same estimate holds with $\ue^{t\Delta_x}$ replaced by $\ue^{t\Delta_x}\mathbb P$.
\smallskip

\noindent {\bf Estimates for the linear, convective and kinetic terms.} We first show that
\begin{equation}\label{eq:fluid-free-part}
\left\|\ue^{t\Delta_x}u_0+\int_0^t\ue^{(t-\tau)\Delta_x}\mathbb P\bigl(j_F-u\cdot\na_xu\bigr)(\tau)\,\ud\tau\right\|_{L^2(0,T;L^\infty_x)}\leqslant C_T.
\end{equation}

\noindent $\bullet$ For the initial datum, Bernstein's inequalities and the classical estimates for the heat semigroup on dyadic blocks give
$$
\|\ue^{t\Delta_x}u_0\|_{L^\infty_x}\lesssim\sum_{j\in\mathbb Z}2^j\ue^{-ct2^{2j}}\|\dot\Delta_ju_0\|_{L^2_x}.
$$
Squaring and integrating in time, we obtain
\begin{align*}
\int_0^T\|\ue^{t\Delta_x}u_0\|_{L^\infty_x}^2\,\ud t
&\lesssim\sum_{j,k\in\mathbb Z}\frac{2^{j+k}}{2^{2j}+2^{2k}}\|\dot\Delta_ju_0\|_{L^2_x}\|\dot\Delta_ku_0\|_{L^2_x}\\
&\lesssim\sum_{j,k\in\mathbb Z}2^{-|j-k|}\|\dot\Delta_ju_0\|_{L^2_x}\|\dot\Delta_ku_0\|_{L^2_x}\\
&\lesssim\sum_{j\in\mathbb Z}\|\dot\Delta_ju_0\|_{L^2_x}^2\lesssim\|u_0\|_{L^2_x}^2,
\end{align*}
where we used Young's inequality for sequences.

\noindent $\bullet$ For the convection term, the two-dimensional interpolation inequality and the energy estimates give
$$
\int_0^T\|u(t)\|_{L^4_x}^4\,\ud t\lesssim\sup_{0<t<T}\|u(t)\|_{L^2_x}^2\int_0^T\|\na_xu(t)\|_{L^2_x}^2\,\ud t\leqslant C_T.
$$
Consequently,
$$
\|u\cdot\na_xu\|_{L^{4/3}(0,T;L^{4/3}_x)}\leqslant\|u\|_{L^4(0,T;L^4_x)}\|\na_xu\|_{L^2(0,T;L^2_x)}\leqslant C_T.
$$
Using the estimates for the heat semigroup and the boundedness of $\mathbb P$ on $L^{4/3}(\RR^2)$, we have
$$
\left\|\int_0^t\ue^{(t-\tau)\Delta_x}\mathbb P(u\cdot\na_xu)(\tau)\,\ud\tau\right\|_{L^\infty_x}\lesssim\int_0^t(t-\tau)^{-3/4}\|u\cdot\na_xu(\tau)\|_{L^{4/3}_x}\,\ud\tau.
$$ 
Extending $\|u\cdot\na_xu\|_{L^{4/3}_x}$ by zero outside $(0,T)$ and using the Hardy--Littlewood--Sobolev inequality in dimension one, with $\frac12=\frac34-\frac14$, we obtain
$$
\left\|\int_0^t\ue^{(t-\tau)\Delta_x}\mathbb P(u\cdot\na_xu)(\tau)\,\ud\tau\right\|_{L^2(0,T;L^\infty_x)}\lesssim\|u\cdot\na_xu\|_{L^{4/3}(0,T;L^{4/3}_x)}\leqslant C_T.
$$

\noindent $\bullet$ It remains to estimate the contribution of $j_F$. Fix $1<p<6/5$ and set $p_\star:=2p/(p+1)>1$. By the Cauchy--Schwarz inequality in $v$, H\"older's inequality in $x$ and Property~\ref{A4},
\begin{align*}
\|j_F(t)\|_{L^{p_\star}_x}^2
&\leqslant\|\rho(t)\|_{L^p_x}\int_{\RR^2\times\RR^2}|\na_v\log F|^2 f(t)\,\ud v \ud x\\
&\leqslant C_F\|\rho(t)\|_{L^p_x}\bigl(M_f+W(t)\bigr)\leqslant C_T\|\rho(t)\|_{L^p_x}.
\end{align*}
It follows from Lemma~\ref{lem:kolmogorov-rho} that
$$
\|j_F\|_{L^4(0,T;L^{p_\star}_x)}\leqslant C_T.
$$
Since $p_\star>1$, we have $t^{-1/p_\star}\in L^1(0,T)$. Thus, using
$$
\left\|\int_0^t\ue^{(t-\tau)\Delta_x}\mathbb Pj_F(\tau)\,\ud\tau\right\|_{L^\infty_x}\lesssim\int_0^t(t-\tau)^{-1/p_\star}\|j_F(\tau)\|_{L^{p_\star}_x}\,\ud\tau,
$$
Young's inequality for convolutions in time gives
$$
\left\|\int_0^t\ue^{(t-\tau)\Delta_x}\mathbb Pj_F(\tau)\,\ud\tau\right\|_{L^2(0,T;L^\infty_x)}\leqslant C_T\|j_F\|_{L^2(0,T;L^{p_\star}_x)}\leqslant C_T.
$$
This proves \eqref{eq:fluid-free-part}.

\medskip
\noindent {\bf Estimate of the high frequencies of the term $\rho u$.} For $z\in L^2(0,T;L^\infty(\RR^2))$, set
$$
\mathcal T_\rho z(t):=\int_0^t\ue^{(t-\tau)\Delta_x}\mathbb P(\rho z)(\tau)\,\ud\tau.
$$
We claim that, for every integer $N\geqslant1$,
\begin{align}\label{eq:high-frequency-rho}
\left\|\sum_{j\geqslant N}\dot\Delta_j\mathcal T_\rho z\right\|_{L^2(0,T;L^\infty_x)} \leqslant C\left(2^{-N}+\sup_{0<t<T}\int_{\{\rho(t)>2^N\}}\rho(t)\log\rho(t)\,\ud x\right)\|z\|_{L^2(0,T;L^\infty_x)},
\end{align}
where $C$ is independent of $N$, $T$, $\rho$ and $z$. Indeed, for every $j\geqslant N$, we decompose the spatial density as
$$
\rho=\rho\mathbf1_{\{\rho\leqslant2^j\}}+\rho\mathbf1_{\{\rho>2^j\}}.
$$
By Bernstein's inequalities and \eqref{eq:dyadic-heat-estimates}, for every $t>0$ and $j\in\mathbb Z$,
$$
\|\dot\Delta_j\ue^{t\Delta_x}\mathbb P\varphi\|_{L^\infty_x}\leqslant C\ue^{-ct2^{2j}}\|\varphi\|_{L^\infty_x},\qquad \|\dot\Delta_j\ue^{t\Delta_x}\mathbb P\varphi\|_{L^\infty_x}\leqslant C2^{2j}\ue^{-ct2^{2j}}\|\varphi\|_{L^1_x}.
$$
Applying the first estimate to $\rho\mathbf1_{\{\rho\leqslant2^j\}}z$ and the second one to $\rho\mathbf1_{\{\rho>2^j\}}z$, we obtain
\begin{align*}
\|\dot\Delta_j\mathcal T_\rho z(t)\|_{L^\infty_x}
&\leqslant C\int_0^t\ue^{-c2^{2j}(t-\tau)}\left(2^j+2^{2j}\int_{\{\rho(\tau)>2^j\}}\rho(\tau)\,\ud x\right)\|z(\tau)\|_{L^\infty_x}\,\ud\tau\\
&=C\int_0^t2^{2j}\ue^{-c2^{2j}(t-\tau)}\left(2^{-j}+\int_{\{\rho(\tau)>2^j\}}\rho(\tau)\,\ud x\right)\|z(\tau)\|_{L^\infty_x}\,\ud\tau.
\end{align*}
To sum over $j$, we use a duality argument similar to that employed in the proof of \cite[Proposition~3.1]{Arsenio-Gallagher-2020}. Let $\varphi\in L^2(0,T)$ be nonnegative and extend it by zero outside $(0,T)$. Recall that the Hardy--Littlewood maximal function of $\varphi$ is defined by
$$
\mathcal M\varphi(\tau):=\sup_{r>0}\frac1{2r}\int_{\tau-r}^{\tau+r}|\varphi(t)|\,\ud t.
$$
By the Hardy--Littlewood maximal theorem, see \cite[Chapter~I, Theorem~1]{Stein1970}, we have
\begin{equation}\label{eq:Hardy-Littlewood-maximal}
\|\mathcal M\varphi\|_{L^2(\RR)}\leqslant C\|\varphi\|_{L^2(\RR)}=C\|\varphi\|_{L^2(0,T)}.
\end{equation}
We claim that, uniformly in $j\in\mathbb Z$,
$$
\int_\tau^T2^{2j}\ue^{-c2^{2j}(t-\tau)}\varphi(t)\,\ud t\leqslant C\mathcal M\varphi(\tau).
$$
Indeed, for every $r>0$,
$$
\int_0^r\varphi(\tau+s)\,\ud s\leqslant2r\mathcal M\varphi(\tau).
$$
Hence, integrating by parts, we obtain
\begin{align*}
\int_\tau^T2^{2j}\ue^{-c2^{2j}(t-\tau)}\varphi(t)\,\ud t
&=c2^{4j}\int_0^\infty\ue^{-c2^{2j}r}\left(\int_0^r\varphi(\tau+s)\,\ud s\right)\ud r\\
&\leqslant2c2^{4j}\mathcal M\varphi(\tau)\int_0^\infty r\ue^{-c2^{2j}r}\,\ud r \leqslant C\mathcal M\varphi(\tau).
\end{align*}
Consequently, by Fubini's theorem,
\begin{align*}
\int_0^T\varphi(t)\sum_{j\geqslant N}\|\dot\Delta_j\mathcal T_\rho z(t)\|_{L^\infty_x}\,\ud t \leqslant C\int_0^T\|z(\tau)\|_{L^\infty_x}\mathcal M\varphi(\tau)\sum_{j\geqslant N}\left(2^{-j}+\int_{\{\rho(\tau)>2^j\}}\rho(\tau)\,\ud x\right)\ud\tau.
\end{align*}
On the other hand, for every $N\geqslant1$,
\begin{align*}
\sum_{j\geqslant N}\int_{\{\rho(\tau)>2^j\}}\rho(\tau)\,\ud x =\int_{\RR^2}\rho(\tau)\sum_{j\geqslant N}\mathbf1_{\{\rho(\tau)>2^j\}}\,\ud x \leqslant\frac1{\log2}\int_{\{\rho(\tau)>2^N\}}\rho(\tau)\log\rho(\tau)\,\ud x.
\end{align*}
Combining the preceding estimates with \eqref{eq:Hardy-Littlewood-maximal} and using the Cauchy--Schwarz inequality in time, we deduce that
\begin{align*}
\int_0^T\varphi(t)\sum_{j\geqslant N}\|\dot\Delta_j\mathcal T_\rho z(t)\|_{L^\infty_x}\,\ud t \leqslant C\left(2^{-N}+\sup_{0<t<T}\int_{\{\rho(t)>2^N\}}\rho(t)\log\rho(t)\,\ud x\right)\|z\|_{L^2(0,T;L^\infty_x)}\|\varphi\|_{L^2(0,T)}.
\end{align*}
Estimate \eqref{eq:high-frequency-rho} follows by duality.

\medskip
\noindent {\bf Closure of the estimates.} To justify the use of \eqref{eq:high-frequency-rho} without assuming a priori that $u\in L^2(0,T;L^\infty_x)$, we introduce, for $M>1$,
$$
\rho_M:=\min\{\rho,M\},
$$
and consider the auxiliary system
\begin{equation}\label{eq:auxiliary-fluid}
\left\{
\begin{array}{rcl}
\pa_tu_M-\Delta_xu_M+\na_xp_M+\rho_Mu_M&=&-u\cdot\na_xu+j_F,\\
\na_x\cdot u_M&=&0,\\
u_M(0)&=&u_0.
\end{array}
\right.
\end{equation}
Since $\rho_M$ is nonnegative and bounded, the classical theory for the linear Stokes equation gives a unique solution
$$
u_M\in C\bigl([0,T];L^2_\sigma(\RR^2)\bigr)\cap L^2\bigl(0,T;H^1_\sigma(\RR^2)\bigr).
$$
Indeed, since $u\in L^4(0,T;L^4_x)$ and $j_F\in L^2(0,T;L^{p_\star}_x)$ with $p_\star>1$, we have
$$
u\cdot\na_xu=\na_x\cdot(u\otimes u)\in L^2\bigl(0,T;H^{-1}_x\bigr),\qquad j_F\in L^2\bigl(0,T;H^{-1}_x\bigr).
$$
Taking the scalar product of \eqref{eq:auxiliary-fluid} with $u_M$, Young's inequality gives
\begin{align*}
\frac12\frac{\ud}{\ud t}\|u_M\|_{L^2_x}^2+\|\na_xu_M\|_{L^2_x}^2+\int_{\RR^2}\rho_M|u_M|^2\,\ud x
&\leqslant\|u\|_{L^4_x}^2\|\na_xu_M\|_{L^2_x}+\|j_F\|_{H^{-1}_x}\|u_M\|_{H^1_x}\\
&\leqslant\frac12\|\na_xu_M\|_{L^2_x}^2+C\|u_M\|_{L^2_x}^2+C\|u\|_{L^4_x}^4+C\|j_F\|_{H^{-1}_x}^2.
\end{align*}
Hence, by Gr\"onwall's inequality,
\begin{equation}\label{eq:auxiliary-energy}
\sup_{0<t<T}\|u_M(t)\|_{L^2_x}^2+\int_0^T\|\na_xu_M(t)\|_{L^2_x}^2\,\ud t+\int_0^T\!\!\int_{\RR^2}\rho_M|u_M|^2\,\ud x \ud t\leqslant C_T,
\end{equation}
uniformly in $M$. For fixed $M$, we have $\rho_Mu_M\in L^\infty(0,T;L^2_x)$. Therefore, by \eqref{eq:fluid-free-part} and the estimate
$$
\left\|\int_0^t\ue^{(t-\tau)\Delta_x}\mathbb P(\rho_Mu_M)(\tau)\,\ud\tau\right\|_{L^\infty_x}\lesssim\int_0^t(t-\tau)^{-1/2}\|\rho_Mu_M(\tau)\|_{L^2_x}\,\ud\tau,
$$
we obtain $u_M\in L^2(0,T;L^\infty_x)$. We now establish a bound independent of $M$. By Bernstein's inequalities and \eqref{eq:auxiliary-energy}, the low frequencies satisfy
$$
\|\dot S_Nu_M\|_{L^2(0,T;L^\infty_x)}\lesssim2^N\sqrt T\|u_M\|_{L^\infty(0,T;L^2_x)}\leqslant C_T2^N.
$$
For the high frequencies, Duhamel's formula gives
$$
u_M(t)=\ue^{t\Delta_x}u_0+\int_0^t\ue^{(t-\tau)\Delta_x}\mathbb P\bigl(j_F-u\cdot\na_xu\bigr)(\tau)\,\ud\tau-\mathcal T_{\rho_M}u_M(t).
$$
Since $\dot S_N$ is uniformly bounded on $L^\infty_x$, independently of $N$, the same holds for $\mathrm{Id}-\dot S_N$. Applying this last operator to the above identity and using $0\leqslant\rho_M\leqslant\rho$, we deduce from \eqref{eq:fluid-free-part} and \eqref{eq:high-frequency-rho} that
\begin{align*}
\|u_M\|_{L^2(0,T;L^\infty_x)} \leqslant C_T(1+2^N) +C\left(2^{-N}+\sup_{0<t<T}\int_{\{\rho(t)>2^N\}}\rho(t)\log\rho(t)\,\ud x\right)\|u_M\|_{L^2(0,T;L^\infty_x)}.
\end{align*}
By Lemma~\ref{lem:uniform-spatial-entropy}, we may choose $N$ sufficiently large, independently of $M$, so that
$$
C\left(2^{-N}+\sup_{0<t<T}\int_{\{\rho(t)>2^N\}}\rho(t)\log\rho(t)\,\ud x\right)\leqslant\frac12.
$$
Consequently,
\begin{equation}\label{eq:uniform-auxiliary-Linfty}
\sup_{M>1}\|u_M\|_{L^2(0,T;L^\infty_x)}<\infty.
\end{equation}
It remains to identify the limit of $u_M$. To this end, set $w_M:=u_M-u$. Subtracting the fluid equation from \eqref{eq:auxiliary-fluid}, we obtain
$$
\pa_tw_M-\Delta_xw_M+\na_x(p_M-p)+\rho w_M=(\rho-\rho_M)u_M,\qquad \na_x\cdot w_M=0,\qquad w_M(0)=0.
$$
By \eqref{eq:entropy-weighted-R2} and Corollary~\ref{cor:absolute-entropy}, for almost every $t\in(0,T)$ and every $z\in H^1(\RR^2)$, we have
\begin{equation}\label{eq:rho-H1-weighted}
\int_{\RR^2}\rho(t)|z|^2\,\ud x\leqslant C_T\|z\|_{H^1_x}^2.
\end{equation}
Consequently, by the Cauchy--Schwarz inequality, multiplication by $\rho$ defines a bounded operator from $H^1_x$ into $H^{-1}_x$, uniformly in time.

\noindent Taking the scalar product of the equation for $w_M$ with $w_M$ and using Young's inequality, we obtain
\begin{align*}
\frac12\frac{\ud}{\ud t}\|w_M\|_{L^2_x}^2+\|\na_xw_M\|_{L^2_x}^2+\int_{\RR^2}\rho|w_M|^2\,\ud x
&=\int_{\RR^2}(\rho-\rho_M)u_M\cdot w_M\,\ud x\\
&\leqslant\frac12\int_{\RR^2}\rho|w_M|^2\,\ud x+\frac12\|u_M\|_{L^\infty_x}^2\int_{\{\rho>M\}}\rho\,\ud x.
\end{align*}
By Corollary~\ref{cor:absolute-entropy},
$$
\sup_{0<t<T}\int_{\{\rho(t)>M\}}\rho(t)\,\ud x\leqslant\frac1{\log M}\sup_{0<t<T}\int_{\{\rho(t)>M\}}\rho(t)\log\rho(t)\,\ud x\leqslant\frac{C_T}{\log M}.
$$
Integrating in time and using \eqref{eq:uniform-auxiliary-Linfty}, we conclude that
$$
\sup_{0<t<T}\|u_M(t)-u(t)\|_{L^2_x}^2\leqslant\frac{C_T}{\log M}\|u_M\|_{L^2(0,T;L^\infty_x)}^2\longrightarrow0\qquad\text{as }M\to\infty.
$$
Thus, up to a subsequence, $u_M\to u$ almost everywhere on $(0,T)\times\RR^2$. Estimate \eqref{eq:fluid-L2-Linfty} follows from \eqref{eq:uniform-auxiliary-Linfty} and Fatou's lemma.
\ep

\noindent {\it Proof of Theorem~\ref{thm:weak-uniqueness}.} Let $(f_1,u_1)$ and $(f_2,u_2)$ be two weak solutions in the sense of Definition~\ref{def:weak}, with the same initial data $(f_0,u_0)$ satisfying the assumptions of Theorem~\ref{thm:weak}. Fix $T>0$. We combine the kinetic entropy comparison of \cite[Subsection~5.2]{DH26} with an energy estimate for the difference of the fluid velocities. The additional integrability of the spatial densities and the fluid velocities established above will allow us to control the coupling terms and conclude by Osgood's lemma.

\paragraph{Preliminary estimates.}
Fix $1<p<6/5$. By Lemma~\ref{lem:kolmogorov-rho} and Proposition~\ref{prop:fluid-L2-Linfty}, both solutions satisfy
\begin{equation}\label{eq:rho-uniqueness}
\rho_i\in L^2 \bigl(0,T;L^p(\RR^2)\bigr),\qquad u_i\in L^2\bigl(0,T;L^\infty(\RR^2)\bigr),\qquad i=1,2.
\end{equation}
Moreover, by \eqref{eq:rho-H1-weighted}, for almost every $t\in(0,T)$ and every $z\in H^1(\RR^2)$, we have
$$
\int_{\RR^2}\rho_i(t)|z|^2\,\ud x\leqslant C_T\|z\|_{H^1_x}^2,\qquad i=1,2.
$$
On the other hand, Property~\ref{A4} and Corollary~\ref{cor:absolute-entropy} give
\begin{equation}\label{eq:qf-uniqueness}
\sup_{0<t<T}\int_{\RR^2\times\RR^2}|\na_v\log F|^2f_i(t)\,\ud v \ud x\leqslant C_F\sup_{0<t<T}\int_{\RR^2\times\RR^2} \bigl(1+|\log F| \bigr)f_i(t)\,\ud v \ud x \leqslant C_T.
\end{equation}

\paragraph{The entropy comparison inequality.}
Set $h(s):=s\log s-s$ for $s>0$ and $h(0):=0$. As in \cite{DH26}, define
\begin{equation}\label{eq:semimetric-whole}
\mathcal G(f_1,f_2):=\int_{\RR^2\times\RR^2}\left[h(f_1)+h(f_2)-2h\left(\frac{f_1+f_2}{2}\right)\right] \ud v \ud x .
\end{equation}
The functional $\mathcal G$ is nonnegative and finite for every pair of nonnegative functions $f_1,f_2\in L^1(\RR^2\times\RR^2)$. Indeed, we have the pointwise inequality
\begin{equation}\label{eq:semimetric-upper-whole}
0\leqslant h(a)+h(b)-2h\left(\frac{a+b}{2}\right)\leqslant(\log2)|a-b|,\qquad a,b\geqslant0.
\end{equation}
The lower bound follows from convexity. For the upper bound, assume without loss of generality that $a\geqslant b$. Then
$$
h(a)+h(b)-2h\left(\frac{a+b}{2}\right)=\int_b^a\log\left(\frac{2s}{s+b}\right) \ud s\leqslant(a-b)\log2 .
$$
Moreover, the pointwise inequality used in \cite[Lemma~5.9]{DH26} gives
\begin{equation}\label{eq:semimetric-Hellinger-whole}
(\log2)\int_{\RR^2\times\RR^2}\bigl|\sqrt{f_1}-\sqrt{f_2}\bigr|^2\,\ud v \ud x\leqslant\mathcal G(f_1,f_2).
\end{equation}
Write
$$
w:=u_2-u_1,\qquad \widetilde u:=\frac{u_1+u_2}{2},\qquad \widetilde f:=\frac{f_1+f_2}{2},
$$
and set
$$
\mathbf Y(t):=\mathcal G(f_1(t),f_2(t))+\|w(t)\|_{L^2_x}^2 .
$$
We first justify the entropy calculation for $f_1$, $f_2$ and $\widetilde f$. With
$$
G_i:=(u_i+\na_v\log F)f_i-\na_vf_i,\qquad \widetilde G:=\frac{G_1+G_2}{2},
$$
the free entropy--energy inequality \eqref{eq:weak-energy} and the bounds \eqref{additional bounds on f,u} give
$$
\int_0^T\!\!\int_{\RR^2\times\RR^2}\left(\frac{|G_i|^2}{f_i}+\frac{|\na_vf_i|^2}{f_i}\right) \ud v \ud x \ud t<\infty,\qquad i=1,2 .
$$
By convexity of $(s,\xi)\mapsto|\xi|^2/s$, the same bounds hold for $(\widetilde f,\widetilde G)$. Hence the chain rule of \cite[Proposition~5.7]{DH26} applies locally to all three equations.
To integrate the resulting identities over $\RR^2\times\RR^2$, we insert $\chi_R(x)\chi_K(v)$ and first keep the entropy truncation and $K$ fixed. The truncated entropy vanishes at zero and has bounded derivative, so its absolute value is bounded by a constant times the density. Since $|v|\leqslant2K$ on the support of $\chi_K(v)$, the spatial transport error is bounded by
$$
\frac{CK}{R}\int_0^T\!\!\int_{\RR^2\times\RR^2} \bigl(f_1+f_2\bigr)\,\ud v \ud x \ud t .
$$
Letting $R\to\infty$ removes the spatial cutoff. The remaining velocity cutoff error is bounded by
$$
\frac{C}{K}\int_0^T\!\!\int_{\RR^2\times\RR^2}\bigl(|G_1|+|G_2|\bigr)\,\ud v \ud x \ud t ,
$$
which tends to zero as $K\to\infty$ by Cauchy--Schwarz and the mass and dissipation bounds. Here $C$ may depend on the fixed entropy truncation. The truncation is then removed as in the proof of \cite[Theorem~5.4]{DH26}.
In the equation for $\widetilde f$, the flux satisfies
$$
\widetilde G=(\widetilde u+\na_v\log F)\widetilde f-\na_v\widetilde f+\frac14w(f_2-f_1).
$$
Combining the entropy identities for $f_1$, $f_2$ and $\widetilde f$ cancels the terms containing the common drift $\na_v\log F$. The calculation in \cite[Lemma~5.9]{DH26} then gives, for almost every $0<\tau<t<T$,
$$
\mathcal G(f_1(t),f_2(t))-\mathcal G(f_1(\tau),f_2(\tau))\leqslant\frac18\int_\tau^t\!\!\int_{\RR^2}(\rho_1+\rho_2)|w|^2\,\ud x \ud s .
$$
We next test the difference of the fluid equations by $w$. This test is justified by the two-dimensional energy bounds. Indeed, $u_i\in L^4(0,T;L^4_x)$, and for every $z\in H^1(\RR^2)$,
$$
\left|\int_{\RR^2\times\RR^2}(u_i+\na_v\log F)\cdot z\,f_i\,\ud v \ud x\right| \leqslant\left(\int_{\RR^2\times\RR^2}|u_i+\na_v\log F|^2f_i\,\ud v \ud x\right)^{1/2} \left(\int_{\RR^2}\rho_i|z|^2\,\ud x\right)^{1/2}.
$$
By \eqref{additional bounds on f,u} and \eqref{eq:rho-H1-weighted}, the fluid force belongs to $L^2(0,T;H^{-1}_x)$. Using $\na_x\cdot\widetilde u=0$ and
$$
\rho_2u_2-\rho_1u_1=\frac12(\rho_1+\rho_2)w+(\rho_2-\rho_1)\widetilde u,
$$
we obtain
$$
\frac12\frac{\ud}{\ud t}\|w\|_{L^2_x}^2+\|\na_xw\|_{L^2_x}^2+\frac12\int_{\RR^2}(\rho_1+\rho_2)|w|^2\,\ud x=-S_1+S_2+S_3,
$$
where
$$
\begin{aligned}
S_1&:=\int_{\RR^2}\bigl((w\cdot\na_x)\widetilde u\bigr)\cdot w\,\ud x,\\
S_2&:=\int_{\RR^2\times\RR^2}(\na_v\log F)\cdot w(f_1-f_2)\,\ud v \ud x,\\
S_3&:=\int_{\RR^2\times\RR^2}\widetilde u\cdot w(f_1-f_2)\,\ud v \ud x .
\end{aligned} 
$$
If $M_f=0$, both kinetic densities vanish and the result follows from uniqueness for the two-dimensional Navier--Stokes equations. Assume now that $M_f>0$. By Proposition~\ref{prop:weak-modified-energy}, the upper limit of $\mathcal Y_a$ at $t=0$ is at most $\mathcal Y_a(0)$ for each solution. In \eqref{eq:Y-controls}, the fluid energy, the entropy relative to $M_f\mathsf F\!_a$ and the two moments are separately lower semicontinuous at the initial time. Hence the fluid norm and the relative entropy converge to their initial values. Applying the strict convexity argument of \cite[Lemma~5.6]{DH26} with the finite reference measure $M_f\mathsf F\!_a\,\ud v \ud x$, we obtain
$$
f_i(t)\longrightarrow f_0\quad\text{in }L^1(\RR^2\times\RR^2),\qquad u_i(t)\longrightarrow u_0\quad\text{in }L^2_x
$$
as $t\to0^+$ outside a null set. Consequently, by \eqref{eq:semimetric-upper-whole},
$$
0\leqslant\mathcal G(f_1(t),f_2(t))\leqslant(\log2)\|f_1(t)-f_2(t)\|_{L^1(\RR^2\times\RR^2)}\longrightarrow0.
$$
It follows that $\mathbf Y(t)\to 0$ along the same times. Adding the kinetic inequality to twice the integrated fluid identity and letting $\tau\to0^+$ gives, for almost every $t\in(0,T)$,
\begin{equation}\label{eq:semimetric-inequality-whole}
\mathbf Y(t)+2\int_0^t\|\na_xw\|_{L^2_x}^2\,\ud s+\frac78\int_0^t\!\!\int_{\RR^2}(\rho_1+\rho_2)|w|^2\,\ud x \ud s\leqslant2\int_0^t\bigl(|S_1|+|S_2|+|S_3|\bigr)\,\ud s .
\end{equation}

\paragraph{Estimates of the coupling terms.}
For $S_1$, the two-dimensional interpolation inequality and Young's inequality give, for every $\delta>0$,
\begin{equation}\label{eq:S1-whole}
|S_1|\leqslant\|\na_x\widetilde u\|_{L^2_x}\|w\|_{L^4_x}^2\leqslant \delta \|\na_xw\|_{L^2_x}^2+C_\delta\|\na_x\widetilde u\|_{L^2_x}^2\|w\|_{L^2_x}^2 .
\end{equation}
For $S_2$, we write
$$
f_1-f_2= \bigl(\sqrt{f_1}-\sqrt{f_2}\bigr)\bigl(\sqrt{f_1}+\sqrt{f_2}\bigr)
$$
and set
$$
H(t,x):=\int_{\RR^2}\bigl|\sqrt{f_1(t,x,v)}-\sqrt{f_2(t,x,v)}\bigr|^2\,\ud v.
$$
By the preceding entropy comparison estimate, we have
$$
\|H(t)\|_{L^1_x}\leqslant\frac1{\log2}\mathcal G(f_1(t),f_2(t))\leqslant\frac1{\log2}\mathcal Y(t).
$$
Moreover, since $0\leqslant H\leqslant\rho_1+\rho_2$, estimate \eqref{eq:rho-uniqueness} gives
$$
\|H(t)\|_{L^p_x}\leqslant\|\rho_1(t)+\rho_2(t)\|_{L^p_x},\qquad H\in L^2 \bigl(0,T;L^p(\RR^2)\bigr).
$$
By the Cauchy--Schwarz inequality and \eqref{eq:qf-uniqueness}, we obtain
$$
|S_2| \leqslant\left(2\int_{\RR^2\times\RR^2}|\na_v\log F|^2(f_1+f_2)\,\ud v \ud x\right)^{1/2}\left(\int_{\RR^2}H|w|^2\,\ud x\right)^{1/2} \leqslant C_T\left(\int_{\RR^2}H|w|^2\,\ud x\right)^{1/2}.
$$
Applying \eqref{eq:logarithmic-R2} with $\varrho=H$ and $z=w$, we deduce that
$$
|S_2|^2 \leqslant C_T\|H\|_{L^1_x}\left(1+\log\left(1+\frac{\|\rho_1+\rho_2\|_{L^p_x}}{\|H\|_{L^1_x}}\right)\right)\|w\|_{H^1_x}^2.
$$
For every $A>0$, the function
$$
r\longmapsto r\left(1+\log\left(1+\frac{A}{r}\right)\right)
$$
is nondecreasing on $(0,\infty)$ and extends continuously to zero. Consequently,
$$
|S_2|^2\leqslant C_T\mathcal Y\left(1+\log\left(1+\frac{\|\rho_1+\rho_2\|_{L^p_x}}{\mathcal Y}\right)\right)\|w\|_{H^1_x}^2.
$$
Using the elementary inequality
$$
1+\frac{A}{r}\leqslant(1+A)\left(1+\frac1r\right),\qquad A\geqslant0,\quad r>0,
$$
and setting
$$
\omega(r):=r\left(1+\log\left(1+\frac1r\right)\right),\qquad r>0,\qquad\omega(0):=0,
$$
we obtain
$$
|S_2|^2\leqslant C_T\left(1+\log\bigl(1+\|\rho_1+\rho_2\|_{L^p_x}\bigr)\right)\omega(\mathcal Y)\|w\|_{H^1_x}^2.
$$
Finally, by Young's inequality and the fact that $\|w\|_{L^2_x}^2\leqslant\mathcal Y\leqslant\omega(\mathcal Y)$, we conclude that, for every $\delta>0$,
\begin{equation}\label{eq:S2-uniqueness}
|S_2|\leqslant\delta\|\na_xw\|_{L^2_x}^2+C_{\delta,T}\left(1+\log\bigl(1+\|\rho_1+\rho_2\|_{L^p_x}\bigr)\right)\omega(\mathcal Y).
\end{equation}
For $S_3$, we use the additional regularity of the fluid velocities given by Proposition~\ref{prop:fluid-L2-Linfty}. Indeed, using the same factorization as above and the Cauchy--Schwarz inequality, we obtain
\begin{align*}
|S_3|&\leqslant\|\tilde u\|_{L^\infty_x}\int_{\RR^2\times\RR^2}|w|\bigl|\sqrt{f_1}-\sqrt{f_2}\bigr|\bigl(\sqrt{f_1}+\sqrt{f_2}\bigr)\,\ud v \ud x\\
&\leqslant\sqrt2\|\tilde u\|_{L^\infty_x}\|H\|_{L^1_x}^{1/2}\left(\int_{\RR^2}(\rho_1+\rho_2)|w|^2\,\ud x\right)^{1/2}\\
&\leqslant C\|\tilde u\|_{L^\infty_x}\mathcal Y^{1/2}\left(\int_{\RR^2}(\rho_1+\rho_2)|w|^2\,\ud x\right)^{1/2}.
\end{align*}
Hence, by Young's inequality,
\begin{equation}\label{eq:S3-uniqueness}
|S_3|\leqslant\frac14\int_{\RR^2}(\rho_1+\rho_2)|w|^2\,\ud x+C\|\tilde u\|_{L^\infty_x}^2\mathcal Y.
\end{equation}

\noindent {\bf Closure of the estimates.} Choosing $\delta=1/4$ in the estimates \eqref{eq:S1-whole} and \eqref{eq:S2-uniqueness} and inserting the preceding inequalities into the coupled entropy--energy estimate, we obtain, for almost every $t\in(0,T)$,
\begin{align*}
&\mathcal Y(t)+\int_0^t\|\na_xw(\tau)\|_{L^2_x}^2\,\ud\tau+\frac38\int_0^t\!\!\int_{\RR^2}(\rho_1+\rho_2)|w|^2\,\ud x \ud\tau\\
&\quad\leqslant C_T\int_0^t\left(1+\|\na_x\tilde u(\tau)\|_{L^2_x}^2+\|\tilde u(\tau)\|_{L^\infty_x}^2+\log\bigl(1+\|\rho_1(\tau)+\rho_2(\tau)\|_{L^p_x}\bigr)\right)\omega(\mathcal Y(\tau))\,\ud\tau,
\end{align*}
where we used $\mathcal Y\leqslant\omega(\mathcal Y)$. Notice that, by the energy estimates and \eqref{eq:rho-uniqueness},
$$
1+\|\na_x\tilde u\|_{L^2_x}^2+\|\tilde u\|_{L^\infty_x}^2+\log\bigl(1+\|\rho_1+\rho_2\|_{L^p_x}\bigr)\in L^1(0,T).
$$
Moreover,
$$
\int_0^1\frac{\ud r}{\omega(r)}=\int_0^1\frac{\ud r}{r\left(1+\log\left(1+\frac1r\right)\right)}=\infty.
$$
Since $\omega$ is continuous and nondecreasing on $[0,\infty)$, Osgood's lemma yields $\mathcal Y=0$  on $(0,T)$. Consequently, $u_1=u_2$ and $f_1=f_2$. Since $T>0$ is arbitrary, this completes the proof of Theorem~\ref{thm:weak-uniqueness}.
\ep

\begin{remark}{\bf (Comparison with the periodic setting)}\label{rem:periodic-weak-uniqueness}
The above argument also allows us to remove the additional logarithmic integrability assumption on the velocity-weighted density in \cite[Theorem~5.4]{DH26}. Indeed, the estimates of Lemma~\ref{lem:logarithmic-R2} remain valid on $\TT^2$ by the periodic Trudinger--Moser inequality. Moreover, under the assumptions of the periodic weak existence theorem with $p>1$, we already have
$$
\rho_i\in L^\infty \bigl(0,T;L^p(\TT^2) \bigr),\qquad i=1,2.
$$
Thus the estimate of $S_2$ follows directly from the logarithmic inequality. For $S_3$, H\"older's inequality and the Sobolev embeddings in dimension two give
$$
\int_{\TT^2}\rho_i|z|^4\,\ud x\leqslant\|\rho_i\|_{L^p_x}\|z\|_{L^{4p'}_x}^4\leqslant C_T\|z\|_{H^1_x}^4,\qquad p'=\frac{p}{p-1}.
$$
Consequently,
$$
|S_3|\leqslant C_T\mathcal G(f_1,f_2)^{1/2}\|\tilde u\|_{H^1_x}\|w\|_{H^1_x}\leqslant\delta\|\na_xw\|_{L^2_x}^2+C_{\delta,T}\left(1+\|\tilde u\|_{H^1_x}^2\right)\mathcal Y.
$$
The conclusion then follows by the same argument, without using Lemma~\ref{lem:kolmogorov-rho} or Proposition~\ref{prop:fluid-L2-Linfty}.
\end{remark}

\section{Strong solutions} \label{Sec:strong sol}

This section is devoted to the study of strong solutions to the generalized VFP--NS system \eqref{VFPNS}. Our aim is to prove Theorems~\ref{thm:strong} and~\ref{thm:GWP}. We first establish local well-posedness in arbitrary dimension $d\geqslant2$ in Subsection~\ref{subsec:local}. In dimension two, we show in Subsection~\ref{Subsec:2d GWP} that these solutions are global in time, without any smallness assumption on the initial data $(f_0,u_0)$. Finally, Subsection~\ref{Subsec:GWP small data} is devoted to the global stability of the spatially homogeneous equilibrium $(F,0)$ under sufficiently small initial perturbations in dimensions $d\geqslant3$.

\noindent Throughout this section, we assume that $F$ satisfies Assumptions~\ref{A1}--\ref{A2}. Writing
$$
f(t,x,v)=F(v)+\sqrt{F(v)}\,g(t,x,v),
$$
and substituting this expression into \eqref{VFPNS}, we obtain the following system for $(g,u)$:
\begin{equation}\label{eq:perturbed-system}
\left\{
\begin{array}{rcl}
\pa_tg+v\cdot\na_xg +u\cdot\dfrac{\na_vF}{\sqrt F} +u\cdot\dfrac{\na_v(\sqrt Fg)}{\sqrt F}
-\dfrac1{\sqrt F}\na_v\cdot\left(F\na_v\dfrac g{\sqrt F}\right)&=&0,\\[3mm]
\pa_tu+(u\cdot\na_x)u-\Delta_xu+\na_xp+u +u\ds\int_{\RR^d}\sqrt Fg\,\ud v +\ds\int_{\RR^d}\na_vF\frac g{\sqrt F}\,\ud v&=&0,\\[2mm]
\na_x\cdot u&=&0.
\end{array}
\right.
\end{equation}
The corresponding initial data are given by
$$
g(0,x,v)=g_0(x,v):=\frac{f_0(x,v)-F(v)}{\sqrt{F(v)}},\qquad u(0,x)=u_0(x).
$$

\subsection{Local well-posedness}\label{subsec:local}

The local well-posedness theory for the generalized VFP--NS system developed in \cite[Subsection~4.1]{DH26} extends to the whole space $\RR^d_x$. Indeed, the arguments rely essentially on energy estimates, Sobolev product laws and maximal regularity for the Stokes system, all of which remain valid in $\RR^d$. In particular, neither the compactness of the spatial domain nor the Poincar\'e inequality in $x$ is used at this stage. For the sake of completeness, we retain the notation of \cite{DH26} and recall below the main results and estimates involved in the proof.

\noindent For $r\geqslant0$, set
$$
\Hcal^r:=L^2_v\bigl(\RR^d;H^r_x(\RR^d)\bigr),\qquad \Vcal^r:=\bigl\{h\in\Hcal^r:K(h)\in\Hcal^r\bigr\}.
$$
We equip $\Vcal^r$ with the norm
$$
\|h\|_{\Vcal^r}^2:=\|h\|_{\Hcal^r}^2+\|K(h)\|_{\Hcal^r}^2.
$$
Throughout this subsection, we fix
$$
d\geqslant2,\qquad s>\tfrac d2-1,\qquad s':=\max\{0,s-1\},
$$
and choose $r$ such that
\begin{equation}\label{eq:choice-r-local}
\max\left\{\tfrac d2,s'\right\}<r<s+1.
\end{equation}
Such a choice is possible since $s+1>d/2$.

\paragraph{The linear Vlasov--Fokker--Planck equation.}
Let $T>0$ and let $\widetilde u\in L^2(0,T;H^r_x)$ be a prescribed vector field. We first consider the linear kinetic equation
\begin{equation}\label{eq:linear-strong-VFP}
\left\{
\begin{aligned}
&\pa_tg+v\cdot\na_xg+\widetilde u\cdot\frac{\na_vF}{\sqrt F}+\widetilde u\cdot\frac{\na_v(\sqrt Fg)}{\sqrt F}-\frac1{\sqrt F}\na_v\cdot\left(F\na_v\frac g{\sqrt F}\right)=0,\\
&g(0,x,v)=g_0(x,v).
\end{aligned}
\right.
\end{equation}
The following proposition is the whole-space counterpart of \cite[Proposition~4.2]{DH26}.

\begin{proposition}[Linear kinetic equation]\label{prop:linear-strong-VFP}
Assume that $g_0\in\Hcal^{s'}$ and $f_0:=F+\sqrt Fg_0\geqslant0$. Then, for every $\widetilde u\in L^2(0,T;H^r_x)$, equation \eqref{eq:linear-strong-VFP} admits a unique solution satisfying
$$
g\in C\bigl([0,T];\Hcal^{s'}\bigr)\cap L^2\bigl(0,T;\Vcal^{s'}\bigr),\qquad (\pa_t+v\cdot\na_x)g\in L^2\bigl(0,T;(\Vcal^{s'})'\bigr).
$$
Moreover, $f=F+\sqrt Fg\geqslant0$ and
\begin{equation}\label{eq:linear-kinetic-estimate}
\sup_{0\leqslant t\leqslant T}\|g(t)\|_{\Hcal^{s'}}^2+\int_0^T\|K(g)(t)\|_{\Hcal^{s'}}^2\,\ud t\leqslant C\bigl(1+\|g_0\|_{\Hcal^{s'}}^2\bigr)\exp\left(C\int_0^T\|\widetilde u(t)\|_{H^r_x}^2\,\ud t\right).
\end{equation}
\end{proposition}

\noindent \bp The proof of \cite[Proposition~4.2]{DH26} applies to \eqref{eq:linear-strong-VFP}. We recall the main energy estimate. Since $r>d/2$ and $0\leqslant s'<r$, the Sobolev product laws in $\RR^d$ give
\begin{equation}\label{eq:whole-product}
\|\widetilde ug\|_{\Hcal^{s'}}\lesssim\|\widetilde u\|_{H^r_x}\|g\|_{\Hcal^{s'}}.
\end{equation}
Taking the scalar product of \eqref{eq:linear-strong-VFP} with $g$ in $\Hcal^{s'}$ and integrating by parts in $v$, we obtain
$$
\frac12\frac{\ud}{\ud t}\|g\|_{\Hcal^{s'}}^2+\|K(g)\|_{\Hcal^{s'}}^2=\la\widetilde u\sqrt F,K(g)\ra_{\Hcal^{s'}}+\la\widetilde ug,K(g)\ra_{\Hcal^{s'}}.
$$
Using \eqref{eq:whole-product}, the normalization of $F$ and Young's inequality, we deduce that
$$
\frac{\ud}{\ud t}\|g\|_{\Hcal^{s'}}^2+\|K(g)\|_{\Hcal^{s'}}^2\leqslant C\|\widetilde u\|_{H^r_x}^2\bigl(1+\|g\|_{\Hcal^{s'}}^2\bigr).
$$
Gr\"onwall's lemma yields \eqref{eq:linear-kinetic-estimate}.

\noindent The regularization procedure, the construction of approximate solutions by Lions' theorem and the passage to the limit are the same as in \cite[Proposition~4.2]{DH26}. The integrations by parts in $x$ are justified by introducing the spatial cutoff $\chi_R(x)$ and letting $R\to\infty$ with the velocity truncation fixed. The energy argument of \cite[Lemma~4.1]{DH26} also applies on $\RR^d_x$ and gives the continuity of $g$ in $\Hcal^{s'}$. It remains to prove that $f=F+\sqrt Fg\geqslant0$. Unlike the periodic setting, $f$ does not belong to $L^1(\RR^{2d})$ in general. Denote by $f^-:=-\min\{f,0\}$ the negative part of $f$. Since $F>0$, we have
$$
0\leqslant f^-=(F+\sqrt Fg)^-\leqslant\sqrt F|g|,
$$
and consequently
$$
\int_{\RR^{2d}}\frac{|f^-|^2}{F}\,\ud v \ud x\leqslant\|g\|_{L^2_{x,v}}^2.
$$
The same estimate holds for the approximate solutions $f_\eps=F+\sqrt Fg_\eps$. We may therefore argue as in the proof of \cite[Proposition~4.2]{DH26}, testing the regularized kinetic equation by $-f_\eps^-/F$. Setting
$$
h_\eps:=\frac{f_\eps}{F}=1+\frac{g_\eps}{\sqrt F},
$$
we obtain
\begin{align*}
&\frac12\frac{\ud}{\ud t}\int_{\RR^{2d}}F|h_\eps^-|^2\,\ud v \ud x+\int_{\RR^{2d}}F|\na_vh_\eps^-|^2\,\ud v \ud x+\eps\int_{\RR^{2d}}F|\na_xh_\eps^-|^2\,\ud v \ud x\\
&\qquad=\int_{\RR^{2d}}Fh_\eps^-\widetilde u_\eps\cdot\na_vh_\eps^-\,\ud v \ud x\\
&\qquad\leqslant\frac12\int_{\RR^{2d}}F|\na_vh_\eps^-|^2\,\ud v \ud x+\frac12\|\widetilde u_\eps\|_{L^\infty_x}^2\int_{\RR^{2d}}F|h_\eps^-|^2\,\ud v \ud x.
\end{align*}
Since $f_{\eps,0}\geqslant0$ and $\widetilde u_\eps\in L^2(0,T;L^\infty_x)$, Gr\"onwall's lemma yields $h_\eps^-=0$. Thus $f_\eps\geqslant0$, and passing to the limit gives $f=F+\sqrt Fg\geqslant0$.
\ep

We next recall the stability estimate with respect to the prescribed vector field, which will be used in the fixed-point argument.

\begin{proposition}[Stability with respect to the vector field]\label{prop:stability-strong-VFP}
Let $\widetilde u_i\in L^2(0,T;H^r_x)$ and let $g_i$ be the solution of \eqref{eq:linear-strong-VFP} associated with $(\widetilde u_i,g_{0,i})$, for $i=1,2$. Set
$$
h:=g_1-g_2,\qquad w:=\widetilde u_1-\widetilde u_2.
$$
Then
\begin{align}\label{eq:stability-strong-VFP}
&\sup_{0\leqslant t\leqslant T}\|h(t)\|_{\Hcal^{s'}}^2+\int_0^T\|K(h)(t)\|_{\Hcal^{s'}}^2\,\ud t\nonumber\\
&\quad\leqslant C\exp\left(C\int_0^T\|\widetilde u_1(t)\|_{H^r_x}^2\,\ud t\right)\left[\|g_{0,1}-g_{0,2}\|_{\Hcal^{s'}}^2+\int_0^T\|w(t)\|_{H^r_x}^2\bigl(1+\|g_2(t)\|_{\Hcal^{s'}}^2\bigr)\,\ud t\right].
\end{align}
In particular, if $g_{0,1}=g_{0,2}=g_0$ and
$$
\|\widetilde u_i\|_{L^2(0,T;H^r_x)}\leqslant R,\qquad i=1,2,
$$
then
\begin{equation}\label{eq:Lipschitz-strong-VFP}
\|g_1-g_2\|_{L^\infty(0,T;\Hcal^{s'})}+\|K(g_1-g_2)\|_{L^2(0,T;\Hcal^{s'})}\leqslant C_R\|\widetilde u_1-\widetilde u_2\|_{L^2(0,T;H^r_x)},
\end{equation}
where $C_R$ depends on $R$ and $\|g_0\|_{\Hcal^{s'}}$, but is independent of $T$.
\end{proposition}

\noindent \bp Arguing as in \cite[Proposition~4.3]{DH26}, we take the difference of the two kinetic equations and perform the same energy estimate as in Proposition~\ref{prop:linear-strong-VFP}. Using \eqref{eq:whole-product}, we obtain
$$
\frac{\ud}{\ud t}\|h\|_{\Hcal^{s'}}^2+\|K(h)\|_{\Hcal^{s'}}^2\leqslant C\|\widetilde u_1\|_{H^r_x}^2\|h\|_{\Hcal^{s'}}^2+C\|w\|_{H^r_x}^2\bigl(1+\|g_2\|_{\Hcal^{s'}}^2\bigr).
$$
Estimate \eqref{eq:stability-strong-VFP} follows from Gr\"onwall's lemma, and \eqref{eq:Lipschitz-strong-VFP} follows from \eqref{eq:linear-kinetic-estimate}.
\ep

\paragraph{The fluid equation and the fixed-point argument.}
We now prove the local well-posedness part of Theorem~\ref{thm:strong}. We follow the construction in \cite[Subsections~4.1.2--4.1.3]{DH26}. For $0<T\leqslant1$, set
$$
X_T^s:=C\bigl([0,T];H^s_\sigma(\RR^d)\bigr)\cap L^2\bigl(0,T;H^{s+1}_\sigma(\RR^d)\bigr),
$$
equipped with the norm
$$
\|u\|_{X_T^s}:=\|u\|_{L^\infty(0,T;H^s_x)}+\|u\|_{L^2(0,T;H^{s+1}_x)}.
$$
Given $\widetilde u\in X_T^s$, let $g=g[\widetilde u]$ be the unique solution of \eqref{eq:linear-strong-VFP} with initial datum $g_0$ given by Proposition~\ref{prop:linear-strong-VFP}. We introduce the two velocity moments
$$
a_g(t,x):=\int_{\RR^d}\sqrt Fg(t,x,v)\,\ud v,\qquad b_g(t,x):=\int_{\RR^d}\sqrt FK(g)(t,x,v)\,\ud v.
$$
By the normalization of $F$ and the Cauchy--Schwarz inequality,
\begin{equation}\label{eq:strong-moments}
\|a_g\|_{H^{s'}_x}\leqslant\|g\|_{\Hcal^{s'}},\qquad \|b_g\|_{H^{s'}_x}\leqslant\|K(g)\|_{\Hcal^{s'}}.
\end{equation}
Moreover, integration by parts in $v$ gives
$$
b_g=-\int_{\RR^d}\frac{\na_vF}{\sqrt F}g\,\ud v.
$$
Denoting by $\mathbb P$ the Leray projector, we define $u=\mathcal T(\widetilde u)$ as the solution of
\begin{equation}\label{eq:Stokes-map-local}
\left\{
\begin{aligned}
\pa_tu-\Delta_xu&=-\mathbb P\bigl((\widetilde u\cdot\na_x)\widetilde u\bigr)-\mathbb P\bigl[\widetilde u(1+a_g)-b_g\bigr],\\
\na_x\cdot u&=0,\\
u(0,x)&=u_0(x).
\end{aligned}
\right.
\end{equation}
By maximal regularity for the Stokes system in $\RR^d$, we have
\begin{align}\label{eq:stokes-estimate}
\|u\|_{X_T^s}\lesssim{}&\|u_0\|_{H^s_x}+\|(\widetilde u\cdot\na_x)\widetilde u\|_{L^2(0,T;H^{s-1}_x)} +\|\widetilde u(1+a_g)\|_{L^2(0,T;H^{s-1}_x)}+\|b_g\|_{L^2(0,T;H^{s-1}_x)},
\end{align}
with a constant independent of $T\in(0,1]$.

To obtain a contraction for $T$ sufficiently small, we use the estimates of \cite[Lemma~4.5]{DH26}, whose proof relies only on Sobolev product laws, interpolation and H\"older's inequality in time. More precisely, choose
$$
\max\left\{0,\tfrac{d/2-s}{2}\right\}<\theta<\tfrac12
$$
and set
$$
\alpha:=\tfrac12\min\{1,s+1-r\}>0,\qquad \beta:=\tfrac12-\theta>0.
$$
Then, for every $u,w\in X_T^s$,
\begin{align}
\|u\|_{L^2(0,T;H^r_x)}&\lesssim T^\alpha\|u\|_{X_T^s},\label{eq:small-time-Hr}\\
\|(u\cdot\na_x)w\|_{L^2(0,T;H^{s-1}_x)}&\lesssim T^\beta\|u\|_{X_T^s}\|w\|_{X_T^s}.\label{eq:small-time-NS}
\end{align}
On the other hand, since $s'\geqslant s-1$, estimates \eqref{eq:whole-product}, \eqref{eq:strong-moments} and \eqref{eq:small-time-Hr} give
\begin{align*}
\|\widetilde u(1+a_g)\|_{L^2(0,T;H^{s-1}_x)}
&\lesssim T^\alpha\|\widetilde u\|_{X_T^s}\bigl(1+\|g\|_{L^\infty(0,T;\Hcal^{s'})}\bigr),\\
\|b_g\|_{L^2(0,T;H^{s-1}_x)}
&\lesssim\|K(g)\|_{L^2(0,T;\Hcal^{s'})}.
\end{align*}
Combining these estimates with \eqref{eq:linear-kinetic-estimate} and \eqref{eq:stokes-estimate}, we deduce that, for $\|\widetilde u\|_{X_T^s}\leqslant R$,
$$
\|\mathcal T(\widetilde u)\|_{X_T^s}\leqslant C\|u_0\|_{H^s_x}+CT^\beta R^2+C(1+T^\alpha R)\bigl(1+\|g_0\|_{\Hcal^{s'}}\bigr)\exp\bigl(CT^{2\alpha}R^2\bigr).
$$
Choosing first $R$ sufficiently large, depending only on the initial norms, and then $T>0$ sufficiently small, we infer that $\mathcal T$ maps the closed ball of radius $R$ in $X_T^s$ into itself.

\noindent Finally, let $\widetilde u_1,\widetilde u_2$ belong to this ball and denote by $g_1,g_2$ the corresponding kinetic solutions. By \eqref{eq:Lipschitz-strong-VFP} and \eqref{eq:small-time-Hr},
$$
\|g_1-g_2\|_{L^\infty(0,T;\Hcal^{s'})}+\|K(g_1-g_2)\|_{L^2(0,T;\Hcal^{s'})}\leqslant C_RT^\alpha\|\widetilde u_1-\widetilde u_2\|_{X_T^s}.
$$
Applying \eqref{eq:stokes-estimate} to the difference of the two fluid equations and arguing as in the proof of \cite[Theorem~4.4]{DH26}, we obtain
$$
\bigl\|\mathcal T(\widetilde u_1)-\mathcal T(\widetilde u_2)\bigr\|_{X_T^s}\leqslant C_R\bigl(T^\alpha+T^\beta\bigr)\bigl\|\widetilde u_1-\widetilde u_2\bigr\|_{X_T^s}.
$$
Reducing $T$ if necessary, Banach's fixed-point theorem gives a unique fixed point of $\mathcal T$. Together with Proposition~\ref{prop:linear-strong-VFP}, this yields a unique local strong solution $(g,u)$ to \eqref{eq:perturbed-system} satisfying
$$
g\in C\bigl([0,T];\Hcal^{s'}\bigr)\cap L^2\bigl(0,T;\Vcal^{s'}\bigr),\qquad u\in C\bigl([0,T];H^s_\sigma(\RR^d)\bigr)\cap L^2\bigl(0,T;H^{s+1}_\sigma(\RR^d)\bigr).
$$
Uniqueness in the above class and continuous dependence on the initial data follow from the same stability estimates, applied on sufficiently short time intervals.

\paragraph{Continuation criterion.}
The existence time obtained above depends only on the initial norms $\|g_0\|_{\Hcal^{s'}}$ and $\|u_0\|_{H^s_x}$, for fixed $d$, $s$ and $F$. Consequently, if $T_{\max}$ denotes the maximal existence time and $T_{\max}<\infty$, then
$$
\limsup_{t\to T_{\max}}\left(\|g(t)\|_{\Hcal^{s'}}+\|u(t)\|_{H^s_x}\right)= \infty.
$$
Indeed, otherwise the local construction could be restarted at a time sufficiently close to $T_{\max}$ with a uniform existence time, contradicting the maximality of $T_{\max}$. This proves \eqref{eq:whole-blow-up-alternative} and completes the proof of the local part of Theorem~\ref{thm:strong}.

\subsection{Global well-posedness in dimension two}\label{Subsec:2d GWP}

In this subsection, we complete the proof of Theorem~\ref{thm:strong} by showing that, in dimension two, the local strong solution constructed in Subsection~\ref{subsec:local} is global in time, without any smallness assumption on the initial data. We follow the strategy of \cite[Subsection~5.1]{DH26}. The main ingredients are the relative entropy--energy inequality and the Brezis--Gallou\"et inequality. We first establish the global estimates for $0<s<2$ and then propagate higher Sobolev regularity.

\paragraph{The relative entropy--energy inequality.}
Before addressing the global existence of strong solutions in dimension two, we establish the relative entropy--energy inequality associated with \eqref{eq:perturbed-system}, which is valid in arbitrary dimension $d\geqslant2$. Unlike the periodic setting, the kinetic density $f=F+\sqrt Fg$ does not belong to $L^1(\RR^{2d})$ in general. Consequently, the results of Section~\ref{sec:finite-mass-proof} cannot be applied directly. However, the regularity of the strong solution obtained in Subsection~\ref{subsec:local} allows us to justify the relative entropy--energy inequality without any additional integrability assumption on $f$. \smallskip

Let $d\geqslant2$, $s>d/2-1$ and $s':=\max\{0,s-1\}$. Let $(g,u)$ be the maximal strong solution of \eqref{eq:perturbed-system} and set $f=F+\sqrt Fg$. Recall that, for every $0<T<T_{\max}$,
$$
g\in C\bigl([0,T];\Hcal^{s'}\bigr)\cap L^2\bigl(0,T;\Vcal^{s'}\bigr),\qquad u\in C\bigl([0,T];H^s_\sigma(\RR^d)\bigr)\cap L^2\bigl(0,T;H^{s+1}_\sigma(\RR^d)\bigr).
$$
In particular, since $s+1>d/2$, the Sobolev embedding $H^{s+1}(\RR^d)\hookrightarrow L^\infty(\RR^d)$ gives
$$
u\in L^2\bigl(0,T;L^\infty(\RR^d)\bigr).
$$
We recall the relative entropy--energy
\begin{equation}\label{eq:equilibrium-energy}
\Ecal_{\rm rel}(f,u):=\frac12\|u\|_{L^2_x}^2+\int_{\RR^{2d}}F\Phi\left(\frac fF\right) \ud v \ud x,\qquad \Phi(z):=z\log z-z+1.
\end{equation}
Since
$$
0\leqslant\Phi(1+z)\leqslant z^2,\qquad z\geqslant-1,
$$
we have
$$
0\leqslant F\Phi\left(\frac fF\right)\leqslant|g|^2,
$$
and therefore
$$
0\leqslant\Ecal_{\rm rel}(f,u)\leqslant\frac12\|u\|_{L^2_x}^2+\|g\|_{L^2_{x,v}}^2.
$$
In particular, the initial relative entropy--energy is finite.

Testing the kinetic equation by $\log(f/F)$ and the fluid equation by $u$, as in \cite[Proposition~2.1]{DH26}, we obtain, for every $0\leqslant t<T_{\max}$,
\begin{equation}\label{eq:relative-energy-strong}
\Ecal_{\rm rel}(f(t),u(t))+\int_0^t\mathcal D(f(\tau),u(\tau))\,\ud\tau\leqslant\Ecal_{\rm rel}(f_0,u_0).
\end{equation}
The above calculation can be justified by regularizing the logarithm and introducing spatial and velocity cutoffs. Indeed, the regularity of $(g,u)$ gives
$$
\sqrt F\na_v\left(\frac fF\right)=K(g)\in L^2\bigl(0,T;L^2(\RR^{2d})\bigr),
$$
and
$$
u\frac f{\sqrt F}=u\sqrt F+ug\in L^2\bigl(0,T;L^2(\RR^{2d})\bigr).
$$
Moreover, since $F\Phi(f/F)\leqslant|g|^2$, the spatial transport term associated with the cutoff $\chi_R(x)$ satisfies, for every fixed $K>0$,
$$
\left|\int_0^t\!\!\int_{\RR^{2d}}F\Phi\left(\frac fF\right)\chi_K(v)v\cdot\na_x\chi_R(x)\,\ud v \ud x \ud\tau\right|\leqslant\frac{CK}{R}\int_0^t\|g(\tau)\|_{L^2_{x,v}}^2\,\ud\tau.
$$
Thus, letting first $R\to\infty$ and then $K\to\infty$, the integrations by parts are justified without imposing any spatial or velocity moment condition on $f$.

Consequently, setting
$$
U_0:=\sup_{0\leqslant t<T_{\max}}\|u(t)\|_{L^2_x}^2,
$$
the nonnegativity of the relative entropy and \eqref{eq:relative-energy-strong} yield
\begin{equation}\label{eq:2d-low-order-control}
U_0\leqslant2\Ecal_{\rm rel}(f_0,u_0),\qquad \int_0^{T_{\max}}\|\na_xu(t)\|_{L^2_x}^2\,\ud t\leqslant\Ecal_{\rm rel}(f_0,u_0).
\end{equation}
These two estimates will play a crucial role in the proof of global existence for arbitrary initial data in dimension two.

\paragraph{The coupled energy estimates.}
From now on, we assume that $d=2$. For $s>0$, we define the energy
\begin{equation}\label{eq:strong-energy}
\mathbf E_s(t):= \|g(t)\|_{L^2_{x,v}}^2+\|u(t)\|_{L^2_x}^2+\|\Lambda^su(t)\|_{L^2_x}^2 +\mathbf 1_{\{s>1\}}\left(\|\Lambda^{s'}g(t)\|_{L^2_{x,v}}^2+\|\Lambda^{s'}u(t)\|_{L^2_x}^2\right) ,
\end{equation}
where $s'= \max\{0,s-1\}$. By the Fourier characterization of Sobolev spaces,
$$
\mathbf E_s(t)\simeq\|g(t)\|_{\Hcal^{s'}}^2+\|u(t)\|_{H^s_x}^2.
$$
We also set
$$
R:=u\sqrt F-K(g),\qquad R_\sigma:=(\Lambda^\sigma u)\sqrt F-K(\Lambda^\sigma g),\qquad \sigma\geqslant0.
$$
The corresponding dissipation is defined by
\begin{equation}\label{eq:strong-dissipation-2d}
\mathbf D_s(t):= \|\na_xu(t)\|_{L^2_x}^2+\|\Lambda^{s+1}u(t)\|_{L^2_x}^2+\|R(t)\|_{L^2_{x,v}}^2 +\mathbf 1_{\{s>1\}}\left(\|\Lambda^su(t)\|_{L^2_x}^2+\|R_{s'}(t)\|_{L^2_{x,v}}^2\right) .
\end{equation}
Applying $\Lambda^\sigma$ to both equations of \eqref{eq:perturbed-system} and taking the scalar products with $\Lambda^\sigma g$ and $\Lambda^\sigma u$, respectively, we obtain, for sufficiently regular solutions,
\begin{align}\label{eq:coupled-identity}
&\frac12\frac{\ud}{\ud t}\left(\|\Lambda^\sigma g\|_{L^2_{x,v}}^2+\|\Lambda^\sigma u\|_{L^2_x}^2\right)+\|\Lambda^{\sigma+1}u\|_{L^2_x}^2+\|R_\sigma\|_{L^2_{x,v}}^2\nonumber\\
&\qquad=-\la\Lambda^\sigma(u\cdot\na_xu),\Lambda^\sigma u\ra_{L^2_x}-\la\Lambda^\sigma(ug),R_\sigma\ra_{L^2_{x,v}}.
\end{align}
Indeed, as in \cite{DH26}, integration by parts in $v$ gives
$$
\int_{\RR^d}\frac{\na_vF}{\sqrt F}\Lambda^\sigma g\,\ud v=-\int_{\RR^d}\sqrt FK(\Lambda^\sigma g)\,\ud v.
$$
Consequently, using the normalization of $F$, the two linear coupling terms combine with the kinetic dissipation and the fluid damping term as follows:
\begin{align*}
&\|K(\Lambda^\sigma g)\|_{L^2_{x,v}}^2+\|\Lambda^\sigma u\|_{L^2_x}^2+2\int_{\RR^2\times\RR^2}\Lambda^\sigma u\cdot\frac{\na_vF}{\sqrt F}\Lambda^\sigma g\,\ud v \ud x\\
&\qquad=\|K(\Lambda^\sigma g)\|_{L^2_{x,v}}^2+\|\Lambda^\sigma u\sqrt F\|_{L^2_{x,v}}^2-2\la\Lambda^\sigma u\sqrt F,K(\Lambda^\sigma g)\ra_{L^2_{x,v}}\\
&\qquad=\|\Lambda^\sigma u\sqrt F-K(\Lambda^\sigma g)\|_{L^2_{x,v}}^2=\|R_\sigma\|_{L^2_{x,v}}^2.
\end{align*}
The identity at the regularity levels used below follows by regularization in $x$ and the kinetic energy argument of \cite[Lemma~4.1]{DH26}.

Before deriving the estimates for $\mathbf E_s$, we recall the following version of the Brezis--Gallou\"et inequality on $\RR^2$; see \cite{Brezis-Gallouet,Brezis-Wainger}.

\begin{lemma}[Brezis--Gallou\"et inequality]\label{lem:BG-R2}
Let $s>0$. There exists a constant $C_s>0$ such that, for every $u\in H^{s+1}(\RR^2)$,
\begin{equation}\label{eq:BG-R2}
\|u\|_{L^\infty_x}^2\leqslant C_s\|u\|_{L^2_x}^2+C_s\|\na_xu\|_{L^2_x}^2\left(1+\log\left(1+\frac{\|\Lambda^{s+1}u\|_{L^2_x}}{\|\na_xu\|_{L^2_x}}\right)\right),
\end{equation}
where the second term on the right-hand side is understood to be zero if $\|\na_xu\|_{L^2_x}=0$.
\end{lemma}

We are now in a position to establish the main a priori estimate in dimension two.

\begin{proposition}[Two-dimensional energy estimate]\label{prop:2d-basic-whole}
Let $0<s<2$ and let $(g,u)$ be the maximal strong solution of \eqref{eq:perturbed-system} given by Subsection~\ref{subsec:local}. Then there exists a constant $C_s>0$ such that
\begin{equation}\label{eq:2d-differential}
\frac{\ud}{\ud t}\mathbf E_s+ \frac12 \mathbf D_s \leqslant C_sU_0(1+\mathbf E_s)+C_s\|\na_xu\|_{L^2_x}^2(1+\mathbf E_s)\log(1+\mathbf E_s).
\end{equation}
In particular, for every $0\leqslant t<T_{\max}$,
\begin{equation}\label{eq:global-2d-bound}
1+\log(1+\mathbf E_s(t))\leqslant\left(1+\log(1+\mathbf E_s(0))+C_sU_0t\right)\exp\left(C_s\int_0^t\|\na_xu(\tau)\|_{L^2_x}^2\,\ud\tau\right).
\end{equation}
\end{proposition}
\noindent \bp We follow the proof of \cite[Proposition~5.1]{DH26}, distinguishing the cases $0<s\leqslant1$ and $1<s<2$. We give the details of the estimates affected by the absence of the spatial Poincar\'e inequality.

\medskip

\noindent $\bullet$ {\bf Case $0<s\leqslant1$.} We add \eqref{eq:coupled-identity} with $\sigma=0$ to the identity obtained by taking the scalar product of the fluid equation with $\Lambda^{2s}u$. Since $\na_x\cdot u=0$, we obtain
\begin{align*}
\frac12\frac{\ud}{\ud t}\mathbf E_s+\mathbf D_s
={}&-\la ug,R\ra_{L^2_{x,v}}-\la\Lambda^s(u\cdot\na_xu),\Lambda^su\ra_{L^2_x} -\la\Lambda^{2s}u\sqrt F,R\ra_{L^2_{x,v}}-\la\Lambda^{2s}u\sqrt F,ug\ra_{L^2_{x,v}}.
\end{align*}
Unlike the periodic case, for $0<s<1$, the norm $\|\Lambda^{2s}u\|_{L^2_x}$ cannot be controlled by $\|\Lambda^{s+1}u\|_{L^2_x}$ alone. However, since
$$
|\xi|^{4s}\leqslant1+|\xi|^{2s+2},\qquad \xi\in\RR^2,
$$
Plancherel's identity gives
$$
\|\Lambda^{2s}u\|_{L^2_x}^2\leqslant\|u\|_{L^2_x}^2+\|\Lambda^{s+1}u\|_{L^2_x}^2.
$$
For $s=1$, we simply have $\Lambda^{2s}u=\Lambda^{s+1}u$. Consequently, using $\|\sqrt F\|_{L^2_v}=1$ and Young's inequality, we obtain
\begin{equation}\label{eq:2d-linear-cross}
\left|\la\Lambda^{2s}u\sqrt F,R\ra_{L^2_{x,v}}\right|\leqslant\frac12\|\Lambda^{s+1}u\|_{L^2_x}^2+\frac12\|R\|_{L^2_{x,v}}^2+\frac12\|u\|_{L^2_x}^2.
\end{equation}
Similarly, for every $\eps>0$,
\begin{align}\label{eq:2d-products-low}
&\left|\la ug,R\ra_{L^2_{x,v}}\right|+\left|\la\Lambda^{2s}u\sqrt F,ug\ra_{L^2_{x,v}}\right|\nonumber\\
&\qquad\leqslant\eps\left(\|\Lambda^{s+1}u\|_{L^2_x}^2+\|R\|_{L^2_{x,v}}^2\right)+C_\eps\left(\|u\|_{L^2_x}^2+\|u\|_{L^\infty_x}^2\|g\|_{L^2_{x,v}}^2\right).
\end{align}
For the convection term, the estimate used in \cite[Proposition~5.1]{DH26} remains valid in $\RR^2$ and gives
$$
\left|\la\Lambda^s(u\cdot\na_xu),\Lambda^su\ra_{L^2_x}\right|\leqslant\eps\|\Lambda^{s+1}u\|_{L^2_x}^2+C_{s,\eps}\|\na_xu\|_{L^2_x}^2\|\Lambda^su\|_{L^2_x}^2.
$$
At $s=1$, this term vanishes by the two-dimensional cancellation
$$
\la u\cdot\na_xu,\Delta_xu\ra_{L^2_x}=0.
$$
Choosing $\eps$ sufficiently small and combining the preceding estimates, we deduce that
\begin{equation}\label{eq:before-log}
\frac{\ud}{\ud t}\mathbf E_s+ \frac34 \mathbf D_s\leqslant C_sU_0+C_s\left(\|\na_xu\|_{L^2_x}^2+\|u\|_{L^\infty_x}^2\right)\mathbf E_s.
\end{equation}

\medskip

\noindent $\bullet$ {\bf  Case $1<s<2$.} In this case $s'=s-1\in(0,1)$. We add \eqref{eq:coupled-identity} at the two levels $\sigma=0$ and $\sigma=s'$ to the identity obtained by applying $\Lambda^{s'}$ to the fluid equation and taking the scalar product with $\Lambda^{s+1}u$. The linear coupling term is now estimated directly by
$$
\left|\la\Lambda^{s+1}u\sqrt F,R_{s'}\ra_{L^2_{x,v}}\right|\leqslant\frac12\|\Lambda^{s+1}u\|_{L^2_x}^2+\frac12\|R_{s'}\|_{L^2_{x,v}}^2.
$$
For the nonlinear kinetic terms, the fractional Leibniz rule gives
$$
\|\Lambda^{s'}(ug)\|_{L^2_{x,v}}\lesssim\|u\|_{L^\infty_x}\|\Lambda^{s'}g\|_{L^2_{x,v}}+\|\Lambda^{s'}u\|_{L^{2/s'}_x}\|g\|_{L^2_vL^{2/(1-s')}_x}.
$$
Since $0<s'<1$, the homogeneous Sobolev embeddings in dimension two yield
$$
\|\Lambda^{s'}u\|_{L^{2/s'}_x}\lesssim\|\na_xu\|_{L^2_x},\qquad \|g\|_{L^2_vL^{2/(1-s')}_x}\lesssim\|\Lambda^{s'}g\|_{L^2_{x,v}}.
$$
It follows that
\begin{equation}\label{eq:fractional-product}
\|\Lambda^{s'}(ug)\|_{L^2_{x,v}}\lesssim\left(\|u\|_{L^\infty_x}+\|\na_xu\|_{L^2_x}\right)\|\Lambda^{s'}g\|_{L^2_{x,v}}.
\end{equation}
Consequently, for every $\eps>0$,
\begin{align*}
&\left|\la\Lambda^{s'}(ug),R_{s'}\ra_{L^2_{x,v}}\right|+\left|\la\Lambda^{s+1}u\sqrt F,\Lambda^{s'}(ug)\ra_{L^2_{x,v}}\right|\\
&\qquad\leqslant\eps\left(\|R_{s'}\|_{L^2_{x,v}}^2+\|\Lambda^{s+1}u\|_{L^2_x}^2\right)+C_{s,\eps}\left(\|u\|_{L^\infty_x}^2+\|\na_xu\|_{L^2_x}^2\right)\mathbf E_s.
\end{align*}
The remaining nonlinear terms are estimated exactly as in \cite[Proposition~5.1]{DH26}. Choosing $\eps$ sufficiently small, we recover \eqref{eq:before-log} for $1<s<2$.

\medskip

\noindent $\bullet$ {\bf Closing the energy estimates.} It remains to estimate the term $\|u\|_{L^\infty_x}^2\mathbf E_s$ in \eqref{eq:before-log}. By Lemma~\ref{lem:BG-R2},
$$
\|u\|_{L^\infty_x}^2\mathbf E_s \leqslant C_sU_0\mathbf E_s+C_s\|\na_xu\|_{L^2_x}^2\mathbf E_s +C_s\|\na_xu\|_{L^2_x}^2\mathbf E_s\log\left(1+\frac{\|\Lambda^{s+1}u\|_{L^2_x}}{\|\na_xu\|_{L^2_x}}\right).
$$
We use the following logarithmic Young inequality, see \cite[Lemma~A.6]{DH26}: for every $\delta>0$,
\begin{equation}\label{eq:log-young}
x\log(1+y)\leqslant\delta y+C_\delta(1+x)\log(1+x),\qquad x,y\geqslant0.
\end{equation}
Since
$$
\log(1+z)\leqslant1+\log(1+z^2),\qquad z\geqslant0,
$$
applying \eqref{eq:log-young} with
$$
x=\mathbf E_s,\qquad y=\frac{\|\Lambda^{s+1}u\|_{L^2_x}^2}{\|\na_xu\|_{L^2_x}^2}
$$
gives
$$
\|\na_xu\|_{L^2_x}^2\mathbf E_s\log\left(1+\frac{\|\Lambda^{s+1}u\|_{L^2_x}}{\|\na_xu\|_{L^2_x}}\right) \leqslant\delta\|\Lambda^{s+1}u\|_{L^2_x}^2+C_\delta\|\na_xu\|_{L^2_x}^2(1+\mathbf E_s)\log(1+\mathbf E_s).
$$
Here we have also used the elementary inequality
$$
\mathbf E_s\leqslant(1+\mathbf E_s)\log(1+\mathbf E_s).
$$
Choosing $\delta$ sufficiently small and absorbing the corresponding term into the dissipation, we obtain \eqref{eq:2d-differential}.
Finally, dividing \eqref{eq:2d-differential} by $1+\mathbf E_s$ gives
$$
\frac{\ud}{\ud t}\log(1+\mathbf E_s)\leqslant C_sU_0+C_s\|\na_xu\|_{L^2_x}^2\log(1+\mathbf E_s).
$$
Estimate \eqref{eq:global-2d-bound} follows from Gr\"onwall's lemma.
\ep

\paragraph{Global continuation for $0<s<2$.}
Assume by contradiction that $T_{\max}<\infty$. Combining \eqref{eq:global-2d-bound} with \eqref{eq:2d-low-order-control}, we obtain
$$
\sup_{0\leqslant t<T_{\max}}\mathbf E_s(t)<\infty.
$$
Integrating \eqref{eq:2d-differential} in time and using again \eqref{eq:2d-low-order-control}, we also have
$$
\int_0^{T_{\max}}\mathbf D_s(t)\,\ud t<\infty.
$$
Since
$$
\mathbf E_s(t)\simeq\|g(t)\|_{\Hcal^{s'}}^2+\|u(t)\|_{H^s_x}^2,
$$
this contradicts \eqref{eq:whole-blow-up-alternative}. Hence $T_{\max}=\infty$ for every $0<s<2$.

\paragraph{Propagation of higher Sobolev regularity.}
We now consider the case $s\geqslant2$. As in \cite[Subsection~5.1]{DH26}, the idea is to propagate higher Sobolev regularity by using the estimates already established at lower regularity levels. We recall the following lemma, whose proof extends directly to $\RR^2$.

\begin{lemma}[Propagation of higher Sobolev regularity]\label{lem:2d-higher-regularity}
Let $s\geqslant2$, $\theta\in(0,1)$ and $0<T<T_{\max}$. Assume that
$$
g\in L^\infty\bigl(0,T;\Hcal^{s-1-\theta}\bigr),\qquad u\in L^\infty\bigl(0,T;H^{s-\theta}_\sigma(\RR^2)\bigr)\cap L^2\bigl(0,T;H^{s+1-\theta}_\sigma(\RR^2)\bigr).
$$
Then there exists a nonnegative function $G_{s,\theta}\in L^1(0,T)$, depending only on the above lower-order norms, such that
\begin{equation}\label{eq:2d-higher-energy}
\frac{\ud}{\ud t}\mathbf E_s+ \frac 12 \mathbf D_s\leqslant G_{s,\theta}(t)(1+\mathbf E_s),
\end{equation}
where $\mathbf E_s$ and $\mathbf D_s$ are defined in \eqref{eq:strong-energy} and \eqref{eq:strong-dissipation-2d}, respectively.
\end{lemma}

\noindent \bp The proof is the same as that of \cite[Lemma~5.3]{DH26}. We recall the estimate for the nonlinear kinetic term. By the fractional Leibniz rule and the Sobolev embeddings in $\RR^2$,
\begin{equation}\label{eq:tame-product}
\|\Lambda^{s-1}(ug)\|_{L^2_{x,v}}
\lesssim \|u\|_{H^{s-\theta}_x}\|\Lambda^{s-1}g\|_{L^2_{x,v}} +\|u\|_{H^{s+1-\theta}_x}\|g\|_{\Hcal^{s-1-\theta}}.
\end{equation}
Indeed, choose $p,q\in(2,\infty)$ such that
$$
\frac1p+\frac1q=\frac12,\qquad \frac2p<s-1-\theta.
$$
Since $s-\theta>1$, we have
$$
\|u\|_{L^\infty_x}\lesssim\|u\|_{H^{s-\theta}_x},\qquad \|g\|_{L^2_vL^q_x}\lesssim\|g\|_{\Hcal^{s-1-\theta}}, \qquad \text{and} \qquad \|\Lambda^{s-1}u\|_{L^p_x}\lesssim\|u\|_{H^{s+1-\theta}_x}.
$$
Combining these estimates with
$$
\|\Lambda^{s-1}(ug)\|_{L^2_{x,v}}\lesssim\|u\|_{L^\infty_x}\|\Lambda^{s-1}g\|_{L^2_{x,v}}+\|\Lambda^{s-1}u\|_{L^p_x}\|g\|_{L^2_vL^q_x}
$$
gives \eqref{eq:tame-product}. The remaining terms are estimated as in \cite[Lemma~5.3]{DH26}, which yields \eqref{eq:2d-higher-energy}.
\ep

\noindent {\it Completion of the proof of Theorem~\ref{thm:strong}.} Let $s\geqslant2$ and assume by contradiction that $T_{\max}<\infty$. Choose a finite sequence of real numbers
$$
1<s_0<2\leqslant s_1<\cdots<s_N=s,\qquad 0<s_j-s_{j-1}<1,\qquad 1\leqslant j\leqslant N.
$$
The estimates established above for $0<s_0<2$ give
$$
\sup_{0\leqslant t<T_{\max}}\mathbf E_{s_0}(t)+\int_0^{T_{\max}}\mathbf D_{s_0}(t)\,\ud t<\infty.
$$
In particular,
$$
g\in L^\infty\bigl(0,T_{\max};\Hcal^{s_0-1}\bigr),\qquad u\in L^\infty\bigl(0,T_{\max};H^{s_0}_\sigma(\RR^2)\bigr)\cap L^2\bigl(0,T_{\max};H^{s_0+1}_\sigma(\RR^2)\bigr).
$$
Applying Lemma~\ref{lem:2d-higher-regularity} with $s=s_1$ and $\theta=s_1-s_0$, we obtain
$$
\frac{\ud}{\ud t}\mathbf E_{s_1}+ \frac{1}{2} \mathbf D_{s_1}\leqslant G_{s_1,\theta}(t)(1+\mathbf E_{s_1}),
$$
where $G_{s_1,\theta}\in L^1(0,T_{\max})$. Gr\"onwall's lemma therefore yields
$$
\sup_{0\leqslant t<T_{\max}}\mathbf E_{s_1}(t)+\int_0^{T_{\max}}\mathbf D_{s_1}(t)\,\ud t<\infty.
$$
Repeating this argument successively with $s=s_j$ and $\theta=s_j-s_{j-1}$, for $2\leqslant j\leqslant N$, we conclude that
$$
\sup_{0\leqslant t<T_{\max}}\mathbf E_s(t)+\int_0^{T_{\max}}\mathbf D_s(t)\,\ud t<\infty.
$$
This contradicts the continuation criterion \eqref{eq:whole-blow-up-alternative}. Hence $T_{\max}= \infty$, which completes the proof of Theorem~\ref{thm:strong}.
\ep

\subsection{Global well-posedness for small initial data in dimensions \texorpdfstring{$d\geqslant3$}{d greater than or equal to 3}} \label{Subsec:GWP small data}

The aim of this subsection is to prove Theorem~\ref{thm:GWP} on the global stability of the spatially homogeneous equilibrium $(F,0)$ for sufficiently small initial perturbations in dimensions $d\geqslant3$. Unlike the periodic setting, the absence of a Poincar\'e inequality in $x$ prevents us from controlling the energy by the coupled dissipation. In fact, we shall show in Proposition~\ref{prop:no-coercivity} that the coercivity estimate used in \cite{DH26} fails in the whole space. However, to establish global existence for small initial data, it is sufficient to control the nonlinear terms by the product of the square root of the energy and the dissipation. The following estimate plays a crucial role in obtaining such a control.

\begin{lemma}\label{lem:homogeneous-Linfty}
Let $d\geqslant3$ and $s>d/2-1$. Then there exists a constant $C_{d,s}>0$ such that, for every $u\in H^{s+1}(\RR^d)$,
\begin{equation}\label{eq:homogeneous-Linfty}
\|u\|_{L^\infty_x}\leqslant C_{d,s}\|\na_xu\|_{H^s_x}.
\end{equation}
\end{lemma}

\noindent \bp By Fourier inversion and the Cauchy--Schwarz inequality, we have
\begin{align*}
\|u\|_{L^\infty_x}
&\lesssim\int_{\{|\xi|\leqslant1\}}|\widehat u(\xi)|\,\ud\xi+\int_{\{|\xi|>1\}}|\widehat u(\xi)|\,\ud\xi\\
&\lesssim\left(\int_{\{|\xi|\leqslant1\}}\frac{\ud\xi}{|\xi|^2}\right)^{1/2}\|\na_xu\|_{L^2_x}+\left(\int_{\{|\xi|>1\}}\frac{\ud\xi}{|\xi|^{2s+2}}\right)^{1/2}\|\Lambda^{s+1}u\|_{L^2_x}.
\end{align*}
Since $d\geqslant3$ and $s+1>d/2$, both integrals are finite. Consequently,
$$
\|u\|_{L^\infty_x}\lesssim\|\na_xu\|_{L^2_x}+\|\Lambda^{s+1}u\|_{L^2_x}\lesssim\|\na_xu\|_{H^s_x},
$$
which completes the proof.
\ep

\begin{remark}
In the periodic setting, constant velocity fields belong to $L^2(\TT^d)$ and have to be taken into account in the derivation of the coupled coercivity estimate; see \cite[Subsection~4.2.1]{DH26}. In the whole space, nonzero constant velocity fields are excluded from the outset by the functional framework. Indeed, the local theory gives
$$
u\in C\bigl([0,T];L^2(\RR^d)\bigr),\qquad \forall\,T<T_{\max},
$$
and the only constant vector field belonging to $L^2(\RR^d)$ is the zero vector field. Nevertheless, this does not imply a Poincar\'e inequality in $\RR^d$. Estimate \eqref{eq:homogeneous-Linfty} provides instead the control of the $L^\infty_x$ norm needed to estimate the nonlinear terms. Notice that the restriction $d\geqslant3$ comes from the integrability of $|\xi|^{-2}$ near the origin.
\end{remark}

\paragraph{Sobolev product estimates.}
We next recall the Sobolev product estimates used in the proof of Theorem~\ref{thm:GWP}. In particular, the first estimate below allows us to control the nonlinear kinetic term without requiring any additional regularity on $g$ beyond that of the local theory.

\begin{lemma}[Sobolev product estimates]\label{lem:fractional-products}
Let $d\geqslant3$, $s>d/2-1$ and $s':=\max\{0,s-1\}$. Then, for every $u\in H^{s+1}_\sigma(\RR^d)$ and $g\in\Hcal^{s'}$, we have
\begin{equation}\label{eq:ug-fractional}
\|ug\|_{\Hcal^{s'}}\leqslant C_{d,s}\|\na_xu\|_{H^s_x}\|g\|_{\Hcal^{s'}}.
\end{equation}
Moreover, for every $0<\sigma\leqslant s$,
\begin{align}
\|u\cdot\na_xu\|_{\dot H^{\sigma-1}_x}&\leqslant C_{d,s,\sigma}\|u\|_{H^s_x}\|\na_xu\|_{H^s_x},\label{eq:NS-fractional}\\
\left|\la\Lambda^\sigma(u\cdot\na_xu),\Lambda^\sigma u\ra_{L^2_x}\right|&\leqslant C_{d,s,\sigma}\|u\|_{H^s_x}\|\na_xu\|_{H^s_x}^2.\label{eq:NS-trilinear}
\end{align}
\end{lemma}

\noindent \bp We use the classical Sobolev product laws and the fractional Leibniz rule; see \cite[Chapter~2]{BCD}. To prove \eqref{eq:ug-fractional}, we distinguish the low and high spatial frequencies of $u$. Denoting by $\chi(D)$ the Fourier multiplier defined by
$$
\widehat{\chi(D)u}(\xi):=\chi(\xi)\widehat u(\xi),
$$
we write
$$
u=\chi(D)u+(1-\chi(D))u.
$$
By Bernstein's inequalities and Lemma~\ref{lem:homogeneous-Linfty}, for every integer $m>s'$,
$$
\bigl\|\chi(D)u\bigr\|_{W^{m,\infty}_x} \lesssim \|u\|_{L^\infty_x}\lesssim \|\na_xu\|_{H^s_x},\qquad \bigl\|(1-\chi(D))u \bigr\|_{H^{s+1}_x} \lesssim \|\na_xu\|_{H^s_x}.
$$
Since $s+1>d/2$ and $0\leqslant s'<s+1$, the Sobolev product laws yield
$$
\|ug\|_{\Hcal^{s'}}\lesssim\left(\bigl\|\chi(D)u \bigr\|_{W^{m,\infty}_x}+ \bigl\|(1-\chi(D))u \bigr\|_{H^{s+1}_x}\right) \|g\|_{\Hcal^{s'}} \lesssim \|\na_xu\|_{H^s_x} \|g\|_{\Hcal^{s'}}.
$$
For the remaining estimates, let $0<\sigma\leqslant s$. Since $\na_x\cdot u=0$, the fractional Leibniz rule and Lemma~\ref{lem:homogeneous-Linfty} give
$$
\|u\cdot\na_xu\|_{\dot H^{\sigma-1}_x}\lesssim\|\Lambda^\sigma(u\otimes u)\|_{L^2_x}\lesssim\|u\|_{L^\infty_x}\|\Lambda^\sigma u\|_{L^2_x}\lesssim\|\na_xu\|_{H^s_x}\|u\|_{H^s_x}.
$$
Consequently,
$$
\left|\la\Lambda^\sigma(u\cdot\na_xu),\Lambda^\sigma u\ra_{L^2_x}\right|\leqslant\|u\cdot\na_xu\|_{\dot H^{\sigma-1}_x}\|\Lambda^{\sigma+1}u\|_{L^2_x}\lesssim\|u\|_{H^s_x}\|\na_xu\|_{H^s_x}^2.
$$
Taking $\sigma=s$ and, when $s'>0$, $\sigma=s'$ completes the proof.
\ep 

\paragraph{Energy estimates.}
We use the same energy $\mathbf E_s$ and dissipation $\mathbf D_s$ as in the two-dimensional case, defined in \eqref{eq:strong-energy} and \eqref{eq:strong-dissipation-2d}, respectively. Recall that
$$
R:=u\sqrt F-K(g),\qquad R_\sigma:=(\Lambda^\sigma u)\sqrt F-K(\Lambda^\sigma g),\qquad \sigma\geqslant0.
$$
In particular, we have
\begin{equation}\label{eq:small-energy-equivalence}
\mathbf E_s(g,u)\simeq\|g\|_{\Hcal^{s'}}^2+\|u\|_{H^s_x}^2,\qquad \|\na_xu\|_{H^s_x}^2\lesssim\mathbf D_s(g,u).
\end{equation}
Notice that the kinetic equation is differentiated only up to order $s'$. The estimate at order $s$ is obtained from the fluid equation alone. This allows us to retain the same regularity assumptions on the initial data as in the local well-posedness theory.

\begin{proposition}[Energy estimate]\label{prop:mixed-strong-energy}
Let $d\geqslant3$, $s>d/2-1$ and let $(g,u)$ be the maximal strong solution of \eqref{eq:perturbed-system} given by Subsection~\ref{subsec:local}. Then there exists a constant $C_s>0$ such that
\begin{equation}\label{eq:mixed-strong-differential}
\frac{\ud}{\ud t}\mathbf E_s(g,u)+\mathbf D_s(g,u)\leqslant C_s\mathbf E_s(g,u)^{1/2}\mathbf D_s(g,u).
\end{equation}
\end{proposition}

\noindent \bp We use the coupled energy identity \eqref{eq:coupled-identity}, which remains valid in arbitrary dimension. As in the two-dimensional case, we distinguish the cases $0<s\leqslant1$ and $s>1$.

\medskip

\noindent $\bullet$ {\bf Case $0<s\leqslant1$.} Since $d\geqslant3$ and $s>d/2-1$, this case corresponds to $d=3$ and $1/2<s\leqslant1$. Taking the scalar product of the fluid equation with $\Lambda^{2s}u$ and adding the resulting identity to \eqref{eq:coupled-identity} with $\sigma=0$, we obtain
\begin{equation}\label{eq:mixed-low-identity}
\frac12\frac{\ud}{\ud t}\mathbf E_s+\mathbf D_s = -\la\Lambda^{2s}u\sqrt F,R\ra_{L^2_{x,v}}-\la\Lambda^s(u\cdot\na_xu),\Lambda^su\ra_{L^2_x} -\la\Lambda^{2s}u\sqrt F,ug\ra_{L^2_{x,v}}-\la ug,R\ra_{L^2_{x,v}}.
\end{equation}
Observe that, since $1/2<s\leqslant1$,
$$
|\xi|^{4s}\leqslant|\xi|^2+|\xi|^{2s+2},\qquad \xi\in\RR^d.
$$
Consequently, Plancherel's identity gives
\begin{equation}\label{eq:interpolation-2s}
\|\Lambda^{2s}u\|_{L^2_x}^2\leqslant\|\na_xu\|_{L^2_x}^2+\|\Lambda^{s+1}u\|_{L^2_x}^2.
\end{equation}
Using the normalization of $F$ and Young's inequality, we deduce that
\begin{equation}\label{eq:linear-cross-low}
\left|\la\Lambda^{2s}u\sqrt F,R\ra_{L^2_{x,v}}\right|\leqslant\frac12\|\Lambda^{2s}u\|_{L^2_x}^2+\frac12\|R\|_{L^2_{x,v}}^2\leqslant\frac12\mathbf D_s.
\end{equation}
On the other hand, by Lemma~\ref{lem:homogeneous-Linfty} and \eqref{eq:small-energy-equivalence},
$$
\left|\la ug,R\ra_{L^2_{x,v}}\right|\leqslant\|u\|_{L^\infty_x}\|g\|_{L^2_{x,v}}\|R\|_{L^2_{x,v}}\lesssim\|\na_xu\|_{H^s_x}\|g\|_{L^2_{x,v}}\|R\|_{L^2_{x,v}}\lesssim\mathbf E_s^{1/2}\mathbf D_s.
$$
Similarly, using \eqref{eq:interpolation-2s},
\begin{align*}
\left|\la\Lambda^{2s}u\sqrt F,ug\ra_{L^2_{x,v}}\right|
&\leqslant\|\Lambda^{2s}u\|_{L^2_x}\|u\|_{L^\infty_x}\|g\|_{L^2_{x,v}}\lesssim\|\na_xu\|_{H^s_x}^2\|g\|_{L^2_{x,v}}\lesssim\mathbf E_s^{1/2}\mathbf D_s.
\end{align*}
Finally, by \eqref{eq:NS-trilinear},
$$
\left|\la\Lambda^s(u\cdot\na_xu),\Lambda^su\ra_{L^2_x}\right|\lesssim\|u\|_{H^s_x}\|\na_xu\|_{H^s_x}^2\lesssim\mathbf E_s^{1/2}\mathbf D_s.
$$
Inserting the preceding estimates into \eqref{eq:mixed-low-identity}, we obtain
$$
\frac12\frac{\ud}{\ud t}\mathbf E_s+\frac12\mathbf D_s\leqslant C_s\mathbf E_s^{1/2}\mathbf D_s,
$$
which gives \eqref{eq:mixed-strong-differential}.

\medskip

\noindent $\bullet$ {\bf Case $s>1$.} In this case $s'=s-1>0$. We add the coupled identities \eqref{eq:coupled-identity} at levels $\sigma=0$ and $\sigma=s'$ to the identity obtained by applying $\Lambda^{s'}$ to the fluid equation and taking the scalar product with $\Lambda^{s+1}u$. We obtain
\begin{align}\label{eq:mixed-high-identity}
\frac12\frac{\ud}{\ud t}\mathbf E_s+\mathbf D_s
={}&-\la\Lambda^{s+1}u\sqrt F,R_{s'}\ra_{L^2_{x,v}}-\la ug,R\ra_{L^2_{x,v}}\nonumber\\
&-\la\Lambda^{s'}(ug),R_{s'}\ra_{L^2_{x,v}}-\la\Lambda^{s+1}u\sqrt F,\Lambda^{s'}(ug)\ra_{L^2_{x,v}}\nonumber\\
&-\la\Lambda^{s'}(u\cdot\na_xu),\Lambda^{s'}u\ra_{L^2_x}-\la\Lambda^s(u\cdot\na_xu),\Lambda^su\ra_{L^2_x}.
\end{align}
As before, the linear coupling term is controlled by the dissipation. Indeed,
\begin{equation}\label{eq:linear-cross-high}
\left|\la\Lambda^{s+1}u\sqrt F,R_{s'}\ra_{L^2_{x,v}}\right|\leqslant\frac12\|\Lambda^{s+1}u\|_{L^2_x}^2+\frac12\|R_{s'}\|_{L^2_{x,v}}^2\leqslant\frac12\mathbf D_s.
\end{equation}
For the nonlinear kinetic terms, Lemmas~\ref{lem:homogeneous-Linfty} and~\ref{lem:fractional-products} give
\begin{align}
\left|\la ug,R\ra_{L^2_{x,v}}\right|
&\lesssim\|\na_xu\|_{H^s_x}\|g\|_{L^2_{x,v}}\|R\|_{L^2_{x,v}}\lesssim\mathbf E_s^{1/2}\mathbf D_s,\label{eq:mixed-N0}\\
\left|\la\Lambda^{s'}(ug),R_{s'}\ra_{L^2_{x,v}}\right|
&\lesssim\|\na_xu\|_{H^s_x}\|g\|_{\Hcal^{s'}}\|R_{s'}\|_{L^2_{x,v}}\lesssim\mathbf E_s^{1/2}\mathbf D_s,\label{eq:mixed-Nsp}\\
\left|\la\Lambda^{s+1}u\sqrt F,\Lambda^{s'}(ug)\ra_{L^2_{x,v}}\right|
&\lesssim\|\Lambda^{s+1}u\|_{L^2_x}\|\na_xu\|_{H^s_x}\|g\|_{\Hcal^{s'}}\lesssim\mathbf E_s^{1/2}\mathbf D_s.\label{eq:mixed-Ntop}
\end{align}
Finally, estimate \eqref{eq:NS-trilinear} applied with $\sigma = s'$ and $\sigma = s$ yields
$$
\left|\la\Lambda^{s'}(u\cdot\na_xu),\Lambda^{s'}u\ra_{L^2_x}\right|+\left|\la\Lambda^s(u\cdot\na_xu),\Lambda^su\ra_{L^2_x}\right|\lesssim\mathbf E_s^{1/2}\mathbf D_s.
$$
Combining the preceding estimates with \eqref{eq:mixed-high-identity}, we recover \eqref{eq:mixed-strong-differential}, which completes the proof.
\ep

\begin{remark}
The proof of Proposition~\ref{prop:mixed-strong-energy} does not require any Poincar\'e inequality in either $x$ or $v$. In particular, no estimate of $\|g\|_{\Hcal^{s'}}$ in terms of $\|K(g)\|_{\Hcal^{s'}}$ is needed. This allows us to consider equilibria with algebraic tails for which the classical Poincar\'e inequality in velocity may fail.
\end{remark}

\paragraph{Global existence for small initial data.}
Using the energy estimate of Proposition~\ref{prop:mixed-strong-energy}, we show by a continuity argument that, if the initial data are sufficiently small, the solution remains small throughout its maximal interval of existence. This rules out finite-time blow-up of the Sobolev norms and yields global existence by the continuation criterion \eqref{eq:whole-blow-up-alternative}. \smallskip

\noindent \bpt{\it \ref{thm:GWP}.} Let $(g,u)$ be the maximal strong solution of \eqref{eq:perturbed-system} constructed in Subsection~\ref{subsec:local}. By \eqref{eq:small-energy-equivalence}, we may choose $\eps_s>0$ sufficiently small so that
$$
\|g_0\|_{\Hcal^{s'}}+\|u_0\|_{H^s_x}\leqslant\eps_s\qquad\Longrightarrow\qquad C_s\bigl(2\mathbf E_s(0)\bigr)^{1/2}\leqslant\frac12,
$$ 
where $C_s$ is the constant in \eqref{eq:mixed-strong-differential}. As long as $\mathbf E_s(t)\leqslant2\mathbf E_s(0)$, Proposition~\ref{prop:mixed-strong-energy} gives
\begin{equation}\label{eq:small-bootstrap}
\frac{\ud}{\ud t}\mathbf E_s+\frac12\mathbf D_s\leqslant0.
\end{equation}
Integrating in time, we obtain
$$
\mathbf E_s(t)+\frac12\int_0^t\mathbf D_s(\tau)\,\ud\tau\leqslant\mathbf E_s(0).
$$
By continuity of $t\mapsto\mathbf E_s(t)$, the above estimate holds for every $0\leqslant t<T_{\max}$. In particular, for every $0<T<T_{\max}$,
\begin{equation}\label{eq:small-apriori}
\sup_{0\leqslant t\leqslant T}\mathbf E_s(t)+\frac12\int_0^T\mathbf D_s(t)\,\ud t\leqslant2\mathbf E_s(0).
\end{equation}
Consequently, by \eqref{eq:small-energy-equivalence},
$$
\sup_{0\leqslant t<T_{\max}}\left(\|g(t)\|_{\Hcal^{s'}}^2+\|u(t)\|_{H^s_x}^2\right)\lesssim\|g_0\|_{\Hcal^{s'}}^2+\|u_0\|_{H^s_x}^2.
$$
The continuation criterion \eqref{eq:whole-blow-up-alternative} therefore implies that $T_{\max}= \infty$.

\noindent It remains to verify that the solution belongs to the functional spaces of Theorem~\ref{thm:GWP}. Since $K$ commutes with $\Lambda^{s'}$ and $\|\sqrt F\|_{L^2_v}=1$, we have, for every $T>0$,
\begin{equation}\label{eq:recover-K}
\int_0^T\|K(g)(t)\|_{\Hcal^{s'}}^2\,\ud t\lesssim\int_0^T\mathbf D_s(t)\,\ud t+T\sup_{0\leqslant t\leqslant T}\|u(t)\|_{H^s_x}^2<\infty.
\end{equation}
Similarly,
\begin{equation}\label{eq:recover-fluid}
\int_0^T\|u(t)\|_{H^{s+1}_x}^2\,\ud t\lesssim T\sup_{0\leqslant t\leqslant T}\|u(t)\|_{L^2_x}^2+\int_0^T\mathbf D_s(t)\,\ud t<\infty.
\end{equation}
Finally, letting $T\to\infty$ in \eqref{eq:small-apriori} and using \eqref{eq:small-energy-equivalence}, we obtain
$$
\sup_{t\geqslant0}\left(\|g(t)\|_{\Hcal^{s'}}^2+\|u(t)\|_{H^s_x}^2\right)+\int_0^\infty\|\na_xu(t)\|_{H^s_x}^2\,\ud t\leqslant C_s\left(\|g_0\|_{\Hcal^{s'}}^2+\|u_0\|_{H^s_x}^2\right).
$$
Moreover, \eqref{eq:small-apriori} gives
$$
\int_0^\infty \bigl\|u\sqrt F-K(g)\bigr\|_{\Hcal^{s'}}^2\,\ud t\leqslant C_s\left(\|g_0\|_{\Hcal^{s'}}^2+\|u_0\|_{H^s_x}^2\right).
$$
Uniqueness follows from the local well-posedness result of Subsection~\ref{subsec:local}. This completes the proof of Theorem~\ref{thm:GWP}.
\ep

\section{Stationary solutions and failure of the periodic coercivity estimate}\label{sec:obstruction}

In this section, we discuss two consequences of the lack of spatial confinement in $\RR^d$. We first characterize the stationary solutions with finite particle mass and explain why the large-time behavior of weak solutions differs from that of the periodic system studied in \cite{DH26}. We then turn to the perturbative setting and show that the coupled coercivity estimate used in the periodic theory fails in the whole space, even for arbitrarily small perturbations with zero relative mass and zero total momentum.

\subsection{Stationary solutions and large-time behavior}

The spatially homogeneous equilibrium $(F,0)$ around which the strong solutions are constructed has infinite particle mass in $\RR^d_x$. It is therefore natural to ask whether the generalized VFP--NS system admits nontrivial stationary solutions with finite particle mass. The following proposition gives a negative answer.

\begin{proposition}[Stationary solutions with finite particle mass]\label{prop:vacuum-equilibrium}
Let $(f,u)$ be a stationary weak solution of \eqref{VFPNS} in the sense of Definition~\ref{def:weak}. Then
$$
f=0,\qquad u=0.
$$
\end{proposition}

\noindent \bp Since $(f,u)$ is stationary, the free entropy--energy inequality \eqref{eq:weak-energy} gives
$$
\mathcal D(f,u)=0.
$$
In particular, $\na_xu=0$ and, since $u\in L^2(\RR^d)$, we deduce that $u=0$. The vanishing of the kinetic part of the dissipation then yields
$$
\na_vf-f\na_v\log F=F\na_v\left(\frac fF\right)=0.
$$
Consequently, there exists a nonnegative function $\rho\in L^1(\RR^d)$ such that
$$
f(x,v)=\rho(x)F(v).
$$
Substituting this expression into the stationary kinetic equation gives
$$
F(v)v\cdot\na_x\rho=0\qquad\text{in }\mathcal D'(\RR^d\times\RR^d).
$$
Since $F>0$, it follows that $\na_x\rho=0$. Thus $\rho$ is constant, and its integrability on $\RR^d$ implies that $\rho=0$.
\ep

\paragraph{Comparison with the periodic setting.}
On $\TT^d$, the generalized VFP--NS system admits a family of stationary solutions of the form $(F_c,c)$, where $c\in\RR^d$ and
$$
F_c(v):=\frac{M_f}{|\TT^d|Z_c}\ue^{c\cdot v}F(v),\qquad Z_c:=\int_{\RR^d}\ue^{c\cdot v}F(v)\,\ud v<\infty,
$$
with
$$
M_f:=\int_{\TT^d\times\RR^d}f_0\,\ud v \ud x.
$$
As shown in \cite{DH26}, the selection of the limiting equilibrium depends on the integrability properties of $F$ and on the behavior of the first velocity moment of the solution. In particular, if $Z_c=\infty$ for every $c\ne0$, the only admissible equilibrium with particle mass $M_f>0$ is
$$
\left(\frac{M_f}{|\TT^d|}F,0\right).
$$
On the other hand, if
$$
\lim_{R\to\infty}\sup_{t\geqslant0}\int_{\TT^d\times\{|v|>R\}}|v|f(t,x,v)\,\ud v \ud x=0,
$$
conservation of total momentum uniquely determines the limiting equilibrium through the identity
$$
|\TT^d|c+|\TT^d|\int_{\RR^d}vF_c(v)\,\ud v=\int_{\TT^d}u_0\,\ud x+\int_{\TT^d\times\RR^d}vf_0\,\ud v \ud x.
$$

\paragraph{Large-time behavior in the whole space.}
In $\RR^d$, Proposition~\ref{prop:vacuum-equilibrium} shows that there is no stationary weak solution with positive finite particle mass. Moreover, conservation of mass gives
$$
\|f(t)\|_{L^1_{x,v}}=\|f_0\|_{L^1_{x,v}} , \qquad \forall \, t > 0.
$$
Consequently, whenever $M_f>0$, strong convergence of $f(t)$ to zero in $L^1(\RR^{2d})$ is impossible.
A further difficulty comes from the fact that the free entropy--energy \eqref{free-entropy-energy} is not bounded from below. In particular, unlike in the periodic setting, the free entropy--energy inequality \eqref{eq:weak-energy} does not directly yield
$$
\int_0^\infty\mathcal D(f(t),u(t))\,\ud t<\infty.
$$
Furthermore, the estimate on the logarithmic moment $P$ established in Proposition~\ref{prop:weak-modified-energy} is only local in time. Thus, the compactness argument used in \cite{DH26} to establish convergence towards equilibrium cannot be applied directly in the whole space.

A natural question is whether, under suitable assumptions on $F$ and the initial data, weak solutions satisfy
$$
\lim_{t\to\infty}\left(\|f(t)\|_{L^1(B_R\times\RR^d)}+\|u(t)\|_{L^2(\RR^d)}\right)=0,\qquad \forall\,R>0,
$$
and whether quantitative decay estimates can be obtained.

\subsection{Failure of the coupled coercivity estimate}

We now consider perturbations of the spatially homogeneous equilibrium $(F,0)$. In the periodic setting, the proof of global existence of strong solutions for small initial data relies on a coupled coercivity estimate obtained by combining conservation of mass and total momentum with the Poincar\'e--Wirtinger inequality and a macroscopic coercivity condition on $F$; see \cite[Subsection~4.2.1]{DH26}.
In the whole space, nonzero constant velocity fields are excluded by the condition $u\in L^2(\RR^d)$. Nevertheless, the following proposition shows that the corresponding coercivity estimate fails, even when the relative mass and total momentum vanish.

\begin{proposition} \label{prop:no-coercivity}
Let $d\geqslant2$ and let the equilibrium $F$ satisfy Assumptions~\ref{A1}--\ref{A2}. There exists no constant $C>0$ such that
\begin{equation}\label{eq:false-coercivity}
\|u\|_{L^2_x}^2+\|K(g)\|_{L^2_{x,v}}^2\leqslant C\left(\bigl\|\na_xu \bigr\|_{L^2_x}^2+ \bigl\|u\sqrt F-K(g) \bigr\|_{L^2_{x,v}}^2\right)
\end{equation}
for every $(g,u) \in L^2(\RR^{2d})\times H^1_\sigma(\RR^d)$ with $K(g) \in L^2(\RR^{2d})$, satisfying
$$
\int_{\RR^{2d}}\sqrt Fg\,\ud v \ud x=0,\qquad \int_{\RR^d}u\,\ud x+\int_{\RR^{2d}}v\sqrt Fg\,\ud v \ud x=0,
$$
whenever the above integrals are well defined. This remains true even if $ \, F+\sqrt Fg\geqslant0$.
\end{proposition}

\noindent \bp Choose a nonzero divergence-free vector field $\phi\in C_c^\infty(\RR^d;\RR^d)$ such that
$$
\int_{\RR^d}\phi(x)\,\ud x=0.
$$
For $R\geqslant1$, set
$$
u_R(x):=R^{-\frac d2}\phi(x/R),\qquad g_R(x,v):=\sqrt{F(v)} \, \chi_{\sqrt R}(v) \, u_R(x)\cdot v,
$$
where $\chi_{\sqrt R}(v):=\chi(v/\sqrt R)$. Clearly,
$$
\|u_R\|_{L^2_x}=\|\phi\|_{L^2_x},\qquad \|\na_xu_R\|_{L^2_x}=\frac1R\|\na_x\phi\|_{L^2_x}.
$$
Moreover, since $\ds\int_{\RR^d}u_R\,\ud x=0$, we have
$$
\int_{\RR^{2d}}\sqrt Fg_R\,\ud v \ud x=0,\qquad \int_{\RR^d}u_R\,\ud x+\int_{\RR^{2d}}v\sqrt Fg_R\,\ud v \ud x=0.
$$
Notice also that
$$
\bigl|\chi_{\sqrt R}(v)u_R(x)\cdot v\bigr|\leqslant2R^{\frac{1-d}{2}}\|\phi\|_{L^\infty_x}.
$$
Hence, for $R$ sufficiently large,
$$
F+\sqrt Fg_R=F(v)\bigl(1+\chi_{\sqrt R}(v)u_R(x)\cdot v\bigr)\geqslant 0.
$$
By definition of $K$, we have
$$
K(g_R)=\sqrt F\bigl[\chi_{\sqrt R}(v)u_R+(u_R\cdot v)\na_v\chi_{\sqrt R}(v)\bigr].
$$
Since
$$
|\na_v\chi_{\sqrt R}(v)|\leqslant\frac{C}{\sqrt R} \mathbf1_{\{\sqrt R\leqslant|v|\leqslant2\sqrt R\}},
$$
it follows that
$$
\bigl\|u_R\sqrt F-K(g_R) \bigr\|_{L^2_{x,v}}^2 \leqslant C\int_{\RR^{2d}}|u_R(x)|^2F(v)\mathbf1_{\{|v|\geqslant\sqrt R\}}\,\ud v \ud x = C\|\phi\|_{L^2_x}^2\int_{\{|v|\geqslant\sqrt R\}}F(v)\,\ud v.
$$
Consequently, since $F\in L^1(\RR^d)$,
$$
\bigl\|\na_xu_R \bigr\|_{L^2_x}^2+ \bigl\|u_R\sqrt F-K(g_R) \bigr\|_{L^2_{x,v}}^2\longrightarrow 0 \qquad \text{as } R \to\infty,
$$
whereas
$$
\|u_R\|_{L^2_x}^2+\|K(g_R)\|_{L^2_{x,v}}^2\geqslant\|\phi\|_{L^2_x}^2>0.
$$
This contradicts \eqref{eq:false-coercivity}. Finally, by homogeneity, multiplying both $g_R$ and $u_R$ by a sufficiently small positive constant, possibly depending on $R$, shows that \eqref{eq:false-coercivity} also fails for arbitrarily small perturbations.
\ep

\begin{remark}
The failure of \eqref{eq:false-coercivity} is due to the low spatial frequencies and is independent of the decay of $F$ at infinity. Indeed, the preceding construction only uses the integrability of $F$ and does not require any velocity moment. In particular, the estimate fails even for the standard Maxwellian, although the latter satisfies both a Poincar\'e inequality and a logarithmic Sobolev inequality in velocity.
\end{remark}

\noindent This explains the difference between the global stability estimate of Theorem~\ref{thm:GWP} and the coupled coercivity estimate used in the periodic setting. In dimensions $d\geqslant3$, the whole-space estimate
$$
\|u\|_{L^\infty_x}\lesssim\|\na_xu\|_{H^s_x},\qquad s>\tfrac d2-1,
$$
allows us to control the nonlinear terms by the coupled dissipation for sufficiently small initial data, without requiring the latter to control the full energy. In particular, Theorem~\ref{thm:GWP} does not provide a uniform decay rate. 

It remains an open question in the present framework whether the global strong solutions constructed in Theorem~\ref{thm:GWP} satisfy
$$
\lim_{t\to\infty}\left(\|g(t)\|_{L^2_vH^{s'}_x}+\|u(t)\|_{H^s_x}\right)=0.
$$
Determining how the behavior of the initial data at low spatial frequencies and the decay of $F$ at infinity influence the rates of convergence towards equilibrium is left for future work.

\paragraph{Conflict of interest.}
The author declares that he has no conflict of interest.
 
\paragraph{Data availability.}
No datasets were generated or analyzed during the current study.

\paragraph{Declaration on the use of AI.}
The manuscript was written entirely by the author. ChatGPT was used solely for occasional English language editing and minor rephrasing of paragraphs originally written by the author. All mathematical results, proofs, and arguments were developed independently by the author, who assumes full responsibility for the content of the manuscript.

{\footnotesize
\bibliography{whole_space_vfpns}}

\end{document}